\documentclass[12pt,letterpaper]{article}
\usepackage{amsmath,amssymb,amsthm,mathtools,booktabs,array,graphicx}
\usepackage[margin=1in]{geometry}
\usepackage{color}
\definecolor{PaperBlue}{rgb}{0.10,0.24,0.42}
\definecolor{PaperTeal}{rgb}{0.00,0.32,0.36}
\usepackage[colorlinks,linkcolor=PaperBlue,citecolor=PaperTeal,urlcolor=PaperTeal]{hyperref}
\hypersetup{
  pdftitle={A graph-relative state-sum TQFT from nonintersecting surfaces},
  pdfauthor={Zixuan Feng and Zhengwei Liu}
}
\newtheoremstyle{paperbreak}{\topsep}{\topsep}{\itshape}{}{\bfseries}{.}{\newline}{}
\theoremstyle{paperbreak}
\newtheorem{defi}{Definition}[section]
\newtheorem{thm}[defi]{Theorem}
\newtheorem{prop}[defi]{Proposition}
\newtheorem{lem}[defi]{Lemma}
\newtheorem{coro}[defi]{Corollary}
\theoremstyle{definition}
\newtheorem{rmk}[defi]{Remark}
\newtheorem{eg}[defi]{Example}
\newtheorem*{maintheorem}{Main Theorem}
\newcommand{\C}{\mathbb C}
\newcommand{\Z}{\mathbb Z}
\newcommand{\F}{\mathbb F_2}

\newcommand{\Aut}{\operatorname{Aut}}
\newcommand{\Hom}{\operatorname{Hom}}

\newcommand{\Tr}{\operatorname{Tr}}
\newcommand{\id}{\operatorname{id}}
\newcommand{\ind}{\mathbf 1}
\newcommand{\B}{\mathcal B}
\newcommand{\D}{\mathcal D}
\newcommand{\K}{\mathcal K}
\newcommand{\cat}{\mathrm{Cob}^{\Gamma}_{4,\mathrm{fin}}}

\newcommand{\mathpic}[2][18mm]{\mathord{\vcenter{\hbox{\includegraphics[height=#1]{#2}}}}}
\title{A graph-relative state-sum TQFT\\from nonintersecting surfaces}
\author{Zixuan Feng\textsuperscript{1}\qquad Zhengwei Liu\textsuperscript{1,2}\\[0.6em]
{\small\textsuperscript{1}Tsinghua University, Beijing, China}\\
{\small\textsuperscript{2}Beijing Institute of Mathematical Sciences and Applications, Beijing, China}\\[0.4em]
{\small Email (Zixuan Feng): \texttt{fzx22@mails.tsinghua.edu.cn}}\\[0.4em]
{\small Email (Zhengwei Liu): \texttt{zhengweiliu@mail.tsinghua.edu.cn}}}
\date{}
\begin{document}
\maketitle
\begin{abstract}
Divergences in state sums over infinitely many labels have a long
history in quantum gravity and quantum topology~\cite{pr,fl04,bng09}.
We study the construction of Alterfold topological quantum field
theories (TQFTs) when complete finiteness (CF) fails. Liu's functional
on disjoint closed surfaces in $S^3$~\cite[Remark~9.12]{liu} is
reflection positive, yet its emergent $3$-category has infinitely many
irreducible $1$-morphisms. As a result, the global dimension of the
unique object diverges in the original Alterfold construction.

Through the higher representation theory of this $S^3$-algebra, we
classify irreducible $1$- and $2$-morphisms, determine the fusion
decompositions of irreducible $1$-morphisms, and construct orthonormal
bases for the $3$-morphism spaces. We also identify a diagrammatic
analogy between the decomposition into $2$-morphism projections for a
reference circle and the cup--cap and wire decomposition in
Quon~\cite{lwj17,qcs}.

Inspired by gauge fixing in quantum gravity, we introduce an embedded
graph and modify the surgery relations to construct a
$(3+1)$-dimensional state-sum TQFT retaining all irreducible morphisms.
We give a necessary and sufficient condition in relative cohomology
for the state sum to be finite for every fixed incoming basis state.
We prove that the partition function is topologically invariant and
compatible with gluing, and reconstruct a symmetric monoidal functor
on a category of admissible graph cobordisms. Although the state spaces
can be infinite-dimensional, the construction involves only finite sums.
A finite Fourier transform gives a geometric interpretation in terms of
flat integer-line bundles.
\end{abstract}
\clearpage
\begingroup
\renewcommand{\baselinestretch}{0.86}\small
\tableofcontents
\endgroup
\clearpage

\section{Introduction}
Topological quantum field theory grew out of the interaction between
geometry, topology, and quantum field theory. Atiyah's axioms express
the compatibility of a field theory with cutting and gluing
\cite[Section~2]{atiyah}. Witten's work revealed deep connections
between quantum field theory, Donaldson theory, and the Jones
polynomial~\cite{witten88,witten89}. The Reshetikhin--Turaev and
Turaev--Viro constructions provide fundamental algebraic models for
three-dimensional topological quantum field theories~\cite{rt,tv}.
These developments lead to a basic problem in quantum topology.
How can one systematically construct higher-dimensional topological
quantum field theories from local algebraic data?

State sums provide one approach to this problem. By assigning
algebraic labels to the simplices of a triangulated manifold and
summing the contractions of the associated local tensors, one obtains
global topological information from local algebraic structures.
Finiteness of the algebraic input often plays an important role.
In particular, the finitely many isomorphism classes of simple
objects in a fusion category allow the local expansions and
normalizations in the Turaev--Viro state sum to be evaluated by
finite sums~\cite{tv,bw}. Many algebraic structures arising in
representation theory and mathematical physics, however, have
infinitely many irreducible representations. It is natural to ask how
the state-sum construction can be extended to this setting while
retaining topological invariance and compatibility with gluing.

Alterfold theory gives a geometric approach to topological quantum
field theory based on higher algebra and its representation theory.
Liu, Ming, Wang, and Wu introduced $3$-alterfolds and their quantum
invariants~\cite{lmww1}, constructed the corresponding topological
quantum field theory~\cite{lmww2}, and developed applications to
topological modular invariance, $\alpha$-induction, and Morita
theory~\cite{lmww2,lmww3}. Their three-dimensional framework contains both
the Turaev--Viro theory of a spherical fusion category $\mathcal C$
and the Reshetikhin--Turaev theory of its Drinfeld center
$Z(\mathcal C)$~\cite[Theorem~5.1]{lmww2} (see also
\cite[Theorem~11.2]{tvcenter}).

Liu subsequently developed the Alterfold construction in arbitrary
dimension~\cite{liu}. Its algebraic input is an $S^n$-algebra,
consisting of local operations on $n$-disks and a sphere functional.
The higher representation theory of this algebra gives rise to an
$n$-category. Its irreducible morphisms provide the local labels of
the state sum, and their traces and global dimensions determine the
local surgery weights~\cite[Sections~4--5]{liu}. Under strong
semisimplicity (SS) and complete finiteness (CF), successive
applications of the $S^{k-1}$-relations give a partition function
and an $(n+1)$-dimensional topological quantum field
theory~\cite[Theorems~6.3, 6.14 and~6.24]{liu}. Feng and Liu extended
this construction to manifolds with a group symmetry background,
developing $G$-equivariant Alterfold TQFT~\cite{fengliu}.

We study how to construct a topological quantum field theory from a
sphere algebra and its higher representation theory when complete
finiteness fails.

Our example comes from the surface model studied by Liu
\cite[Section~9, Definition~9.1 and Eq.~(15)]{liu}. For a closed
surface $\Sigma\subset S^3$ with pairwise disjoint components,
define the sphere functional
\begin{equation}\label{eq:sphere}
 Z(\Sigma)=2^{b_0(\Sigma)-\frac14\chi(\Sigma)},
\end{equation}
where $b_0(\Sigma)$ and $\chi(\Sigma)$ denote the number of connected
components and the Euler characteristic of $\Sigma$, respectively.

When intersections are allowed, Liu proved reflection positivity and
complete finiteness for the corresponding $S^3$-algebra and obtained
a $3+1$-dimensional Alterfold TQFT~\cite[Theorem~9.11]{liu}.
Requiring all surfaces to be disjoint leads to a richer higher
representation theory. As observed in \cite[Remark~9.12]{liu}, this
restriction preserves reflection positivity, $3$-finiteness, and
$2$-finiteness, but destroys $1$-finiteness. The emergent $3$-category
has infinitely many irreducible $1$-morphisms. In this example the
global dimension of the unique object in the original Alterfold
construction diverges, so the usual state sum is ill defined.

We first study the higher representation theory of the
nonintersecting-surface $S^3$-algebra. We construct orthonormal bases
of the $3$-morphism spaces, determine the algebras associated to
$2$- and $1$-morphisms, and classify irreducible morphisms up to
annular equivalence~\cite[Definition~5.32]{liu}. In particular, we
prove that the irreducible $1$-morphisms have representatives
\[
 X_0,\ X_1,\ X_2,\ \ldots
\]
where $X_0$ is the empty diagram and, for $j\geq1$,
\[
 X_j=v_{\underbrace{1\cdots1}_{j-1}}
\]
is given by $j$ parallel disks with projection conditions between
them. For $m,n>0$, the product $X_m\otimes X_n$ decomposes into
two irreducible projections whose annular classes are represented by
\[
 X_{m+n}\qquad\text{and}\qquad X_{|m-n|},
\]
respectively.

Some of the local diagrammatic relations in this surface model
also have a natural counterpart in the Quon graphical language~\cite{lwj17}. In
particular, the decomposition into $2$-morphism projections associated
to a reference circle is diagrammatically analogous to the cup--cap
and wire decomposition used by Feng, Liu, Lu, and Wang in their study
of Quon classical simulation~\cite[p.~7, Eq.~(5)]{qcs}.

Our main goal is to use this higher algebraic structure to construct
a well-defined state-sum topological quantum field theory retaining
all irreducible morphisms.

Infinite sums and the divergences they can produce have a long history
in quantum gravity. A classical example is the Ponzano--Regge model
of three-dimensional quantum gravity~\cite{pr}. Its edges are labelled
by irreducible representations of $SU(2)$, and its original state sum
ranges over infinitely many spins~\cite[Sections~2.1--2.2]{bng09}.
Work on this model revealed a close connection between divergences
in state sums and discrete gauge symmetries. In their study of
translation symmetry, Freidel and Louapre developed a gauge fixing
along a maximal tree of the triangulation in which the tree edges
carry the trivial representation~\cite[Section~IV.B, Eq.~(52)]{fl03},
\cite[Section~III.A.2]{fl04}.

Barrett and Naish-Guzman further studied the Ponzano--Regge model with
graph observables. Starting with a given graph embedded in a
three-manifold, they added auxiliary trees to reach the remaining
vertices of the triangulation and used twisted cohomology to give an
existence criterion for the regularized partition
function~\cite[Sections~3 and~4.4]{bng09}. In higher dimensions,
the interplay between gauge symmetries, cellular structure, and
divergences in state sums has also been studied in discrete BF theory
and spin foam models~\cite{bs12}.

In quantum topology, additional one-dimensional geometric data have
also been used to extend traditional state sums. Using triangulations
with a distinguished link and modified $6j$-symbols, Geer,
Patureau-Mirand, and Turaev constructed new invariants of
three-manifolds with additional data. Their construction admits a
class of nonsemisimple tensor categories with infinitely many simple
objects as algebraic input~\cite[Section~10, Theorem~22]{gpt11}.

These works suggest asking whether one-dimensional geometric data
on a manifold can help overcome the failure of complete finiteness
in the Alterfold construction.

To this end, we equip a four-manifold $M$ with a finite embedded graph
$\Gamma$. Given a triangulation compatible with $\Gamma$, we extend
it by attaching trees to obtain a graph $T$ containing every vertex.
We prescribe a special surgery relation on $T$ and retain all
irreducible $1$-morphisms on the other edges. The graph $\Gamma$ is
part of the geometric data of the cobordism. The choice of auxiliary
trees has no effect on the resulting partition function.

The graph allows us to reduce an infinite summation to a finite one
while retaining all irreducible morphisms. Although each ordinary
edge admits infinitely many labels, for a given incoming marking there
may be only finitely many ways to label the entire manifold so that
all local compatibility conditions hold simultaneously. We find that
a relative cohomology condition on the manifold and its graph
characterizes this finiteness exactly. We also prove that the
condition is preserved by gluing, so both the construction of the
partition function and its gluing formula involve only finite sums.

Let $M:N_-\to N_+$ be a graph cobordism. We call $(M,\Gamma)$
\textbf{incoming-admissible} if
\begin{equation}\label{eq:adm-intro}
 H^1(M,N_-\cup\Gamma;\F)=0.
\end{equation}

Our main result is the following.

\begin{maintheorem}[State sum for nonintersecting surfaces]
Let $\mathcal V$ be the nonintersecting-surface $S^3$-algebra defined
by~\eqref{eq:sphere}, and let $k>0$. Set
\begin{equation}\label{eq:k-rule}
 \mu(\alpha_0)=k,\qquad \text{special Move }1=kX_0,
\end{equation}
and use the remaining local surgery data determined by the higher
representation theory of $\mathcal V$. The resulting state sum has
the following properties.
\begin{enumerate}
\item The state sum has finitely many nonzero terms for every fixed
incoming basis state if and only if the graph cobordism
satisfies~\eqref{eq:adm-intro}.
\item The partition function is independent of the compatible
triangulation and auxiliary choices. Incoming-admissibility is
preserved by gluing, and the partition function satisfies the gluing
formula.
\item Reconstruction gives a symmetric monoidal functor
\[
 Z_k:\cat\longrightarrow\mathrm{Vect}_{\C}.
\]
Its source has rooted closed oriented PL three-manifolds as objects
and incoming-admissible four-dimensional graph cobordisms as morphisms.
\item For every connected closed three-manifold $N$, the dimension of
the state space is
\[
 \dim Z_k(N)=
 \begin{cases}
 1,&H^1(N;\F)=0,\\[2mm]
 \aleph_0,&H^1(N;\F)\ne0.
 \end{cases}
\]
Every admissible cobordism preserves finite support. The associated
linear map is bounded for the natural inner products if and only if
the reverse cobordism is also incoming-admissible.
\end{enumerate}
\end{maintheorem}

The construction reveals an intriguing connection between
nonintersecting surfaces and the integer line. The fusion rule for
irreducible $1$-morphisms already suggests this connection. After two
successive steps of lengths $m$ and $n$ on a line, the distance from
the starting point is either $m+n$ or $|m-n|$, according to the
directions of the steps. These are precisely the two lengths in the
fusion decomposition.

As we examine the higher morphisms, we find that this connection
persists throughout the state sum. The isometry group of the integer
line,
\[
 \operatorname{Isom}(\Z)\cong\Z\rtimes\mathbb Z_2,
\]
emerges naturally from the local algebraic relations among surfaces.
A finite Fourier transform then gives a geometric interpretation of
the theory in terms of flat integer-line bundles.

Another feature of the theory is that although the state spaces may
be infinite-dimensional, every state is a finite linear combination
of basis vectors, and cobordism maps preserve this property. Thus the
construction involves only finite sums and requires no limits,
distributions, or regularization. The topological condition that
ensures finiteness of the state sum also characterizes the
admissibility of the standard coevaluation cobordism. This explains
how infinite-dimensional state spaces are compatible with the present
construction.

Our results show that for certain higher algebras which fail complete
finiteness, compatibility between the local representation theory and
the topology of the manifold can still suffice to define a state sum.
It would be interesting to extend this construction to more general
sphere algebras.

Section~\ref{sec:framework} reviews $S^3$-algebras and their higher
representation theory. Section~\ref{sec:local} studies the
nonintersecting-surface $S^3$-algebra and determines the local
structure of its emergent $3$-category. Section~\ref{sec:sum} defines
bulk vectors and the partition function on graph cobordisms.
Sections~\ref{sec:finite} and~\ref{sec:fourier} establish finiteness of
the state sum and relate it to flat integer-line bundles.
Sections~\ref{sec:physical} and~\ref{sec:functor} prove topological
invariance of the partition function, reconstruct the topological
quantum field theory, and study gluing, finite support, and duality.
The final sections discuss surgery normalization, partition functions
of closed manifolds, and possible extensions.

\section{Sphere algebras and local idempotent completion}\label{sec:framework}
We recall the definitions underlying the construction in
\cite[Sections 3--5]{liu}, specialized to dimension three and the ground
field $\C$. The local algebra is defined before any triangulation or
state sum is chosen. Throughout, disks are PL disks, boundary
parametrizations and product collars are part of the data, and all
gluings respect these data. A stratification is a finite regular PL
stratification in the sense of \cite[Definitions 2.23 and 2.25]{liu}.
We fix the allowed local shapes. Equivalently, we fix which stratified
links may occur in the charts. All tangles below use these shapes.

\subsection{The disk operad and the sphere functional}
Let $S$ denote an oriented stratified $2$-sphere, including its
parametrization. A three-dimensional tangle with input boundaries
$S_1,\ldots,S_r$ and output boundary $S_0$ has underlying manifold
\[
 D^3\setminus\bigcup_{i=1}^r\operatorname{int}(D_i^3),
\]
where the $D_i^3$ are pairwise disjoint collared interior disks. Its
stratification restricts to the specified boundary stratifications;
there are no isolated interior vertices. The input boundary
orientations are reversed when they are regarded as boundaries of the
tangle. Tangles are taken up to isotopy respecting their parametrized
collars. Substitution into an input disk defines the colored disk
operad $\mathcal O^3$ \cite[Definitions 4.3--4.5]{liu}. The annular
tangle with no change of boundary data is its identity operation.

\begin{defi}[$D^3$-algebra]\label{def:disc-algebra}
A $D^3$-algebra consists of the following data:
\begin{enumerate}
\item a complex vector space $V(S)$ for every boundary $S$;
\item an isomorphism $\phi_*:V(S)\to V(S')$ for every allowed
orientation-preserving stratified boundary homeomorphism
$\phi:S\to S'$;
\item a multilinear map
\[
 \pi_T:\bigotimes_{i=1}^r V(S_i)\longrightarrow V(S_0)
\]
for every tangle $T$ of the preceding type, including nullary operations.
\end{enumerate}
These data satisfy functoriality of $\phi_*$, the identity-tangle axiom,
and the substitution and covariance identities
\[
 \pi_{T\circ_i U}=\pi_T\circ_i\pi_U,
 \qquad
 \pi_{\phi(T)}\circ\bigotimes_{i=1}^r(\phi|_{S_i})_*
   =(\phi|_{S_0})_*\circ\pi_T.
\]
Here the last identity is required whenever $\phi$ is an allowed
orientation-preserving homeomorphism of the tangle. This is
\cite[Definition 4.9]{liu} for $n=3$.
\end{defi}

The empty stratified disk gives the unit on the unstratified boundary:
inserting this vector has the same effect as filling the corresponding
hole by an empty disk. We use unital disk algebras throughout. Notice
that $V$ denotes a family of spaces and operations, rather than one
associative algebra.

A $V$-labelled sphere is a stratified $S^3$ with finitely many disjoint
parametrized disk charts. A chart with boundary $S$ carries a vector
of $V(S)$. The charts include every isolated vertex. Labels are
multilinear. We use the substitution convention: a tangle filled by
vectors may be replaced by a single chart carrying its value under
$\pi_T$. Thus a functional on these diagrams is compatible with local
evaluation precisely when it has the same value before and after this
replacement. Write $\mathcal S^3(V)$ for the space of such diagrams
with these multilinear and local-evaluation relations.

\begin{defi}[$S^3$-algebra]\label{def:Sn-algebra}
An $S^3$-algebra is a $D^3$-algebra $V$ together with a linear
functional
\[
 Z:\mathcal S^3(V)\longrightarrow\C
\]
invariant under orientation-preserving homeomorphisms of the labelled
sphere. The local-evaluation convention above makes explicit the
compatibility between $Z$ and the disk operations. This is the
hypersphere-algebra structure of \cite[Definition 4.24]{liu}.
\end{defi}

Here is the quotient construction that we will use. Start with label
spaces $L$ for the allowed vertices and a homeomorphism-invariant
sphere functional on $L$-labelled diagrams. For a fixed equatorial
boundary $S$, let $F_-(S)$ and $F_+(S)$ be the free diagram spaces on
the two hemispheres. Their boundary orientations are opposite. Gluing
defines a bilinear pairing and its two radicals:
\begin{align}
 B_S(x_-,x_+)&=Z(x_-\cup_S x_+),\label{eq:general-pairing}\\
 K_-(S)&=\{x_-:B_S(x_-,y_+)=0\text{ for every }y_+\},\notag\\
 K_+(S)&=\{x_+:B_S(y_-,x_+)=0\text{ for every }y_-\}.\notag
\end{align}
Set $V_\pm(S)=F_\pm(S)/K_\pm(S)$. After choosing the standard
orientation of the disk, write $V(S)=V_-(S)$. The two signs must still
be retained when a diagram is reflected.

\begin{prop}[Null quotient]\label{prop:null-quotient}
The spaces $V(S)$ carry the disk operations, and the original sphere
evaluation extends to a nondegenerate $S^3$-algebra $(V,Z)$.
Nondegenerate means that the pairing \eqref{eq:general-pairing} on
the quotient has zero left and right radicals. A boundary-fixing
homeomorphism of a filled disk acts as the identity on its quotient
space.
\end{prop}
\begin{proof}
Insert a null vector into one input of a tangle and close its output
with any complementary disk. Everything outside the chosen input
is a complementary test diagram for that input. The closed value
therefore vanishes. The radicals form a disk-operad ideal, so all
operations descend. A quotient label may be evaluated using any
representative, by the same argument. This defines the sphere
functional on quotient-labelled diagrams and proves compatibility
with local evaluation. Nondegeneracy follows from the definition of
the radicals. Finally, a homeomorphism fixing the boundary extends
by the identity across every test disk, so it does not change the
pairing. This proves the last assertion. These are the arguments of
\cite[Propositions 3.8 and 4.25]{liu}.
\end{proof}

\begin{defi}[Reflection and local finiteness]\label{def:general-positive}
A reflection is an antilinear involution sending a diagram to the
reflected diagram, including its labels and boundary parametrization.
It interchanges the two hemisphere spaces and is compatible with
reflected tangle operations. The sphere functional is Hermitian if
reflection conjugates its value. It is reflection positive if
\[
 Z(x\cup_S\theta x)\geq0
\]
for every hemisphere vector $x$. It has finite entanglement rank if
the pairing \eqref{eq:general-pairing} has finite rank for every $S$.
Equivalently, every quotient space $V(S)$ is finite-dimensional.
\end{defi}

For a reflection-positive functional, the null quotient has a positive
definite inner product $\langle x,y\rangle=Z(\theta x\cup y)$, linear
in the second variable. These definitions concern each actual boundary
$S$ separately; they do not assert a finite number of boundary types.

\subsection{Product algebras and their projections}
Let $D^j$ now carry a specified stratification, and give the normal
factor in $D^j\times D^{3-j}$ the product stratification. In the
notation
\begin{equation}\label{eq:general-product-algebra}
 A(D^j\times D^{3-j})
   :=V\bigl(\partial(D^j\times D^{3-j})\bigr),\qquad 0\leq j\leq2,
\end{equation}
the whole boundary stratification, including its collars, is understood.
Choose one coordinate of the normal factor. Compress two product
disks into successive halves in this coordinate and glue. This tangle
defines multiplication. The unchanged product diagram is the unit.
Closing with the complementary product diagram defines $\Tr$.
Reflection in the multiplication coordinate defines $x\mapsto x^*$.

\begin{prop}[Stacking algebras]\label{prop:general-stacking}
These operations make \eqref{eq:general-product-algebra} a unital
associative algebra with cyclic trace. If the sphere functional is
reflection positive and has finite entanglement rank, it is a
finite-dimensional $C^*$-algebra and $\Tr$ is faithful and positive.
For $j=0,1$ the algebra is commutative.
\end{prop}
\begin{proof}
Associativity and the unit identities are disk-substitution
identities. Closing a product and rotating the closure gives
$\Tr(xy)=\Tr(yx)$. Reflection gives
$(xy)^*=y^*x^*$ and
$\Tr(xx^*)=Z(x\cup\theta x)$, which is positive for $x\ne0$ in
the quotient. Left multiplication is consequently a faithful
$*$-representation on the finite-dimensional inner-product space
$A$, giving its $C^*$-algebra structure. If $3-j\geq2$, the two
little normal disks defining a product can be interchanged while
fixing the outer normal boundary. Hence $xy=yx$. Compare
\cite[Propositions 5.6, 5.8 and 5.16]{liu}.
\end{proof}

\subsection{The local idempotent-completion recipe}
We now specify the local morphisms used in
\cite[Section 5]{liu}. This separates the idempotents from the
top-dimensional vectors. Assume finite entanglement rank and
reflection positivity. A projection means $p^2=p=p^*$; a nonzero
projection is primitive when $pAp=\C p$. In a finite-dimensional $C^*$-algebra,
primitive projections give the minimal-idempotent representatives
of \cite[Definition 5.10]{liu}.

\begin{defi}[Local morphisms]\label{def:general-local-morphisms}
For $j=0,1,2$, a local $j$-morphism of type $D^j$ is a projection
in $A(D^j\times D^{3-j})$, with its boundary data and any specified
lower-dimensional supports. It is indecomposable when the projection
is primitive in the corresponding supported algebra. Finite direct
sums of such morphisms with common source and target are admitted.
A $3$-morphism is a vector in a disk space $V(\partial D^3)$ subject
to its source and target projections, as specified below. It is not
an idempotent in a putative algebra $A(D^3\times D^0)$.
\end{defi}

The source and target conditions are the following explicit collar
conditions. Suppose $p_-$ and $p_+$ are $j$-morphisms on disks
$D_-^j,D_+^j$ with the same side boundary. A possible carrier
$D^{j+1}$ has parametrized boundary
\[
 D_-^j\times\{-1\}\ \cup\
 \partial D_-^j\times[-1,1]\ \cup\
 D_+^j\times\{1\}.
\]
Insert $p_-$ and $p_+$ in disjoint product collars of the two end
faces. For $j=0,1$, denote the resulting projections in
$A(D^{j+1}\times D^{2-j})$ by $P_-$ and $P_+$. A
$(j+1)$-morphism $p_-\to p_+$ is a projection
\begin{equation}\label{eq:general-support}
 b\in A(D^{j+1}\times D^{2-j}),\qquad P_-bP_+=b.
\end{equation}
The collar projections commute with one another and with interior
stacking: an interior diagram can be moved past the collar insertion
without changing the side data. Thus the supported algebra is the
corner with identity $P_-P_+$, and \eqref{eq:general-support} is its
projection condition. This is the condition in
\cite[Definition 5.17]{liu}.
For $j=2$, the same collars instead give commuting linear
projections on the top disk space, and the precise definition is
\begin{equation}\label{eq:general-top-hom}
 \Hom(p_-,p_+;D^3)
 =\{x\in V(\partial D^3):P_-xP_+=x\}.
\end{equation}
Here $P_-xP_+$ denotes the two collar actions, not multiplication
in a top-dimensional stacking algebra. Every previously specified
lower-face projection is also imposed. At intersecting faces, the
restrictions must agree on the shared lower faces. After imposing
these recursive support conditions, the remaining collar insertions
may be placed in disjoint face interiors, and their actions commute.

The identity on a projected carrier is its product cylinder with the
same projection continued through the cylinder. Composition glues
matching source and target collars. For example, gluing two
$(j+1)$-carriers along their common $j$-face uses normal factor
$D^{2-j}$; the total dimension remains three. The shared projection
appears twice and reduces to itself. Normal stacking commutes with
this gluing, so a composite of supported projections is again a
supported projection. In top degree the same operation is bilinear
composition of vectors in \eqref{eq:general-top-hom}. Juxtaposition
defines the other available compositions when the side supports
match. Rotation reverses source and target and supplies the geometric
duality operations. Associativity, units, and interchange for a fixed
gluing pattern follow from the disk-operad axioms and the corresponding
boundary-fixing identifications of product disks.

Idempotent completion means retaining these projected carriers as
morphisms, rather than leaving their projections as endomorphism
labels of the original carriers. Concretely, a finite-dimensional
supported algebra has a decomposition
\[
 A\cong\bigoplus_a M_{n_a}(\C),\qquad
 1_A=\sum_a\sum_{r=1}^{n_a}p_{a,r}.
\]
The carrier is replaced by the formal direct sum of the projected
carriers $p_{a,r}$. A projection which is not primitive is split in
the same way. For top morphisms between finite direct sums, one uses
matrices of supported vectors; composition is matrix multiplication
with the entries composed by gluing. This describes the additive
idempotent-completion operation, including its identities and Hom
spaces, without identifying distinct minimal projections merely
because they occur in matrix algebras of the same size.

\subsection{Annular equivalence and the finiteness condition}
For $0\leq j\leq2$, fix the actual stratified side boundary
$S^{j-1}$. Let $D_{\mathrm{in}}^j$ and $D_{\mathrm{out}}^j$ be two
fillings of this boundary. The annular space consists of labelled
diagrams on
\[
 D^j\times\bigl(D^{3-j}\setminus
              \operatorname{int}(\tfrac12D^{3-j})\bigr),
\]
with the prescribed side boundary, inner product boundary of type
$D_{\mathrm{in}}^j$, and outer product boundary of type
$D_{\mathrm{out}}^j$, modulo local null vectors. Filling the inner
normal disk defines a linear map
\[
 T:A(D_{\mathrm{in}}^j\times D^{3-j})
      \longrightarrow A(D_{\mathrm{out}}^j\times D^{3-j}).
\]
Radial gluing composes these maps. This is the annular algebroid of
\cite[Definitions 5.28--5.31]{liu}.

\begin{defi}[Annular equivalence]\label{def:general-annular}
Two primitive projected carriers $p$ and $q$ with the same side
boundary are annular equivalent if there are annular operations in
the two directions satisfying $T(p)=q$ and $U(q)=p$.
When lower-face supports have been specified, the annular operations
must respect those supports. The full annular relation allows all
tangles of the chosen local-shape theory.
\end{defi}

This is \cite[Definition 5.32]{liu}, with the directions of the maps
written explicitly. Reflexivity, symmetry, and transitivity follow
from the identity annulus, exchanging the two maps, and composition.
The definition concerns the selected projections: it does not say
that $T$ and $U$ are inverse on their whole carrier algebras. In
particular, an annular calculation is not, by itself, a license to
replace an entire carrier in every tensor product. We do not use a
comparison with ordinary Morita equivalence.

\begin{defi}[Complete finiteness]\label{def:general-cf}
The sphere algebra is $3$-finite if each $V(S^2)$ is
finite-dimensional. For $j=0,1,2$, it is $j$-finite if, for every
fixed actual stratified boundary $S^{j-1}$, there are finitely many
annular-equivalence classes of indecomposable $j$-morphisms filling
it. It is completely finite if all four conditions hold
\cite[Definition 5.37]{liu}.
\end{defi}

Local finite-dimensionality permits the finite decomposition of each
fixed stacking algebra. Complete finiteness additionally controls
the number of representatives as the filling carrier varies. The
latter is the relevant condition for the surgery sums in
\cite{liu}; the former alone cannot make those sums finite.

For comparison with the normalization used later, the original
framework defines $\mu(\alpha_2)=1$ for an indecomposable
$2$-morphism and then recursively sets
\begin{equation}\label{eq:source-global-dimension}
 \mu(\alpha_j)=\sum_{[\beta]}
       \frac{\Tr(\beta)^2}{\mu(\beta)},\qquad j=1,0,
\end{equation}
where $\beta$ runs over annular representatives of indecomposable
$(j+1)$-morphisms from $\alpha_j$ to itself
\cite[Definition 5.23]{liu}. The required denominators must be
nonzero. Without complete finiteness, this expression need not be
a finite sum. In particular, assigning $\mu(\alpha_0)=k$ in our
graph-relative construction is a choice of modified surgery
normalization; it is not an assertion that an infinite instance
of \eqref{eq:source-global-dimension} equals $k$.

\begin{rmk}[Scope of the categorical identification]\label{rmk:completion-scope}
The construction above recalls the geometric idempotent-completion
recipe of \cite[Section 5]{liu}. Its Definition~5.43 uses the name
``spherical $3$-category'' with complete finiteness and strong
semisimplicity; the geometric recipe can also be studied without
these finiteness assumptions, as explained there. Here it specifies the local projected carriers,
support spaces, and gluing operations. In Sections~\ref{sec:local}
and~\ref{sec:tensors} we compute all annular classes required for
the standard simplex labels, the common images of the collar
projections, and the induced sphere tensors. These statements concern
the geometric completion just defined. They do not require a comparison
between abstract models of higher categories.
\end{rmk}

\section{The nonintersecting \texorpdfstring{$S^3$}{S3}-algebra and its local morphisms}\label{sec:local}

We return to the restriction in \cite[Remark~9.12]{liu}. At a fixed
boundary the gluing pairing has finite rank. To see how infinitely
many edge labels can nevertheless arise, we must compare projections
on different carriers.
We first construct the sphere algebra, then compute its $3$-morphism
spaces and its two product-carrier algebras. Their primitive projections
give the $2$- and $1$-morphisms of the local completion. The subsequent
annular calculations specify the operations used to compare them.
Theorem~\ref{thm:realization} identifies the local spaces entering the
state sum. Lemma~\ref{lem:tensor} then computes their contraction.

\subsection{The surface operad and sphere functional}
All surfaces are compact locally flat PL surfaces with disjoint components.
Boundary parametrizations and collars are fixed. Smooth pictures in the
figures represent these PL configurations.

\begin{defi}[The surface picture algebra]\label{def:sphere-algebra}
The boundary objects of $\mathcal O_{\rm surf}$ are parametrized pairs
$(S^2,C)$, where $C\subset S^2$ is a finite disjoint union of PL circles,
including the empty union. An operation from $C_1,\ldots,C_r$ to $C_0$
is a compact properly embedded locally flat surface in a $3$-ball with
the interiors of $r$ disjoint parametrized balls removed. Its boundary
on the $i$th sphere is $C_i$; in the prescribed collars it is a product.
Operations are taken up to ambient PL isotopy fixing these collars.
Substitution is gluing along the parametrized spheres, and the identity
is the product surface $C\times[0,1]$ in the spherical shell.

Let $\mathcal F(C)$ be the free complex vector space on proper surface
pictures $S\subset D^3$ with boundary $C$, modulo ambient isotopy fixing
the boundary collar. Substitution defines multilinear maps
\[
 \pi(T):\bigotimes_{i=1}^r\mathcal F(C_i)\longrightarrow\mathcal F(C_0).
\]
The empty surface in an unmarked ball is the nullary unit. An
orientation-preserving boundary reparametrization acts by extending
productwise over the collar and then over the ball, and pushing forward
the picture; two extensions differ by a boundary-fixed ball
homeomorphism and give the same isotopy class.

On closed surface pictures in $S^3$, define the linear functional
$Z$ by~\eqref{eq:sphere}. Let $K_C$ be the radical of the opposite-ball
gluing pairing and put
\[
 K_C=\{x\in\mathcal F(C):Z(x\cup_C y)=0
             \text{ for every opposite filling }y\},\qquad
 \mathcal V(C)=\mathcal F(C)/K_C.
\]
The \textbf{nonintersecting $S^3$-algebra} is the resulting pair
$(\mathcal V,Z)$, with its induced surface-tangle operations.
\end{defi}

\begin{prop}[Verification of the sphere-algebra axioms]\label{prop:sphere-descent}
The surface-tangle maps make $\mathcal F$ a unital $D^3$-algebra.
The functional $Z$ is invariant under orientation-preserving PL
homeomorphisms of the decorated sphere. The family $K_C$ is an operadic
ideal, so $(\mathcal V,Z)$ is a nondegenerate $S^3$-algebra in the sense
of Definition~\ref{def:Sn-algebra}. Reflection of pictures and complex
conjugation of coefficients induce its antilinear reflection.
This algebra is reflection positive and finite dimensional at each
fixed boundary.
\end{prop}
\begin{proof}
Gluing parametrized product collars is associative and has the stated
product shell as identity. Pushing all pieces forward by a compatible
homeomorphism commutes with gluing. These statements verify the
substitution, unit, and covariance axioms of the disc algebra.
The numbers $b_0(\Sigma)$ and $\chi(\Sigma)$ are homeomorphism invariants,
so $Z$ has the required spherical invariance and $Z(\varnothing)=1$.

To check the ideal assertion directly, close the output of an operation
against an opposite filling. If one input is null, the operation, its
other filled inputs, and the opposite filling form a filling of the
complementary ball for that input. Its evaluation is zero. The same
argument shows that evaluating a sphere with quotient-vector labels is
independent of their representatives and is compatible with replacing a
labelled ball by the value of its tangle. Thus the functional on
$\mathcal V$-labelled spheres is well defined. Nondegeneracy follows
from the definition of $K_C$.

Reflection commutes with substitution after reflecting the tangle and
conjugates the sphere evaluation. It therefore preserves the radicals.
Lemma~\ref{lem:colors} identifies the reflected pairing with an ordinary
positive inner product and computes its finite rank. This proves the
last two assertions without a complete-finiteness assumption.
\end{proof}

According to the completion procedure in Section~\ref{sec:framework},
$\mathcal V(C)$ is a top-degree local morphism space; specified source
and target projections select its supported subspace. Before imposing
such supports, we compute the whole space. This separates a boundary
picture from a completed lower morphism.

\subsection{The 3-morphism spaces}
\begin{lem}[Color coordinates]\label{lem:colors}
Suppose $c=|C|>0$. Let $c_{\rm cl}(S)$ be the number of components of $S$
without boundary. For $s\in\{\pm1\}^{C}$ set
\begin{equation}\label{eq:colors}
 \Phi_S(s)=2^{c_{\rm cl}(S)-\chi(S)/4}
 \ind_{\text{circles on the same component of }S\text{ have equal colors}}.
\end{equation}
Then
\[
 \langle S,S'\rangle=\sum_s\overline{\Phi_S(s)}\Phi_{S'}(s).
\]
Thus $\Phi$ identifies $\mathcal V(C)$ with all functions invariant under
simultaneous reversal $s\mapsto-s$, and $\dim\mathcal V(C)=2^{c-1}$.
For $C=\varnothing$, the quotient is $\C$, with the empty picture of norm one.
\end{lem}
\begin{proof}
Form the bipartite incidence graph whose vertices are the components of
$S$ and $S'$ meeting the boundary, and whose edges are the circles in $C$.
Compatible colors are constant on each connected component of this graph.
Each such component becomes a closed component after gluing, and contributes
two color choices. Components originally disjoint from $C$ contribute
$2^{c_{\rm cl}(S)+c_{\rm cl}(S')}$. Euler characteristic is additive under
gluing along circles. The resulting expression is exactly
$2^{b_0(\overline S\cup_C S')-\chi(\overline S\cup_C S')/4}$.

For surjectivity, choose disjoint boundary-parallel disks bounded by $C$.
Nested circles are filled at different collar depths. The adjacency graph
of complementary regions is a tree. Its edges are the disks; hence the
graph joining disks incident to a common complementary region is connected.
Choose a spanning tree in the latter graph. Its edges can be represented
by disjoint thin tubes, with distinct attaching disks, inside the appropriate
complementary regions. Indeed, a finite family of paths in a three-dimensional
region can be moved relative to its distinct endpoints to be embedded and
pairwise disjoint, and then thickened.

If a subset $A$ of the tree edges carries ordinary tubes, the resulting
surface has Euler characteristic $c-2|A|$. Dividing each tube by $\sqrt2$
therefore gives the coordinate function
\[
 2^{-c/4}\prod_{(i,j)\in A}\ind_{s_i=s_j}.
\]
Replacing selected factors by $1-\ind_{s_i=s_j}$ gives, for each tree word,
$2^{-c/4}$ times the indicator of one orbit $\{s,-s\}$. All orbits occur,
so these pictures span every invariant function. This also proves that the
radical is precisely $\ker\Phi$. When $C$ is empty, gluing is disjoint union
and the pairing is the product of the two evaluations, giving a one-dimensional
quotient with the stated normalization.
\end{proof}

The colors in Lemma~\ref{lem:colors} are coordinates for a proof. They are
not additional decorations of the surface model. In particular, the formula
applies to arbitrary surface pictures, not only to the tree representatives
used to prove surjectivity.

\subsection{Red membranes and a spherical basis}
Let $D$ denote a local picture without a connecting tube, and let $H$
denote the picture obtained by removing one small disk from each of the
two sheets and joining the new circles by a tube. The \textbf{red membrane}
is the linear combination
\begin{equation}\label{eq:raw-membrane}
 R:=\mathpic[1.8cm]{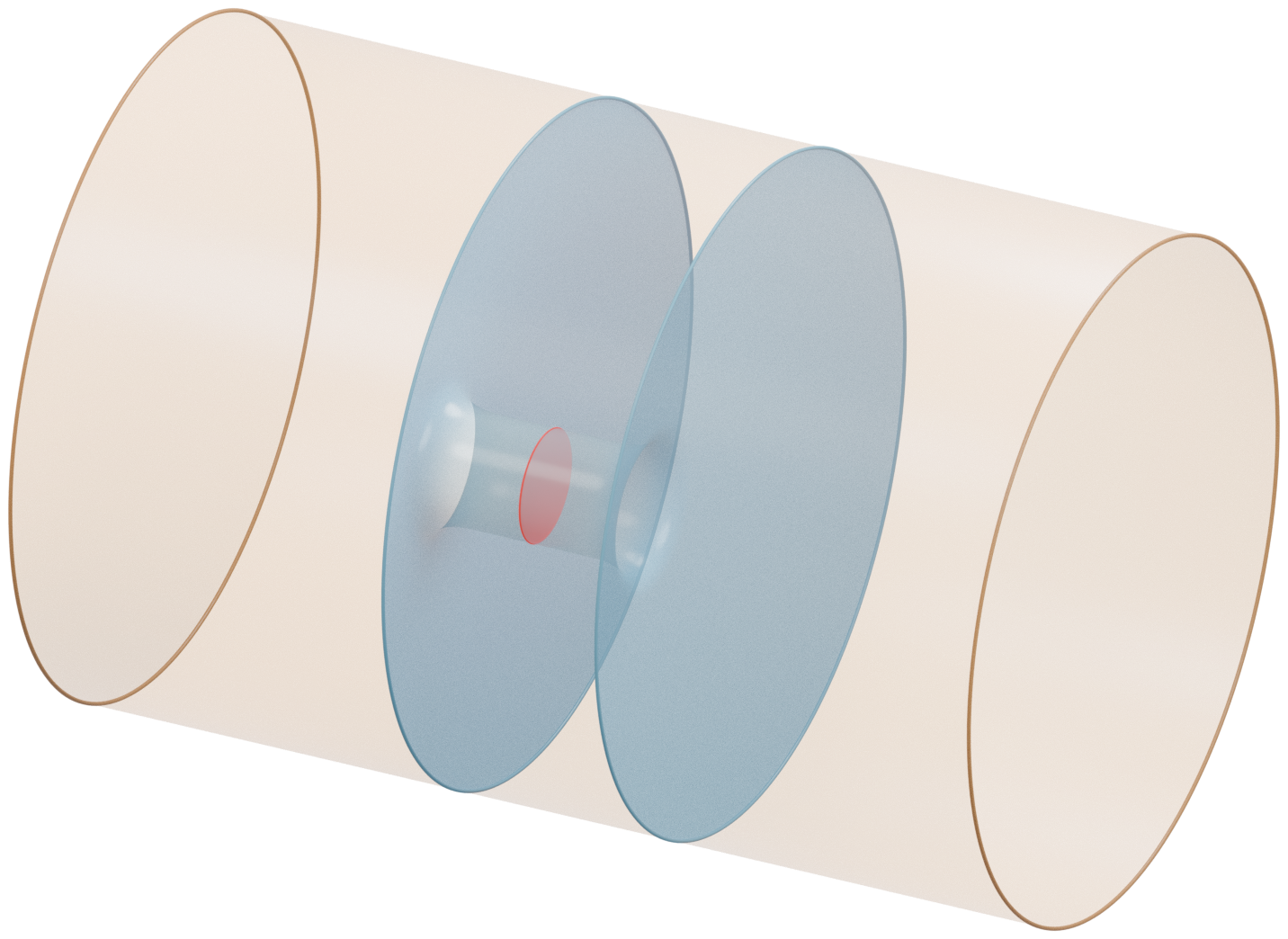}
 =\sqrt2\,\mathpic[1.8cm]{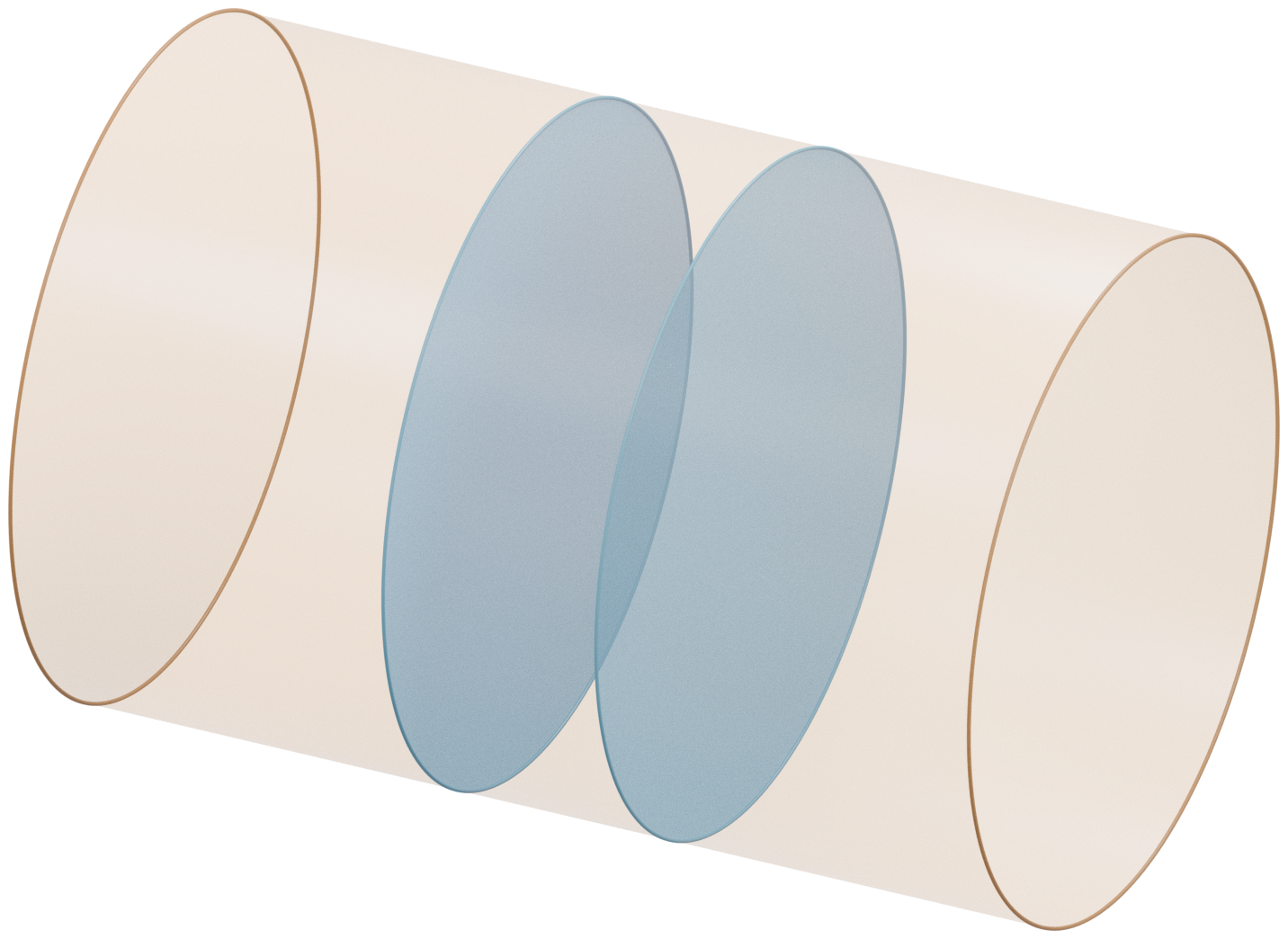}
 -\mathpic[1.8cm]{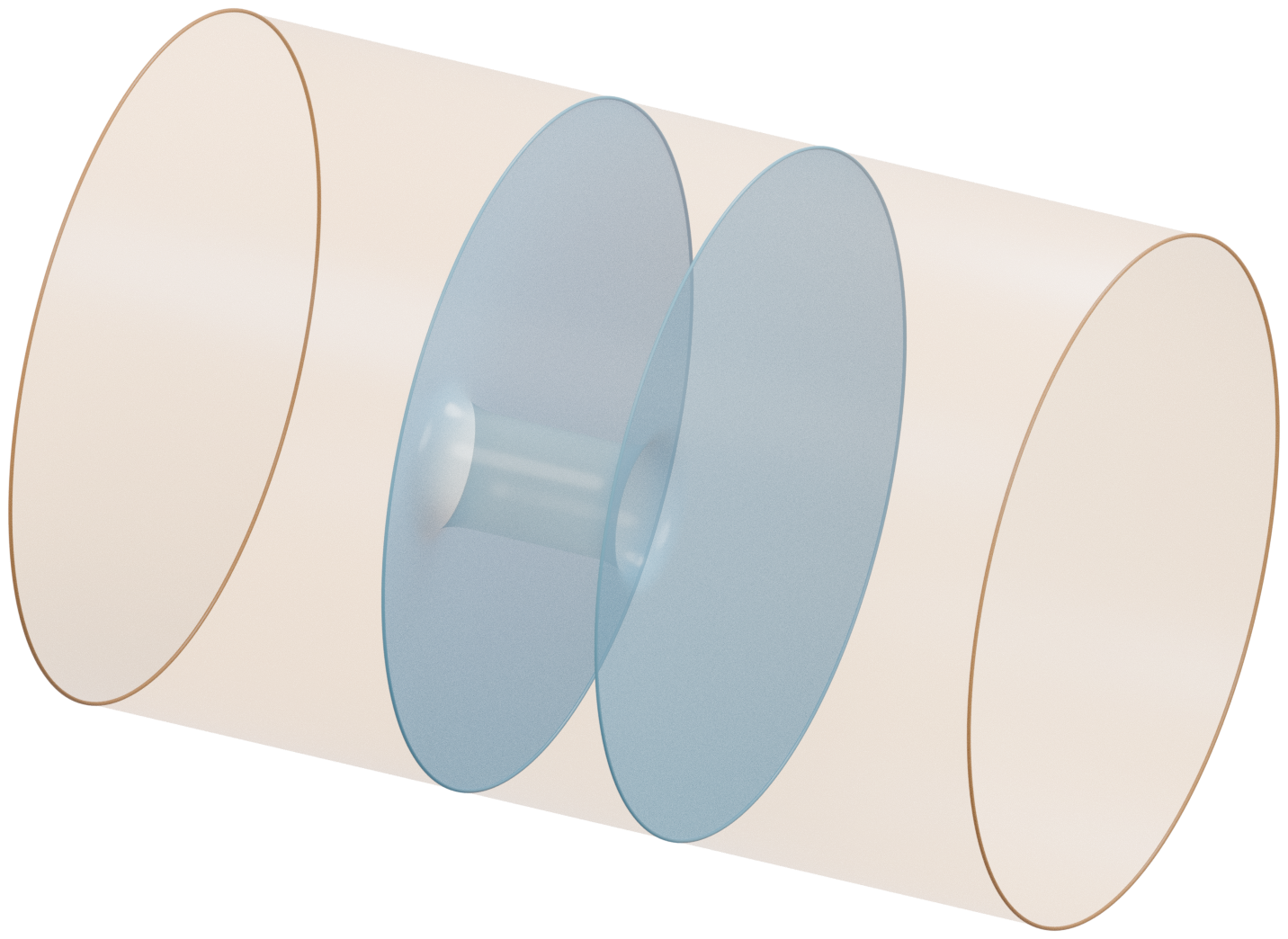}.
\end{equation}
It is drawn as a thin red membrane in the middle of the pale tube.
An unmarked tube denotes the unnormalized picture $H$. A red membrane is therefore
a graphical abbreviation for a linear combination, not an extra embedded
surface. The normalized binary choices are
\begin{equation}\label{eq:normalized-connectors}
 0=\frac{H}{\sqrt2},\qquad
 1=\frac{R}{\sqrt2}=D-\frac{H}{\sqrt2}.
\end{equation}
Thus a diagram with $r$ binary slots, drawn using unnormalized $H$ and $R$, must be
multiplied by $2^{-r/2}$ to represent the normalized binary diagram.

\begin{coro}[Spherical orthonormal basis]\label{coro:sphere-onb}
Choose a disk adjacency tree as in Lemma~\ref{lem:colors}, with $c-1$ slots.
For each binary word, use the unnormalized tube $H$ at a $0$ slot and the red membrane
$R$ at a $1$ slot. Multiplication of every resulting unnormalized diagram by
$2^{-c/4}$ gives an orthonormal basis of $\mathcal V(C)$.
\end{coro}
\begin{proof}
The normalized binary tree diagram has coordinate
$2^{-c/4}\ind_{\{s,-s\}}$. Replacing its $c-1$ normalized slots by unnormalized
slots multiplies it by $2^{(c-1)/2}$. After the stated external factor,
the coordinate is $2^{-1/2}\ind_{\{s,-s\}}$. Its squared norm is one,
and distinct words have disjoint supports. Lemma~\ref{lem:colors} gives
completeness.
\end{proof}

\begin{figure}[htbp]
\centering
\includegraphics[height=6.0cm]{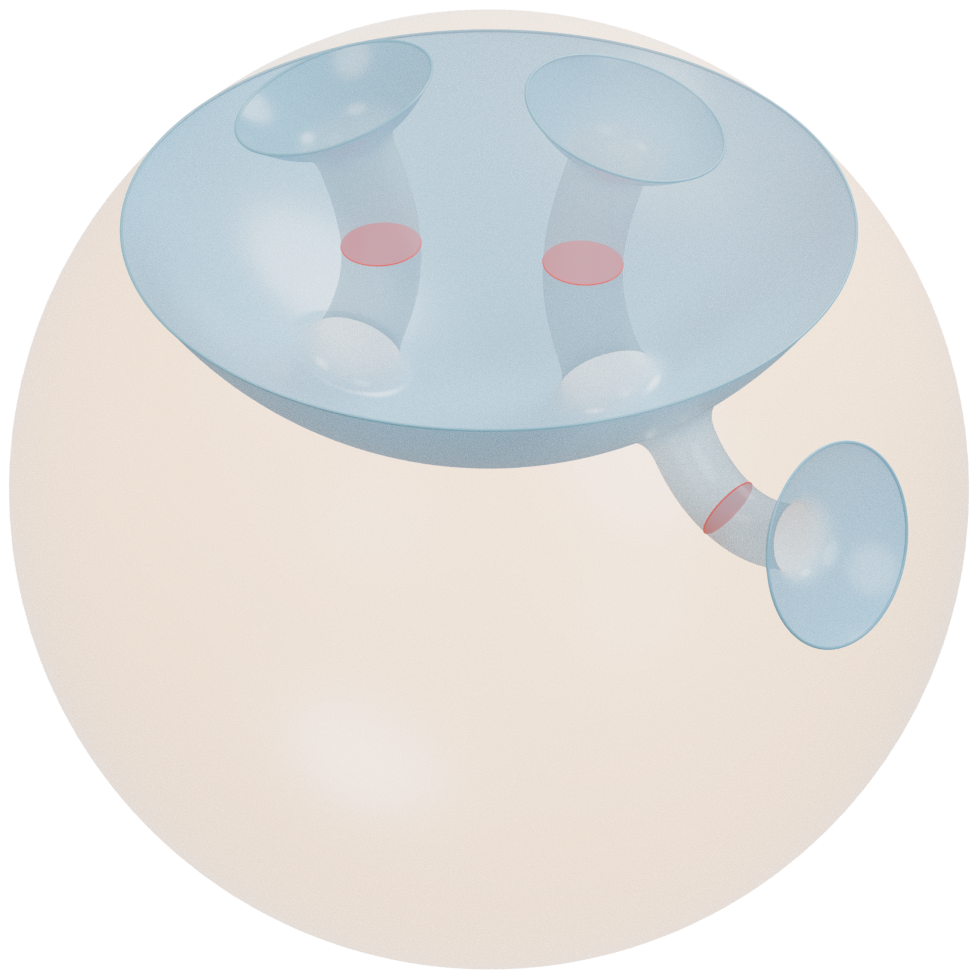}
\caption{A four-circle $3$-morphism boundary: one large circle contains two
small circles, and another circle lies outside it. The displayed three-slot
picture uses a red membrane in every slot; one half of this picture is the
basis vector $u_{111}$. Replacing each membrane independently by an ordinary
tube gives the eight tree words of Corollary~\ref{coro:sphere-onb}.}
\label{fig:sphere-basis}
\end{figure}
\subsection{The algebras \texorpdfstring{$A(D^2\times D^1)$}{A(D2 x D1)}}
\begin{defi}[Fixed planar carrier]\label{def:planar-carrier}
A \textbf{planar carrier} consists of the following data:
\begin{itemize}
\item a disk $D^2$ with $2q$ fixed ordered boundary points and a fixed collar;
\item a compact PL one-dimensional submanifold $\gamma\subset D^2$.
\end{itemize}
These data satisfy the following properties:
\begin{itemize}
\item $\gamma$ is a disjoint union of $q$ proper arcs with exactly the
prescribed endpoints and $\ell$ circles in the interior;
\item all components are disjoint and agree with the prescribed collar near
the boundary; arbitrary nonintersecting nesting is allowed.
\end{itemize}
Let $A_\gamma=A(\gamma\times D^1)$ be the sphere quotient for the boundary
\[
 (\gamma\times\{0,1\})\cup(\partial\gamma\times I)
 \subset\partial(D^2\times I),
\]
with multiplication given by stacking in the $D^1$ direction,
gluing along the common $D^2$ face, involution by reflection,
and trace $\Tr(x)=\langle I,x\rangle$, where $I=\gamma\times I$ is the
identity picture. The multiplication descends to the quotient by the
coordinate calculation in the following theorem.
\end{defi}

Each arc contributes one circle to the spherical boundary, while each
interior circle contributes two. Thus the number of spherical boundary
circles is $q+2\ell$. The identity has $q+\ell$ components: $q$ disks and
$\ell$ annuli. In a matrix-unit picture the annuli may instead be replaced
by separate upper and lower caps. The resulting elements are not the identity.

\begin{thm}[Fixed-carrier algebras and their traces]\label{thm:local-algebras}
The algebra $A_\gamma$ is a finite-dimensional $*$-algebra with faithful
positive trace. If $q\geq1$, then
\begin{equation}\label{eq:arc-algebra}
 A_\gamma\cong\bigoplus_{\sigma\in\{\pm1\}^{q-1}}M_{2^\ell}(\C),
 \qquad
 \Tr(x)=2^{1-q/2}\sum_\sigma\operatorname{tr}(x_\sigma).
\end{equation}
If $q=0$ and $\ell\geq1$, then
\begin{equation}\label{eq:circle-algebra}
 A_\gamma\cong M_{2^{\ell-1}}(\C)\oplus M_{2^{\ell-1}}(\C),
 \qquad \Tr=\operatorname{tr}\oplus\operatorname{tr}.
\end{equation}
For the empty carrier, $A_\varnothing=\C$ with its usual trace.
\end{thm}
\begin{proof}
First suppose $q\geq1$. Fix the color of one arc to be $+1$, thereby
choosing one representative of each simultaneous reversal orbit. Write
$\sigma$ for the remaining arc colors and $a,b\in\{\pm1\}^\ell$ for the
upper and lower circle colors. Lemma~\ref{lem:colors} says that the
coordinates $\Phi_x(\sigma;a,b)$ are arbitrary.

In a composite, the arc colors must agree and the intermediate circle
colors are summed. Since $\chi(\gamma)=q$, gluing gives
\[
 \Phi_{xy}(\sigma;a,c)=2^{q/4}
       \sum_b\Phi_x(\sigma;a,b)\Phi_y(\sigma;b,c).
\]
The summation supplies exactly two choices for each newly closed interior
component. The identity coordinate is $2^{-q/4}\delta_{ab}$. Hence the
matrices $2^{q/4}\Phi_x(\sigma;-,-)$ have ordinary matrix multiplication
and identity, and reflection is conjugate transpose. This proves that the
radical is a two-sided ideal and establishes the algebra isomorphism.
Restoring the two representatives of each reversal orbit in the sphere
pairing gives
\[
 \langle x,y\rangle
 =2^{1-q/2}\sum_\sigma\operatorname{tr}(x_\sigma^*y_\sigma).
\]
Taking $x=I$ proves the trace formula and positivity.

For $q=0$, use all upper and lower colors, without fixing a reference
color, and write $K_x(a,b)=\Phi_x(a,b)$. The only constraint is
$K_x(-a,-b)=K_x(a,b)$. Since $\chi(\gamma)=0$, stacking is ordinary
matrix multiplication, the identity is $\delta_{ab}$, and the sphere
pairing is the ordinary matrix trace pairing. Let $J|a\rangle=|-a\rangle$.
The constraint says precisely that $K_x$ commutes with $J$. For $\ell\geq1$,
$J$ exchanges the two elements of each color pair and has equally sized
positive and negative eigenspaces, each of dimension $2^{\ell-1}$.
Lemma~\ref{lem:colors} supplies every matrix commuting with $J$; restriction
to its two eigenspaces gives \eqref{eq:circle-algebra}. The change of basis
is unitary, so the trace is unchanged. For $\ell=0$, there is one empty
color configuration, and the first lemma gives $\C$ separately.
\end{proof}

In the figures, colors relative to a chosen reference are written as binary
indices: $0$ means the same color and $1$ the opposite color. In particular,
the block denoted $1$ in the two-arc example corresponds to $\sigma=-1$
in \eqref{eq:arc-algebra}. This is only an indexing convention.

\begin{prop}[Capped matrix units when an arc is present]\label{prop:capped-units}
Suppose $q\geq1$. Retain the $q$ through disks and cap the upper and lower
circles separately. Choose a legal adjacency tree on these $q+2\ell$
disks. Assign unnormalized $H/R$ slots so that, after fixing a reference arc color,
the tree word specifies arc colors $\sigma$, upper circle colors $a$, and
lower circle colors $b$. Then
\begin{equation}\label{eq:capped-factor}
 E^\sigma_{ab}
   =2^{(1-q-\ell)/2}\,\bigl(\text{unnormalized capped tree diagram}\bigr)
\end{equation}
is the corresponding standard matrix unit in \eqref{eq:arc-algebra}.
Its multiplication and involution are
\[
 E^\sigma_{ab}E^\tau_{cd}
  =\delta_{\sigma\tau}\delta_{bc}E^\sigma_{ad},
 \qquad (E^\sigma_{ab})^*=E^\sigma_{ba}.
\]
The diagonal units form a complete orthogonal family of minimal
idempotents, numbering $2^{q+\ell-1}$, each of trace $2^{1-q/2}$.
All matrix units become an orthonormal basis after multiplication by
$2^{q/4-1/2}$.
\end{prop}
\begin{proof}
Set $c=q+2\ell$. A normalized tree has color coordinate
$2^{-c/4}$ times the chosen orbit indicator. Its $c-1$ unnormalized slots multiply
this by $2^{(c-1)/2}$. Passing to the matrices of
Theorem~\ref{thm:local-algebras} multiplies by $2^{q/4}$. The resulting
single nonzero matrix entry is
$2^{q/4+(c-1)/2-c/4}=2^{(q+\ell-1)/2}$.
This proves \eqref{eq:capped-factor}. The remaining assertions follow
from the matrix product and weighted trace. In particular, a diagonal unit
has one-dimensional corner algebra and is minimal; orthogonality alone
would not prove that assertion.
\end{proof}

One can also construct the diagonal units directly on the identity
$\gamma\times I$. Choose a tree on its $q+\ell$ through components and
use normalized $0/1$ connectors. The identity already imposes $a=b$;
the tree specifies one $(\sigma,a)$, so its matrix is $E^\sigma_{aa}$.
Using unnormalized slots instead requires the same external factor
$2^{(1-q-\ell)/2}$ as in \eqref{eq:capped-factor}. This explains the
relation between the through-annulus and capped presentations without
identifying their surfaces before taking the sphere quotient.

\begin{eg}[Minimal idempotents with arcs]\label{eg:arc-projectors}
The following pictures give selected diagonal units in three different
fixed-carrier algebras. All factors are outside the diagrams:
\begin{align}
 A_{(3,0)}&\cong\C^4,&
 p_{11}&=\frac12\,\mathpic[2.1cm]{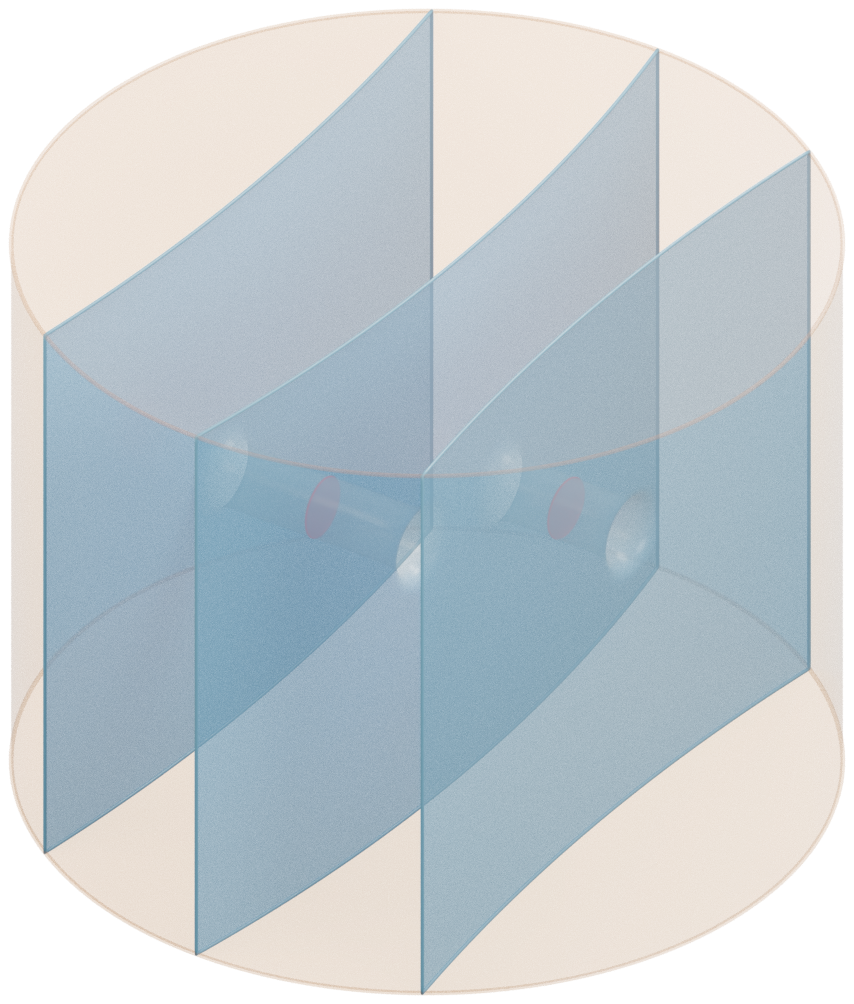},\label{eq:example-q3l0}\\
 A_{(1,1)}&\cong M_2(\C),&
 E_{11}&=\frac1{\sqrt2}\,\mathpic[2.1cm]{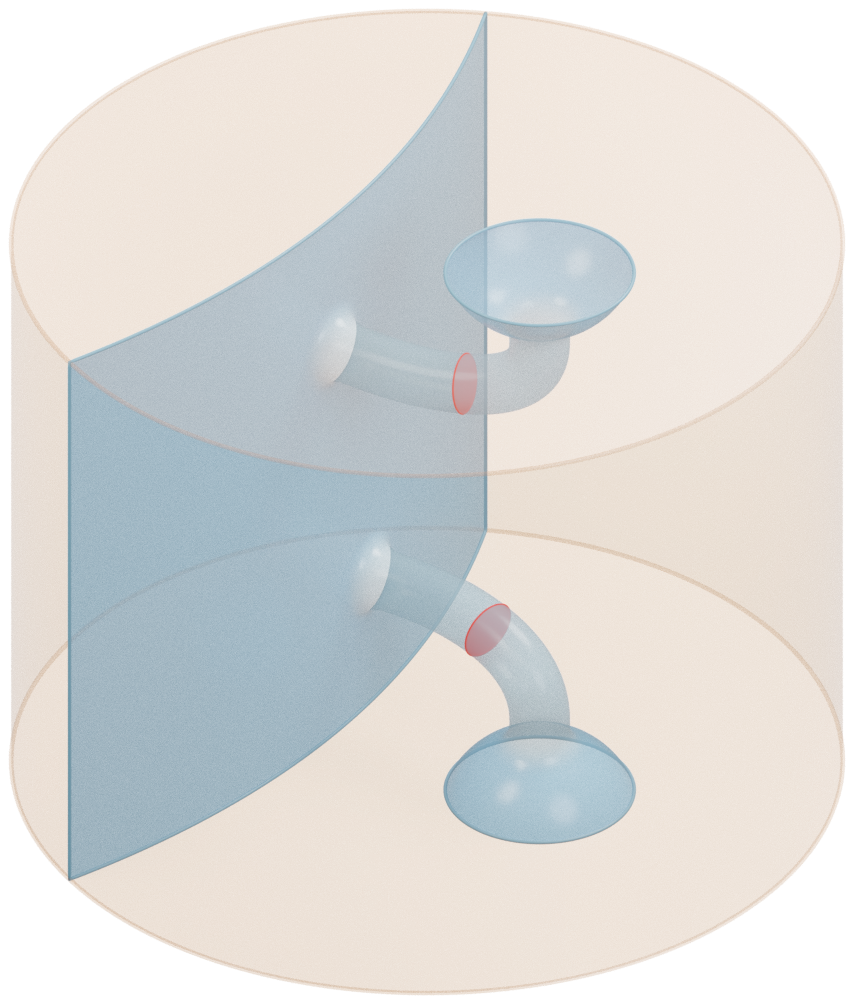},\label{eq:example-q1l1}\\
 A_{(2,1)}&\cong M_2(\C)\oplus M_2(\C),&
 E^{1}_{11}&=\frac12\,\mathpic[2.1cm]{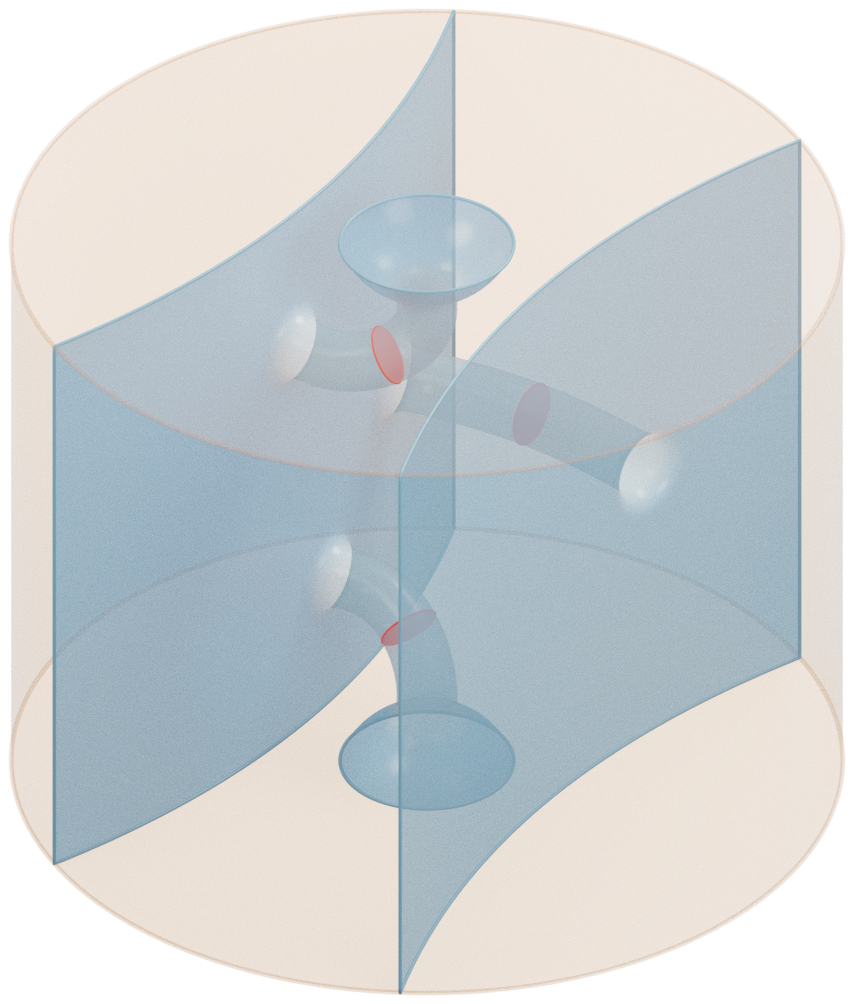}.\label{eq:example-q2l1}
\end{align}
Here the subscript $(q,\ell)$ records the numbers of arcs and circles;
the superscript $1$ uses the binary block convention. The two circle caps
give independent row and column indices. Consequently the diagonal pictures
are minimal idempotents, but they do not span a matrix block of size greater
than one: its off-diagonal matrix units must also be retained.
\end{eg}
\subsection{Pure circles and the reference channel}
When $q=0$, a through arc is not available to fix a common reference color.
The two summands in \eqref{eq:circle-algebra} must therefore be retained.
For one circle, let $I$ be the through annulus and $B$ the pair of
separate upper and lower caps. For the cup--cap and wire diagrams
that motivate the notation below, see \cite[p.~7, Eq.~(5)]{qcs}.

\begin{prop}[The single-circle channel]\label{prop:reference-channel}
The one-circle algebra has basis $I,B$, with
\[
 I^2=I,\qquad IB=BI=B,\qquad B^2=\sqrt2B.
\]
Its two minimal idempotents and their traces are
\begin{equation}\label{eq:reference-projections}
 p_+=\frac{B}{\sqrt2},\qquad
 p_-=I-\frac{B}{\sqrt2},\qquad \Tr(p_+)=\Tr(p_-)=1.
\end{equation}
Define the \textbf{reference wire} by
\begin{equation}\label{eq:reference-wire}
 W:=\mathpic[1.8cm]{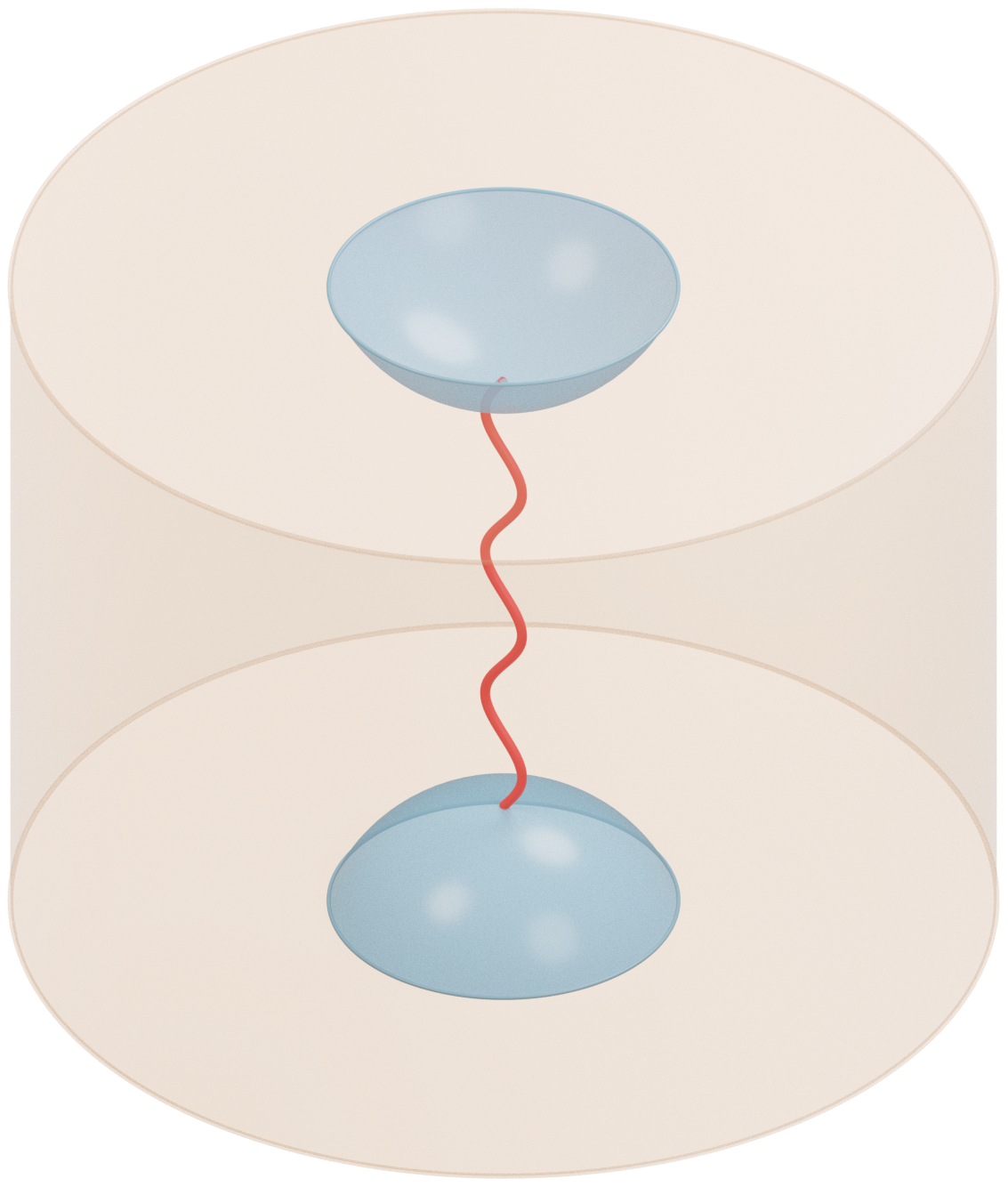}
 =\sqrt2\,\mathpic[1.8cm]{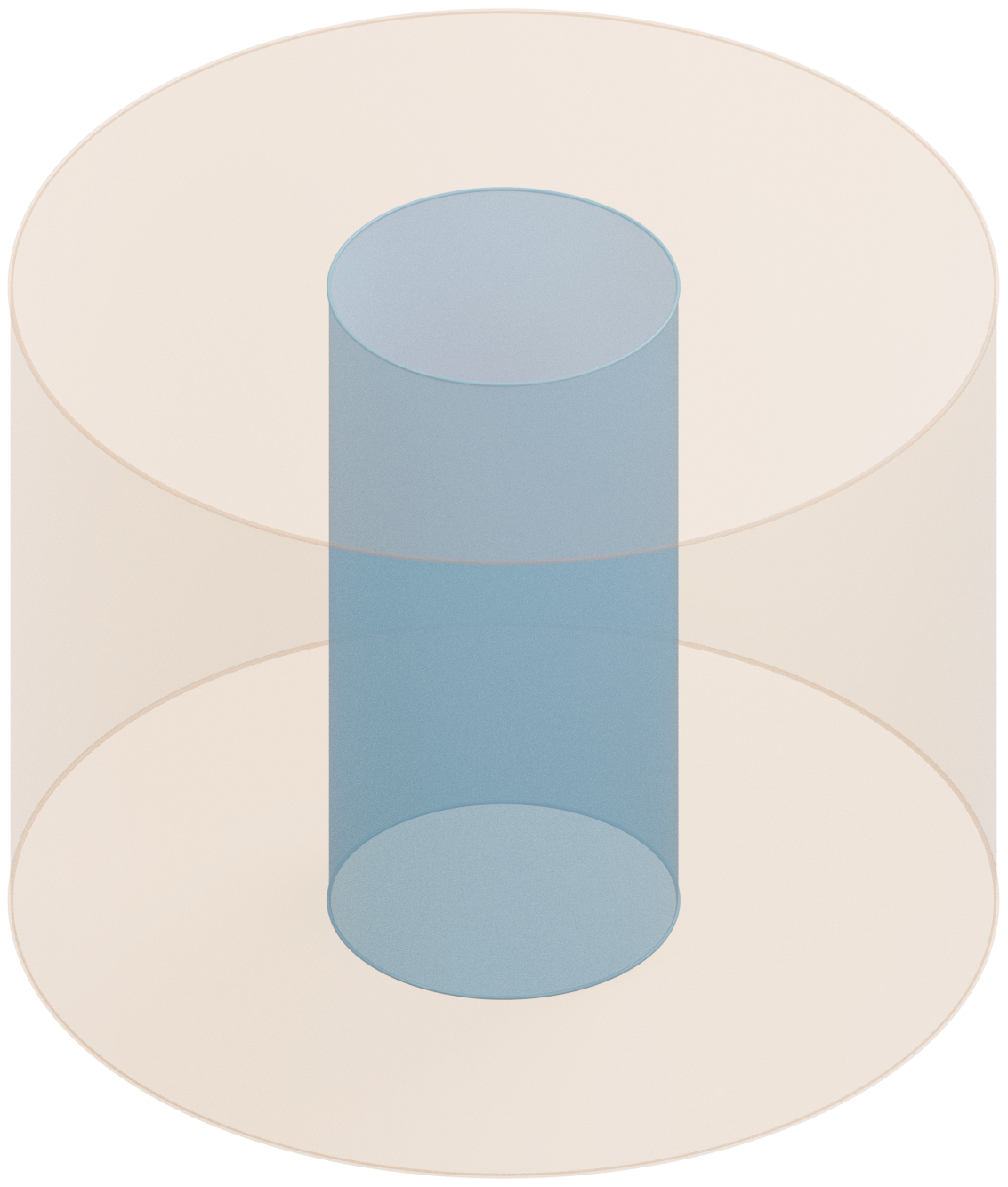}
 -\mathpic[1.8cm]{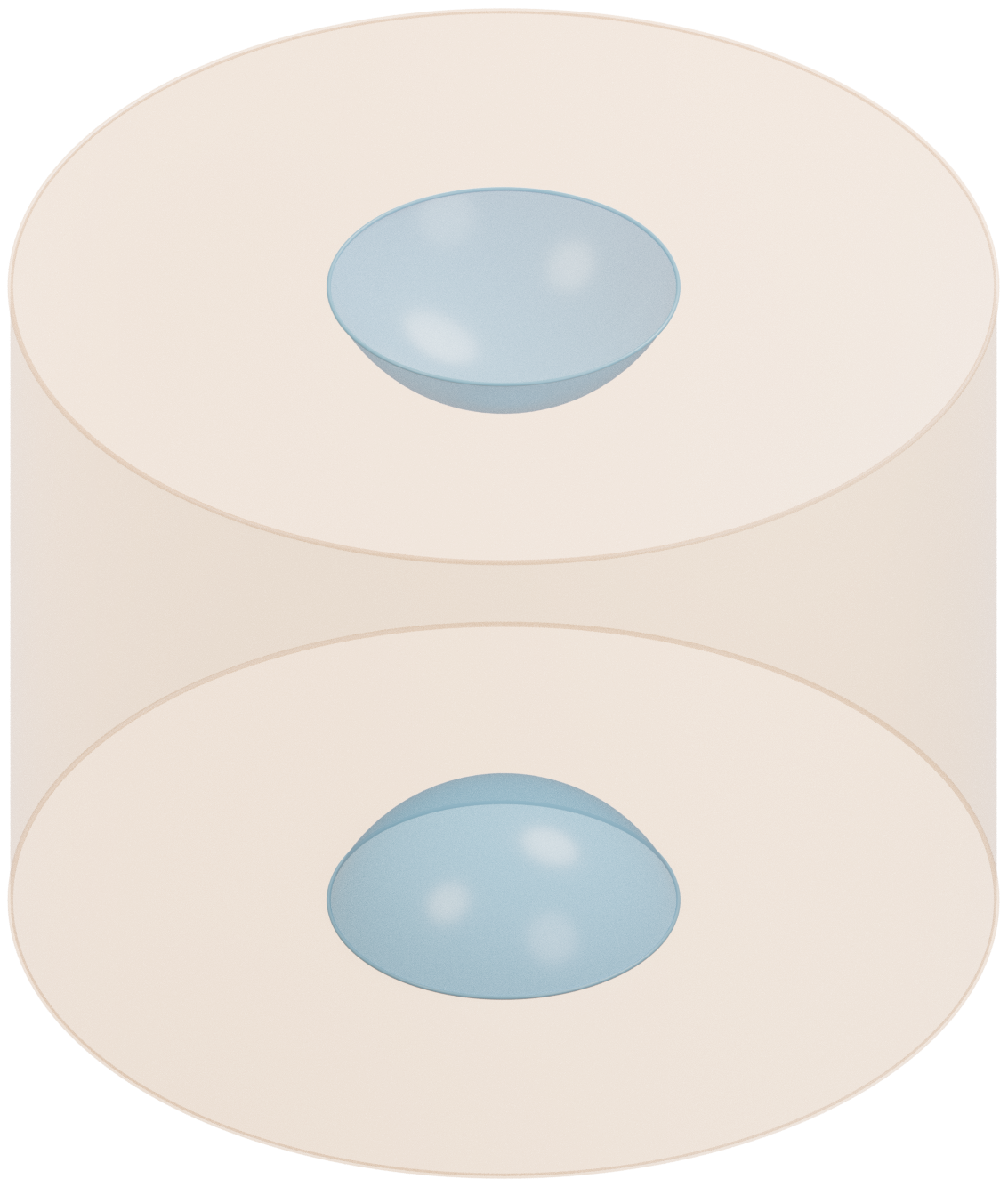}.
\end{equation}
Thus $p_-=W/\sqrt2$. The red wavy line denotes this entire channel,
not an additional embedded line. It has the same color as a membrane but
a different graphical shape and algebraic meaning. This wire is distinct from the red membrane placed
between the reference caps: at that position $D=B$ and $H=I$ in the sphere
quotient, so
\[
 R=\sqrt2B-I,\qquad R^2=I,\qquad p_\pm=\frac{I\pm R}{2}.
\]
\end{prop}
\begin{proof}
Stacking two copies of $B$ produces a closed sphere between the remaining
outer caps, hence $B^2=Z(S^2)B=\sqrt2B$. Closing $I$ gives a torus, while
closing $B$ gives a sphere. Thus $\Tr(I)=2$ and $\Tr(B)=\sqrt2$.
The Gram matrix of $I,B$ is
$\left(\begin{smallmatrix}2&\sqrt2\\\sqrt2&2\end{smallmatrix}\right)$,
which is nonsingular; Lemma~\ref{lem:colors} gives dimension two.
The multiplication table now proves \eqref{eq:reference-projections}.
Both projections are nonzero and span distinct one-dimensional ideals,
so they are minimal. Substituting the definitions of $W$ and $R$ gives
the remaining identities.
\end{proof}

\begin{prop}[Reference-circle matrix units]\label{prop:circle-units}
Suppose $\ell\geq1$. Choose a reference circle and a rooted legal adjacency
tree on the upper caps, and use its reflected copy on the lower caps. The binary words
$\alpha,\beta\in\{0,1\}^{\ell-1}$ specify colors relative to the respective
reference caps. Put unnormalized $H/R$ in the $2(\ell-1)$ side slots and use the
unnormalized reference channel $B$ or $W$, corresponding to $\epsilon=+$ or $-$.
Multiplying the entire diagram by $2^{-\ell/2}$ gives a matrix unit
$E^\epsilon_{\alpha\beta}$ in \eqref{eq:circle-algebra}. These units satisfy
\[
 E^\epsilon_{\alpha\beta}E^\eta_{\gamma\delta}
 =\delta_{\epsilon\eta}\delta_{\beta\gamma}E^\epsilon_{\alpha\delta},
 \qquad
 (E^\epsilon_{\alpha\beta})^*=E^\epsilon_{\beta\alpha}.
\]
All $2^{2\ell-1}$ units form an orthonormal basis for the trace pairing.
The $2^\ell$ diagonal units form a complete family of minimal idempotents.
\end{prop}
\begin{proof}
Let $a_\alpha$ be the upper color word determined by the tree after its
reference color is fixed to $+1$. In the two eigenspaces of $J$ use
\[
 \psi^\epsilon_\alpha
 =\frac{|a_\alpha\rangle+\epsilon|-a_\alpha\rangle}{\sqrt2},
 \qquad \epsilon\in\{+1,-1\}.
\]
These vectors are orthonormal within each eigenspace. Every unnormalized side
slot contributes $\sqrt2$ times its equality or inequality constraint.
For the $B$ channel, the four allowed pairs of reference colors give
matrix entries $2^{\ell/2-1}$. Replacing $B$ by $W$ leaves this value
when the two reference colors agree and changes its sign when they differ:
the $\sqrt2 I$ term doubles the equal-color contribution before the $B$
term is subtracted. Thus the unnormalized diagram has matrix
\[
 2^{\ell/2}|\psi^\epsilon_\alpha\rangle
                 \langle\psi^\epsilon_\beta|.
\]
The external factor gives the claimed standard units. Their multiplication,
involution, inner products and minimality follow from their rank-one
description and the unweighted trace in \eqref{eq:circle-algebra}.
\end{proof}

The formulas depend on the numbers of arcs and circles, not on their
nesting. Nesting does constrain which tubes are geometrically admissible:
one uses legal adjacency trees, not arbitrary straight connections through
other surfaces. In particular, a rooted tree need not be a star.
For five pure circles the algebra is $M_{16}(\C)\oplus M_{16}(\C)$,
of dimension $512$, with $32$ selected diagonal minimal idempotents.
These are the cardinalities of the chosen matrix-unit family and its
diagonal subfamily, not the number of all rank-one projections in the algebra.

\begin{eg}[Minimal idempotents for pure circles]\label{eg:circle-projectors}
For one circle and for a selected diagonal unit with two circles, respectively,
\begin{align}
 p_+&=\frac1{\sqrt2}\,\mathpic[2.1cm]{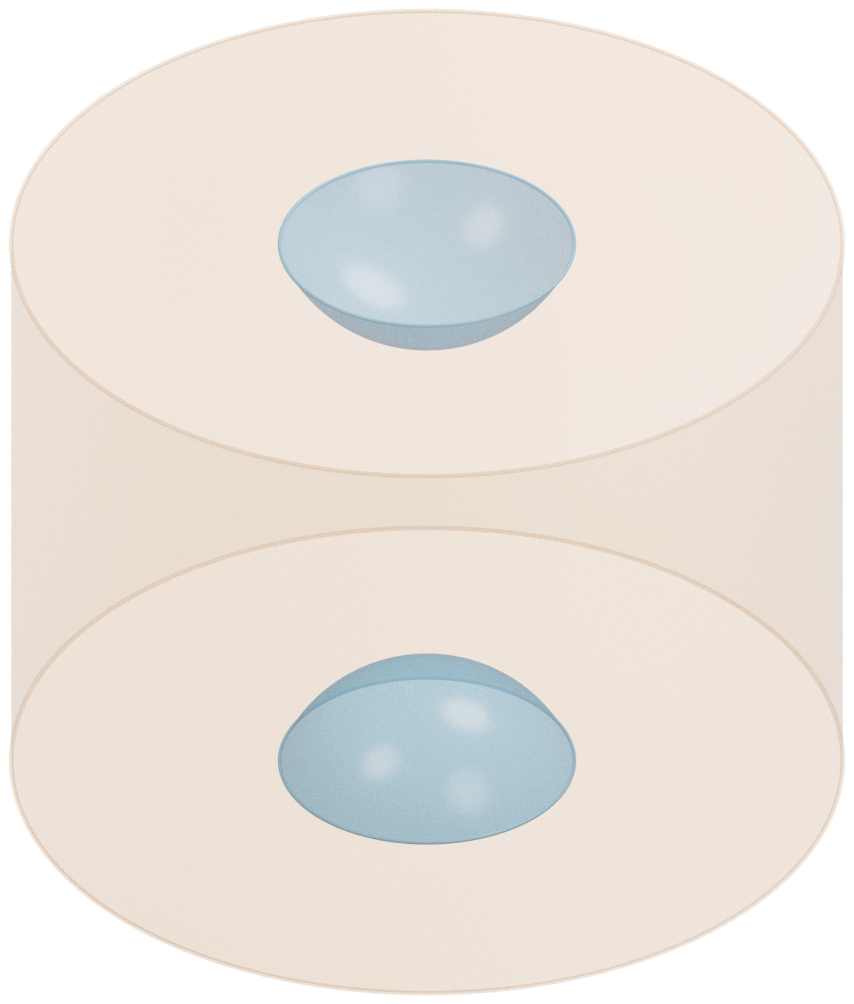},&
 p_-&=\frac1{\sqrt2}\,\mathpic[2.1cm]{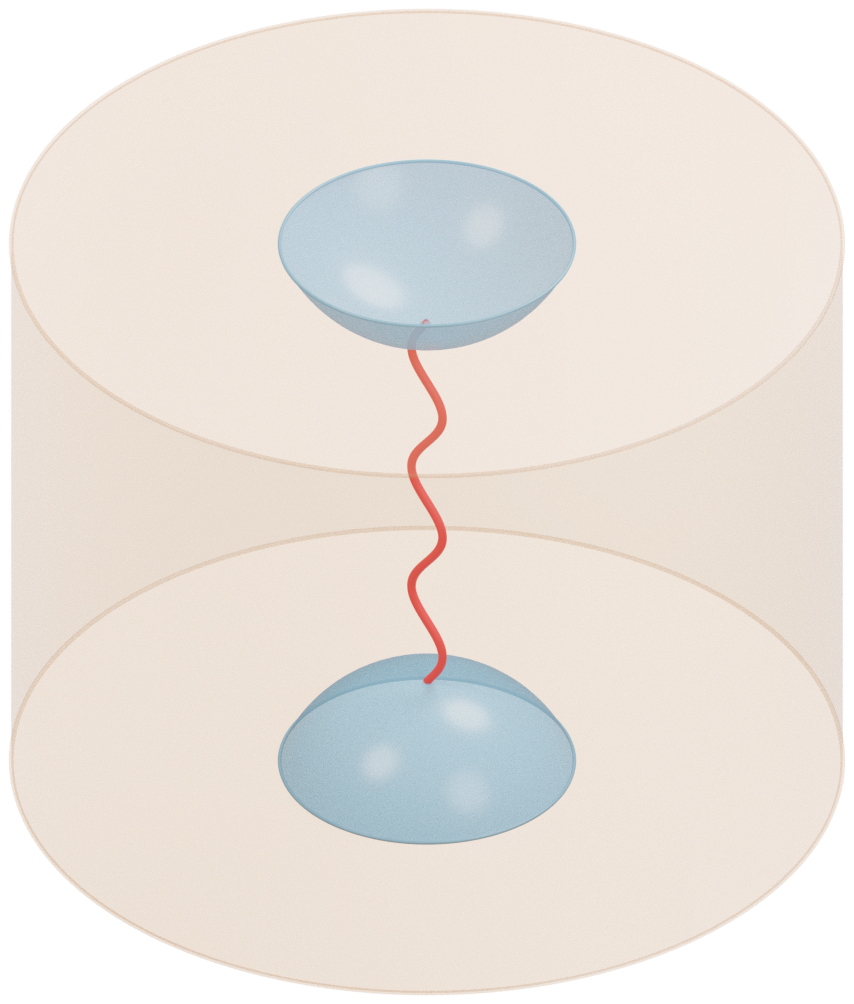},\label{eq:example-one-circle}\\
 E^-_{11}&=\frac12\,\mathpic[2.3cm]{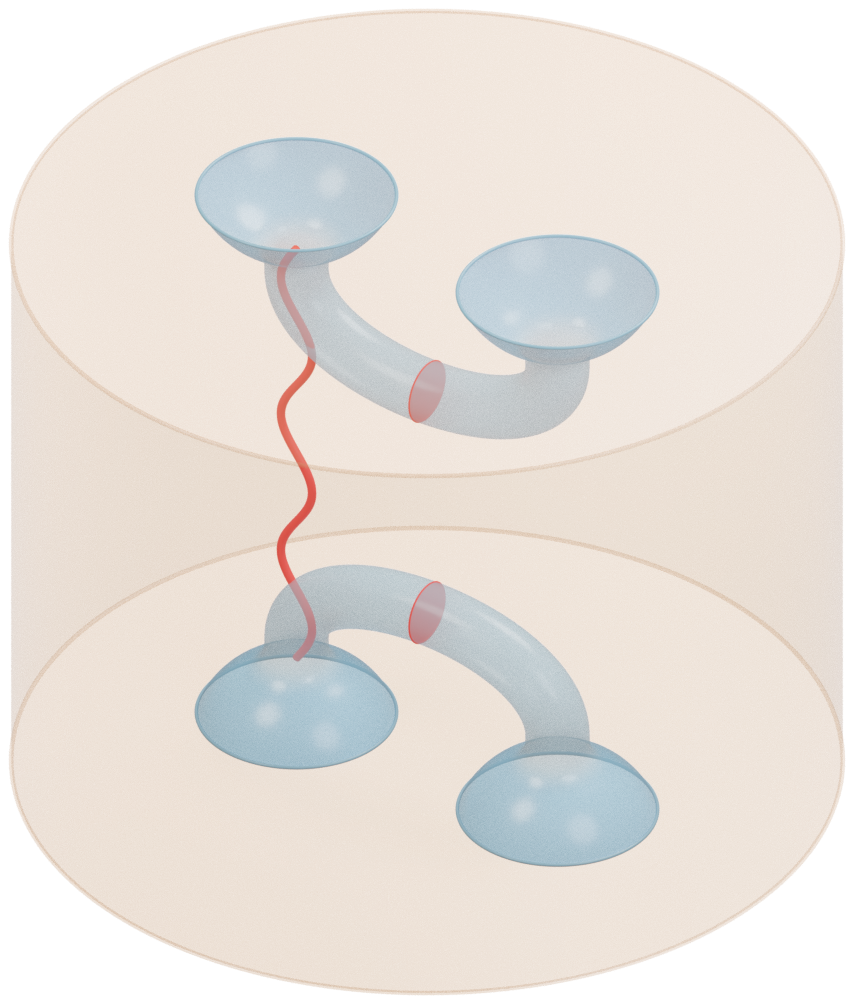}.&&\label{eq:example-two-circles}
\end{align}
The wavy line replaces the whole reference $B$ channel by $W$; the blue
reference caps show where the upper and lower side trees attach. The two
side labels in the last picture are both $1$, so this unit is diagonal.
\end{eg}

\subsection{Annular equivalence of the 2-morphism projections}
We now compare different planar carriers with the same ordered endpoints
and the same endpoint collars. Put one carrier on each hemisphere and join
the endpoints by the fixed side collar. The resulting sphere boundary
defines a $3$-morphism space $\Hom(\gamma,\lambda)$. A minimal idempotent
$p\in A_\gamma$ and $r\in A_\lambda$ select the corner
\[
 \Hom(p,r)=r\Hom(\gamma,\lambda)p.
\]
The support projections act by gluing. Associativity and reflection follow
from Proposition~\ref{prop:sphere-descent}.

\begin{defi}[Top-level annular operations]\label{def:two-annular}
A \textbf{supported annular operation} from $A_\gamma$ to $A_\lambda$
is specified by the following data:
\begin{itemize}
\item a finite family of pairs $a_j\in\Hom(\gamma,\lambda)$ and
$b_j\in\Hom(\lambda,\gamma)$.
\end{itemize}
They satisfy the following compatibility property:
\begin{itemize}
\item all endpoint parametrizations and collars agree with the fixed common
endpoint collar, so the indicated compositions are defined by surface gluing.
\end{itemize}
Its action is
\[
 F(x)=\sum_j a_jxb_j.
\]
Two projections are
\textbf{annular equivalent} if there are such operations $F,G$ in the two
directions with $F(p)=r$ and $G(r)=p$.
\end{defi}

\begin{lem}[Supported annular comparison]\label{lem:two-annular}
The maps in Definition~\ref{def:two-annular} exhaust the actions
of the full normal annulus in Definition~\ref{def:general-annular}
at level two. Two minimal projections are annular equivalent precisely
when $\Hom(p,r)\ne0$. A nonzero comparison can be normalized to an
element $u$ satisfying $u^*u=p$ and $uu^*=r$.
\end{lem}
\begin{proof}
The normal annulus is
$D^2\times(D^1\setminus\operatorname{int}(\tfrac12 D^1))$.
It has two components, both product balls. A surface diagram restricts
to a comparison picture on each, with opposite comparison directions.
Filling the middle interval therefore gives $x\mapsto axb$.
Conversely any such pair with the prescribed side collars gives an
annular diagram. Expand vector labels in surface representatives and
use Proposition~\ref{prop:sphere-descent} to pass to the quotient.
Lower projections restrict the two descriptions to the same corners.
This proves equality of the induced actions without requiring their
representation to be faithful.
For nonzero $h\in\Hom(p,r)$, minimality gives $h^*h=cp$ and $hh^*=dr$.
Closing the same picture in the two orders gives
\[
 \Tr_\gamma(h^*h)=\langle h,h\rangle=\Tr_\lambda(hh^*).
\]
The middle expression and the traces of the nonzero projections are
strictly positive, so $c,d>0$. Associativity gives
$(hh^*)h=h(h^*h)$, hence $c=d$. Thus $u=h/\sqrt c$ has the asserted
properties. The supported annular operations $x\mapsto uxu^*$ and
$y\mapsto u^*yu$, obtained by gluing the two comparison pictures along the
annulus, send $p$ to $r$ and $r$ to $p$.
Conversely, if $F(p)=r$, then $rF(p)r=\sum_j(ra_jp)(pb_jr)=r$.
At least one $ra_jp$ is nonzero. Hence $\Hom(p,r)\ne0$.
The statement is about these supported
spherical operations; no presentation of additional higher operations is
being assumed.
\end{proof}

For $q>0$ fix cyclically ordered endpoints $1,\ldots,2q$. If $P$ is a
noncrossing matching, call an endpoint word $s\in\{\pm1\}^{2q}$
\textbf{compatible with $P$} when it is constant on each matched pair.
Write $\Omega(P)$ for these words modulo simultaneous sign reversal and
\[
 \Omega_q=\bigcup_{P\text{ noncrossing}}\Omega(P).
\]
This is a union of sets, so a word realized by two matchings occurs only once.

\begin{thm}[Annular classes with nonempty endpoint boundary]\label{thm:two-annular-classes}
Fix $2q>0$ endpoints and do not impose additional $1$-morphism collar
projections. The simple $2$-morphism classes in the above calculus are
indexed by $\Omega_q$. Each has a representative on a carrier without
circles, of trace $d_q=2^{1-q/2}$. Within one fixed carrier there are
$2^{q-1}$ classes, while over all carriers there are
\[
 |\Omega_q|=\frac12\binom{2q}{q}.
\]
For circle-free representatives on matchings $P,Q$ the supported comparison
space has dimension one when their endpoint-word orbits agree, and zero
otherwise. Interior circles increase multiplicities, not the set of classes.
\end{thm}
\begin{proof}
For a fixed matching, the block colors of \eqref{eq:arc-algebra} give exactly
$\Omega(P)$, of cardinality $2^{q-1}$. Overlay $P$ with the reflected $Q$
on the two hemispheres. Its boundary circles alternate between arcs of
$P$ and $Q$. The two support projections impose their respective endpoint
words. More explicitly, gluing an arc projection multiplies the mixed
color coordinate by its endpoint-word indicator: the factor $2^{q/4}$
from the intermediate arcs cancels the factor $2^{-q/4}$ in the
projection coordinate. The same calculation applies at the other end.
Different word orbits have disjoint support. When the words agree,
the admissible colors on the glued circles form exactly one reversal orbit.
Lemma~\ref{lem:colors} therefore gives a one-dimensional nonzero comparison
space. Lemma~\ref{lem:two-annular} gives the two annular transports.

For a carrier with $\ell$ circles, comparison with the circle-free
representative of the same arc word has $2^\ell$ color coordinates. If
$h_a$ is an orthonormal basis of this comparison space, then
$s_a=\sqrt{d_q}h_a$ satisfies $s_a^*s_b=\delta_{ab}p$. Thus
$s_as_b^*$ are matrix units in the corresponding $M_{2^\ell}(\C)$ block.
Their number equals its dimension, so they span the block. Every minimal
projection is consequently equivalent to the circle-free representative.

It remains to count the words. A word admits an equal-color noncrossing
matching if and only if it can be reduced to the empty word by deleting
equal signs adjacent in the linear order $1,\ldots,2q$: take an innermost
matching arc for one implication,
and insert the deleted adjacent pairs in reverse order for the other.
The integer
\[
 \sum_{j=1}^{2q}(-1)^{j-1}s_j
\]
is unchanged by a deletion. A nonempty irreducible word alternates and its
sum has absolute value its length. The word is therefore reducible to the
empty word precisely when this sum is zero. The substitution
$s_j\mapsto(-1)^{j-1}s_j$ shows that there are $\binom{2q}{q}$ such words.
Sign reversal acts freely on nonempty words, proving the formula.
\end{proof}

\begin{prop}[Empty endpoint boundary]\label{prop:two-annular-empty}
Across all pure-circle carriers and the empty carrier there are two simple
classes, denoted $1,Y$. They are the positive and negative reference
channels. The empty carrier realizes only $1$.
\end{prop}
\begin{proof}
Between two pure-circle carriers the color coordinates are rectangular
matrices intertwining their reversal involutions $J$. The two eigenspaces
give all such matrices. Corners between rank-one projections of the same
sign are one-dimensional and those of opposite signs are zero. Apply
Lemma~\ref{lem:two-annular}. The empty color set has one vector, with
reversal acting as $+1$, so only the positive class occurs there.
\end{proof}

\begin{rmk}
The count $2^{q-1}$ is a fixed-carrier block count; the binomial count
compares all matchings of the same endpoint boundary. Neither counts all
rank-one projections as a set. Specified lower-morphism collar projections
restrict the relevant supported corners and must be applied before counting.
\end{rmk}
\subsection{The algebras \texorpdfstring{$A(D^1\times D^2)$}{A(D1 x D2)} and the projections \texorpdfstring{$v_I$}{vI}}
Let $k\geq1$ be the number of parallel disks in the horizontal product
$D^1\times D^2$, and let $I=(i_1,\ldots,i_{k-1})\in\{0,1\}^{k-1}$.
Define the \textbf{sheet projection} by the following diagrammatic formula:
\begin{equation}\label{eq:vI-definition}
 v_I:=2^{-(k-1)/2}\,\mathpic[4.2cm]{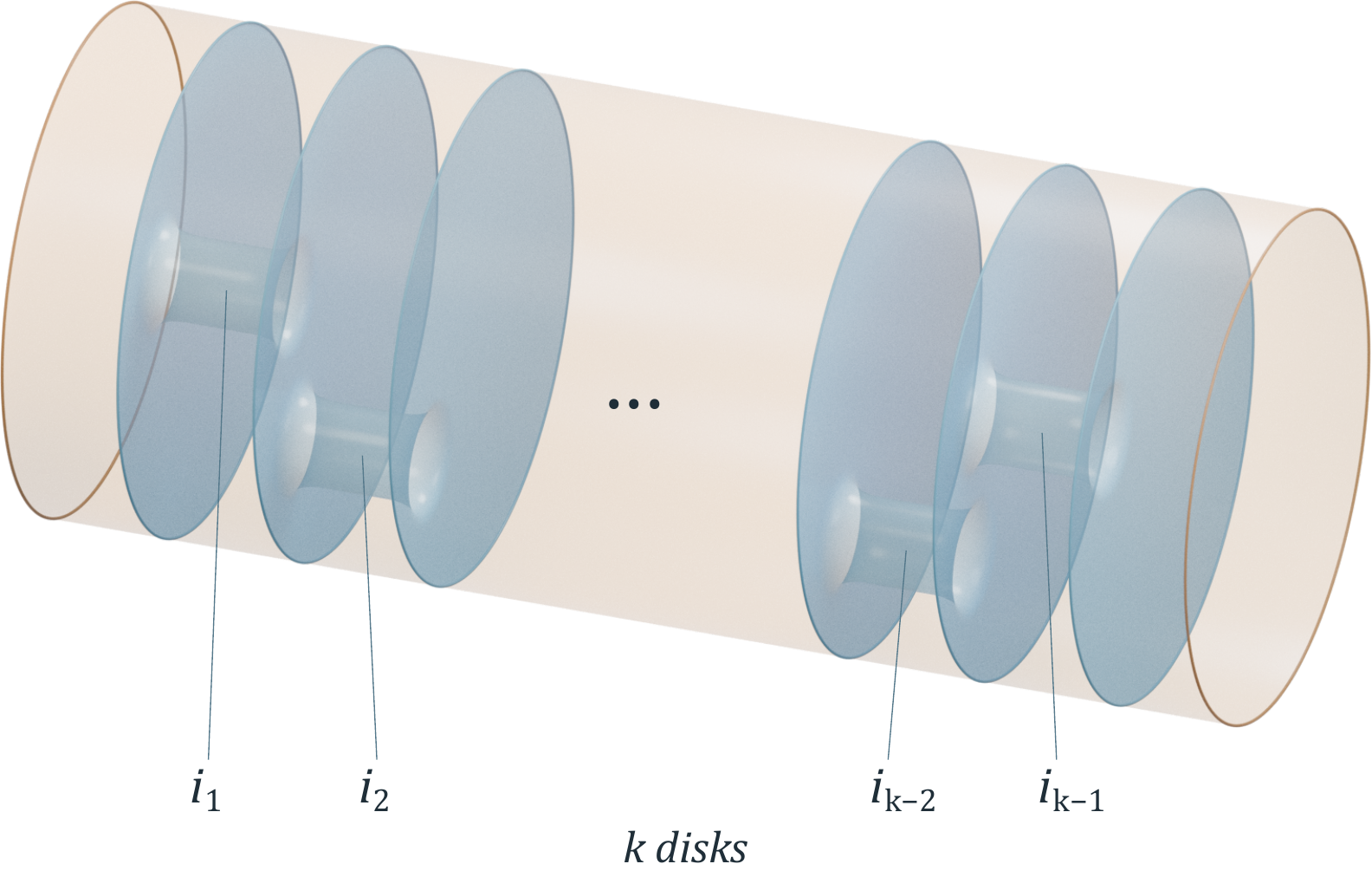}.
\end{equation}
There are $k$ disks; the ellipsis omits the intermediate disks and
their adjacent slots. The displayed slots are symbolic: slot $i_j=0$ uses $H$ and slot $i_j=1$ uses $R$.
Thus the external factor makes every slot a normalized connector from
\eqref{eq:normalized-connectors}. The one-sheet word has no slots.
Multiplication uses a cut of the second disk along a diameter and stacks
the corresponding halves. The intermediate interface contains one proper
arc per sheet, so it is the $\ell=0$ instance of the preceding arc algebra.

\begin{prop}[Fixed sheet algebra]\label{prop:plates}
For $m\geq1$, the algebra on $m$ parallel sheets is
\[
 A_m\cong\C^{2^{m-1}}.
\]
Its primitive orthogonal idempotents are the $v_{i_1\cdots i_{m-1}}$, and
their sphere traces are $2^{1-m/2}$. In particular,
\[
 \langle v_I,v_J\rangle=2^{1-m/2}\delta_{IJ},
 \qquad \sum_{I\in\{0,1\}^{m-1}}v_I=1_{A_m}.
\] For two nonempty sheet projections,
the actual combined carrier has the decomposition
\begin{equation}\label{eq:fusion}
 v_I\otimes v_J=v_{I,0,J}+v_{I,1,J}.
\end{equation}
Both summands are nonzero orthogonal primitive idempotents.
\end{prop}
\begin{proof}
Fix the color of one sheet to be $+1$. The other $m-1$ colors parametrize
the reversal orbits. Under gluing along the $m$ intermediate arcs, Euler
characteristic satisfies $\chi(S S')=\chi(S)+\chi(S')-m$.
Consequently $2^{m/4}\Phi_S$ has pointwise multiplication in these orbit
coordinates. The identity has constant coordinate one, reflection gives
complex conjugation, and a binary word selects exactly one orbit. Thus the
displayed idempotents are the coordinate idempotents of $\C^{2^{m-1}}$.
The sphere pairing sums over both colors in each orbit, so its trace is
$2^{1-m/2}$ times the ordinary sum of coordinates. Finally, the new
unconnected seam is $0+1$. Expanding this seam proves \eqref{eq:fusion}
on the fixed carrier.
\end{proof}

We use the standard representatives
\begin{equation}\label{eq:X}
 X_0=\text{empty diagram},\qquad
 X_j=v_{\underbrace{1\cdots1}_{j-1}}\quad(j\geq1).
\end{equation}
Thus $X_1$ is one sheet, whereas $X_0$ is empty. For example, $X_2$ is
$1/\sqrt2$ times its unnormalized one-membrane picture, $X_3=v_{11}$ is one half
of its unnormalized two-membrane picture, and $v_{1101}$ is one quarter of its unnormalized
four-slot picture.

\subsection{Annular classes of the 1-morphism projections}
The only point type of the surface model is unmarked. Its algebra is
$\mathcal V(\varnothing)=\C$, with a single primitive object $\alpha_0$.
The interval carriers for its endomorphisms have finitely many ordered
points. Hence Proposition~\ref{prop:plates} and the empty carrier
list all primitive projections before annular comparison.

\begin{prop}[Full annular classification of the sheets]\label{prop:reduction}
Each primitive sheet projection is annular equivalent to a unique
$X_j$ under Definition~\ref{def:general-annular}. For $m,n\geq1$, the two
summands in \eqref{eq:fusion} for $X_m$ and $X_n$ have standard lengths
$|m-n|$ and $m+n$. When $m=n$, the first summand reaches the two-sheet
projection $v_0$ before its final annular reduction to $X_0$.
\end{prop}
\begin{proof}
The normal annulus is a solid torus
$D^1\times [1/2,1]\times S^1$. For a surface $F$ in it, write $I_F(t,s)$
for the indicator that input colors $s$ and output colors $t$ agree
on each component of $F$. Its action is
\[
 \Phi_{F(x)}(t)=2^{c_{\rm cl}(F)-\chi(F)/4}
       \sum_s I_F(t,s)\Phi_x(s).
\]
There is a single empty coloring. Indeed, gluing along circles adds
Euler characteristics. For each component newly closed by the gluing,
the sum has two compatible choices. Each component reaching the output
has its color fixed. This proves the formula for surface fillings,
hence for arbitrary linear combinations and quotient labels.

We can select any specified output orbit by another legal annulus.
Start with the product annuli on the output circles. In a small angular
sector, tube neighboring annuli using disjoint attaching disks and the
normalized connectors of \eqref{eq:normalized-connectors}. An ordinary
tube reduces the Euler characteristic by two and forces equality of the
two colors. Its factor $1/\sqrt2$ cancels the change of Euler weight.
The complementary connector forces inequality. Thus these operations
multiply the color function by the selected orbit indicator. In
particular they implement multiplication by the desired $v_I$.

A zero connector specifies two adjacent sheets of equal color. Rotate
a return arc between their consecutive input points in a meridional
rectangle around the angular circle, and continue the other points
by through arcs. The resulting annuli have Euler characteristic zero.
When at least one sheet remains, the deleted color is determined by
its relation to the remaining chain. Since the two primitive color
functions have factors $2^{-m/4}$ and $2^{-(m-2)/4}$ on $m$ and
$m-2$ sheets, respectively, the kernel formula shows that
the unscaled deletion sends the selected projection to $2^{-1/2}$ times
the reduced projection. Conversely, unscaled insertion sends the reduced
projection to $\sqrt2$ times the sum of its two lifts. Rescale deletion
by $\sqrt2$, insertion by $1/\sqrt2$, and apply the selected output collar
projection. These operations transport the chosen primitive projection
in both directions.

In particular, with neighboring bits $a,b\in\F$, normalized deletion sends
$v_{a,0,b}$ to $v_{a+b}$. Normalized insertion produces
$v_{a,0,b}+v_{1-a,0,1-b}$ before the output projection selects a lift.
At an end, deletion removes the equal-color pair and its adjacent connector.
For the last pair there is no remaining reference color, so the color sum
has two terms. The unscaled cup sends $v_0$ to $\sqrt2 X_0$, and reverse
insertion sends $X_0$ to $\sqrt2 v_0$. Scaling each by $1/\sqrt2$ gives
the final transport. Equivalently, this last calculation closes an annulus
to a torus and uses $Z(T^2)=2$.

Repeated deletion leaves an alternating chain or the empty diagram.
To prove uniqueness, take an arbitrary annular surface $F$ between
$m$ and $n$ circles, with $m\ne n$. Use a PL product structure on
the normal annulus. Subdivide so that the angular map on $F$ is PL
on every simplex in a circle chart. An angle avoiding the finitely
many vertex images cuts $F$ in a compact one-manifold in a meridional
rectangle. Indeed the level segments in triangles join in pairs at
interior edges and terminate at boundary edges. The product boundary
gives $m$ ends on the inner side, $n$ on the outer side, and none on
the remaining sides.

Some arc must return to one side. An innermost such arc joins consecutive
ends, since the disk between it and that side traps every intervening
end and would otherwise contain a smaller return. Closed level circles
do not affect this argument. Those consecutive ends belong to the same
component of $F$, so the kernel requires equal colors. The corresponding
$X_m$ or $X_n$ requires opposite colors. Thus $X_nF(X_m)=0$ for every
such diagram, also when one side is empty. Linearity and the null ideal
give the same vanishing for every annular action. An action taking
$X_m$ to $X_n$ would give $X_n^2=X_n\ne0$, a contradiction.

Across the zero seam of two alternating
blocks, deletion removes one sheet from each block until the shorter block
is exhausted. The other seam is already alternating. This gives the two
asserted lengths, including the specified final step when they are equal.
\end{proof}

\subsection{The supported fusion decomposition}
Combining the fixed-carrier seam identity with annular reduction gives the
following precise form of the fusion rule.

\begin{coro}[Two fusion channels]\label{coro:supported-fusion}
For $m,n\geq1$ the tensor juxtaposition on its actual carrier is
\[
 X_m\otimes X_n
 =v_{\underbrace{1\cdots1}_{m-1},0,\underbrace{1\cdots1}_{n-1}}
  +X_{m+n}.
\]
The two summands are nonzero orthogonal primitive projections. Their
supported annular classes are respectively $X_{|m-n|}$ and $X_{m+n}$.
The empty picture acts as the tensor unit without introducing a seam.
\end{coro}
\begin{proof}
Apply \eqref{eq:fusion} with the two alternating words. The $1$ seam is
already the alternating word of length $m+n$. At the $0$ seam apply the
nonempty deletion in Proposition~\ref{prop:reduction} repeatedly, deleting
one sheet from each side. This leaves $|m-n|$ sheets. If the lengths are
equal, use the separately normalized final two-sheet deletion in that
proposition. The statement about the empty picture is direct from gluing.
\end{proof}
\begin{rmk}\label{rmk:fusion-warning}
Transport of a selected projection does not authorize replacing its whole
carrier inside an unrestricted tensor product. For example,
$v_0\otimes X_1=v_{00}+v_{01}$ has two actual seam summands, whereas
$X_0\otimes X_1$ has no new seam. We retain this support information and
do not form an ordinary fusion ring by discarding it. The meridional
cut in Proposition~\ref{prop:reduction} tests every annular surface
without classifying surfaces in the solid torus up to isotopy.
\end{rmk}

\subsection{Triangular channels and tetrahedral spaces}
\begin{lem}[Triangular support]\label{lem:triangle}
For standard labels $X_a,X_b,X_c$ with $a+b+c>0$, a nonzero triangular
channel exists precisely when one of $a,b,c$ is
the sum of the other two. Its standard noncrossing arc carrier has a
unique nonzero primitive support. All simple supported channels are
annular equivalent to this one whenever it exists. With $q=(a+b+c)/2>0$,
its trace is $2^{1-q/2}$. For $a=b=c=0$ the classes are $1,Y$,
each of trace one.
\end{lem}
\begin{proof}
Each side support restricts the endpoint colors to an alternating word
up to reversal. Indeed the collar meets the adjoining arcs once per point,
and the normalized connectors act by the equality or inequality tests
of Proposition~\ref{prop:reduction}. These are central block indicators
in \eqref{eq:arc-algebra}. An innermost same-side return pairs consecutive
ends and is therefore killed. Ignore any interior circles for the moment.
Noncrossing forces the arcs joining each pair of sides into a consecutive
family at their common vertex. If all three families occur,
the three arcs bordering the central complementary region would have to
have pairwise different colors. Two colors cannot satisfy this condition.
Thus one cross-side family is empty. Counting ends gives one of
$a=b+c$, $b=a+c$, or $c=a+b$.
Conversely, for $c=a+b$, join the first two sides to the corresponding
consecutive intervals on the third side in noncrossing order. The color
conditions form an alternating chain of $q$ arcs and select one orbit.
The other cases follow by permuting the sides. The trace is the $\ell=0$
case of \eqref{eq:arc-algebra}. Interior circles only enlarge this
block. The comparison maps of Theorem~\ref{thm:two-annular-classes}
are supported since their two endpoint words obey the same side
conditions. For zero endpoints Proposition~\ref{prop:two-annular-empty}
and \eqref{eq:reference-projections} give the two classes and traces.
\end{proof}

For the rest of the paper take the circle-free representative on
each nonzero triangle. On a zero triangle represent $1$ by the empty
carrier and $Y$ by one circle with the projection $p_-$ of
\eqref{eq:reference-projections}. Fix the same ordered intersection
points on each shared edge. A face carrier has a product collar there.

\begin{thm}[Local realization in the surface algebra]\label{thm:realization}
In the geometric completion of Section~\ref{sec:framework}, the
$X_j$ of \eqref{eq:X} form a complete, pairwise inequivalent list
of simple edge representatives. Their simple face channels are precisely
those of Lemma~\ref{lem:triangle}. The ordinary recursive dimensions and
coefficients are
\[
 \mu(X_0)=2,\qquad \mu(X_j)=2^{2-j}\ (j>0),\qquad
 \frac{\Tr(X_j)}{\mu(X_j)}=2^{j/2-1}\ (j\ge0).
\]
Each ordinary face coefficient equals the trace in that lemma.

On a tetrahedron $\tau$ label the edges by $X_{n_{ij}}$ and choose
the standard representatives just specified on the four faces.
Let $u_\tau$ count the faces labelled $Y$. The simultaneous image of
all face and edge projections in the sphere space is as follows.
\begin{enumerate}
\item If all lengths vanish, the image is zero for odd $u_\tau$.
For even $u_\tau$ it is a line with unit vector in color coordinates
\[
 \psi_\tau=2^{-u_\tau/2}\prod_{f:Y}s_f .
\]
Here $s_f$ is the color of the circle on face $f$.
\item Otherwise the image is zero unless there are integers $h_i$
with $n_{ij}=|h_i-h_j|$ for every edge. For such a chart $h_\tau$
it is a line with unit vector
\[
 \psi_\tau=2^{-(1+u_\tau)/2}
 \ind_{\text{alternating layer colors}}\,
 \bigl((-1)^{m_\tau}s_\tau\bigr)^{u_\tau}\prod_{f:Y}s_f ,
 \qquad m_\tau=\min_i h_i .
\]
The layers are the half-integer levels of the affine height on the
tetrahedron, and $s_\tau$ is the color of its lowest layer.
\end{enumerate}
\end{thm}
\begin{proof}
\emph{Representatives and weights.}
Proposition~\ref{prop:reduction} and Lemma~\ref{lem:triangle} prove the
classification. For the endomorphisms of $X_j$, cut the boundary of
the disk into two sides carrying $X_j$ and one empty side. This gives
the triple $(j,j,0)$. For $j>0$ the unique through channel has trace
$2^{1-j/2}$. For $j=0$ the two traces are one. Since $\mu(\beta)=1$
on simple faces, \eqref{eq:source-global-dimension} gives the asserted
dimensions. Divide the traces in Proposition~\ref{prop:plates} and
$\Tr(X_0)=1$ by these dimensions to obtain the coefficients.

\emph{The collar maps.}
Gluing the four carriers gives circles $C$ on $\partial\tau$.
On a face with $q>0$ arcs the primitive coordinate is $2^{-q/4}$
times the selected orbit indicator. Inserting the collar glues along
$q$ arcs and gives the factor $2^{q/4}$ by Euler additivity.
The arc colors are already determined by the colors on $C$.
Thus the operator is exactly multiplication by the orbit indicator,
also when several arcs belong to one circle of $C$. A longest side
sees all $q$ arcs. Its alternating word determines the orbit and
restricts to the required words on the other sides. Hence all these
operators together impose precisely alternation along each edge.

For $Y$ the one-circle identity kernel is $\ind_{\{s=t\}}$ and
$B/\sqrt2$ has constant kernel $1/2$. Thus the action is
\[
 (P_Y f)(s)=\tfrac12\sum_{t=\pm1}st f(t),
\]
with all other variables held fixed. This selects the odd functions
in this circle variable. An empty face has identity action. These
formulas show directly that the operators commute and preserve
simultaneous reversal invariance. When all lengths vanish the odd
conditions leave the product of the $u_\tau$ circle colors, which is
reversal invariant exactly for even $u_\tau$. Its squared norm before
normalization is $2^{u_\tau}$, including the empty product.

\emph{Necessity of heights.}
Remove the isolated $Y$ circles for this step. Suppose an assignment
of colors $s_c$ survives the edge tests on the remaining circles.
The dual graph of their complementary regions in $S^2$ is a tree.
Indeed each new circle separates one region into two. Give neighboring
regions opposite signs $\epsilon(R)$, start at height zero on one
region and prescribe
\[
 H(R')-H(R)=\epsilon(R)s_c
\]
across the circle $c$ separating $R$ and $R'$. Reversing direction
reverses the increment, and the tree makes the integral unique.
Along an edge the region sign changes at every crossing and successive
circle colors alternate. Thus every step has the same sign.
The regions of its endpoints differ in height by $n_{ij}$ in absolute
value. Their heights supply the required integers $h_i$. Without such
a chart every color coordinate is killed.

\emph{Sufficiency and the whole image.}
Extend the heights affinely on a convex tetrahedron. First identify
the ordered edge points with the half-integer crossings by common PL
edge parametrizations. The level arcs on each face now have exactly
the prescribed noncrossing matching. Two such systems with the same
endpoints are isotopic relative to the boundary. Indeed, cutting along
the matched arcs gives corresponding disks, and the boundary maps
extend across the disks by coning. The resulting boundary-fixed disk
map is isotopic to the identity by shrinking its support. These face
identifications agree along the edges.

Every intermediate half-integer level cuts the tetrahedron in a convex
disk, giving one boundary circle. An edge joining a minimum to a maximum
meets every layer in order. Its support leaves two alternating colorings,
and each passes all the shorter edge tests. A nonconstant tetrahedron
has at most one constant face, since two would force all vertices to
have equal heights. For $u_\tau=0$ reversal identifies the two choices.
For $u_\tau=1$ oddness gives $s_f g(s_\tau)$ on the alternating locus,
and reversal forces $g$ odd, hence proportional to $s_\tau$. This proves
the line assertion in both cases. The displayed phase fixes a convention.
There are $2^{1+u_\tau}$ nonzero coordinates of equal absolute value,
so the vector has norm one by Lemma~\ref{lem:colors}. Surjectivity in
that lemma realizes each displayed vector by surface pictures.
\end{proof}

\begin{coro}[Transport of a face representative]\label{coro:face-transport}
With the edge representatives fixed, replacing a simple face by an
annular equivalent one gives isometric supported spaces and preserves
the sphere contraction under paired transport.
\end{coro}
\begin{proof}
Take the supported comparison $u$ of Lemma~\ref{lem:two-annular}
between the old projection $p$ and the new projection $r$.
Insert it in the face collar. Its reflection is adjoint by gluing
the two balls of the inner product. The two composites are the
collar actions of $u^*u=p$ and $uu^*=r$, hence identities on the
respective images. All other supports are preserved because the
comparison respects the edge collars. In a closed contraction use
the comparison on one incident ball and the reflected comparison
on the other. Gluing their collars first gives the original support
$p$, which already acts as the identity. This argument does not
replace a sheet carrier by an annular equivalent one in a tensor
product.
\end{proof}

In particular the ordinary dimension $\mu(X_0)=2$ belongs to the empty
edge. The modified parameter $k$ belongs to the object $\alpha_0$.
The next section uses the actual supported lines and evaluates their
five-fold gluing before making any global choice of triangulation.

\section{Graph bulk vectors and the partition function}\label{sec:sum}
The distinction between a fixed graph and the trees attached to it
also occurs in the treatment of graph observables in the Ponzano--Regge
model~\cite[Section~3]{bng09}. Here $\Gamma$ belongs to the four-dimensional
cobordism and $T$ includes both $\Gamma$ and the auxiliary trees.
We specify the edge restrictions, compute the simplex tensors, and
define the partition function on bulk vectors with finite inputs.

\subsection{Graphs and compatible presentations}
\begin{defi}[Graph cobordism]\label{def:graph}
A \textbf{graph cobordism} has the following data:
\begin{itemize}
\item closed oriented PL three-manifolds $N_-,N_+$, with one root in each component;
\item a compact oriented PL four-manifold $M$ with identified boundary
$\overline{N_-}\sqcup N_+$ and product collar germs at the boundary;
representatives of these germs may be restricted and PL-reparametrized
in the interval coordinate;
\item a finite PL embedded graph $\Gamma\subset M$.
\end{itemize}
The properties are:
\begin{itemize}
\item $\Gamma$ is nonempty and connected in each component of $M$;
\item $\Gamma\cap\partial M$ is exactly the set of roots, and in each collar
germ the graph is the product of the root set with the normal interval.
\end{itemize}
Interior endpoints, vertices, and loops are allowed. Bivalent subdivision
vertices are not part of the data. The graph cobordism is
\textbf{incoming-admissible} if~\eqref{eq:adm-intro} holds.
\end{defi}

\begin{lem}\label{lem:relative-admissibility}
A graph cobordism is incoming-admissible if and only if the inclusion
induces a surjection
\[
 H_1(N_-\cup\Gamma;\F)\longrightarrow H_1(M;\F).
\]
\end{lem}
\begin{proof}
The inclusion $N_-\cup\Gamma\subset M$ is a bijection on connected components,
so its map in degree-zero cohomology is an isomorphism.
The long exact sequence identifies the relative group with the kernel of
$H^1(M;\F)\to H^1(N_-\cup\Gamma;\F)$.
Duality of homology and cohomology over the field $\F$ identifies
injectivity of this map with the stated surjectivity.
\end{proof}

\begin{defi}[Presentation]\label{def:presentation}
A \textbf{presentation} consists of the following data:
\begin{itemize}
\item a finite combinatorial triangulation $K$ compatible with $\Gamma$,
the roots, and the boundary collars;
\item on each boundary component, a spanning tree of its triangulated
one-skeleton containing the root; their union on $N$ is denoted $T_N$;
\item a graph $T\subset K^1$ obtained from $\Gamma\cup T_{N_-}\cup T_{N_+}$
by successively adding an edge from an existing vertex to a new vertex.
\end{itemize}
We require that $T$ contain every vertex of $K$. The edges of $T$ are
\textbf{special edges}. No new cycle is added beyond those of $\Gamma$.
\end{defi}

\begin{lem}[Compatible presentations and auxiliary extension]\label{lem:extension}
Every graph cobordism admits a compatible finite triangulation, with
subdivision allowed on its boundary. Every such triangulation admits an extension $T$.
It collapses, as a graph, to $\Gamma$, and $\chi(T)=\chi(\Gamma)$.
If $v_i,v_b$ are the numbers of interior and boundary vertices and
$p_\pm=b_0(N_\pm)$, then
\begin{equation}\label{eq:edgecounts}
 |T^1\setminus\partial M|=v_i+p_-+p_+-\chi(\Gamma),\qquad
 |T_N^1|=|K_N^0|-b_0(N).
\end{equation}
\end{lem}
\begin{proof}
By the definition of a PL embedding of a finite graph, subdivisions make
its finitely many edges linear in a triangulation of $M$. Refining the
resulting finite polyhedral pieces, including boundary pieces and roots,
and triangulating their faces in increasing dimension gives a common
triangulation of the pair. On a smaller specified collar first use a
triangulation of the product with an interval. The finite common
refinement on its outer interface extends over each remaining polyhedral
cell by coning its already triangulated boundary. This retains a smaller
product collar.

If a boundary triangulation containing the roots is already fixed, use
that triangulation at the outer end of the collar. At the inner end use
a common subdivision with the triangulation of the remaining bulk and
extend the latter subdivision by coning as above. To interpolate over
the collar, triangulate the prisms over the outer simplices in increasing
order of their dimension. On each prism the two ends and the side prisms
are already triangulated compatibly, so coning this boundary to an interior
point fills it. The prisms over roots are intervals. This keeps the
graph a subcomplex and permits both a common seam presentation and
cylinders between different presentations.

In each component, the initial graph is connected: every boundary tree meets
$\Gamma$ only at its root. If a vertex remains uncovered, connectivity of
$K^1$ supplies an edge from the covered set toward an uncovered vertex.
Repeat finitely many times. Removing the added leaf edges in reverse order,
and then the boundary trees toward their roots, gives the graph collapse.
All boundary vertices were covered initially, so $T\cap\partial M$ is exactly
the union of the boundary trees. Counting vertices minus edges proves the formulas.
This is a statement about graphs, not a collapse of the four-manifold.
\end{proof}

\begin{figure}[ht]
\centering
\includegraphics[width=.95\textwidth]{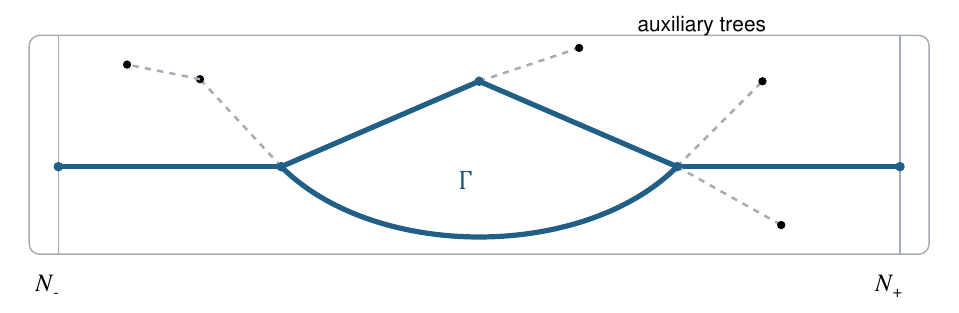}
\caption{The fixed graph $\Gamma$ and an auxiliary extension $T$.
All drawn edges are special and carry $X_0$. The diagram records incidence,
not an embedding of the entire four-manifold in the plane.}
\label{fig:graph}
\end{figure}

\subsection{Simplex labels and local tensors}\label{sec:tensors}
\begin{defi}[Simplex state]\label{def:labels}
A \textbf{simplex state} consists of the following data:
\begin{itemize}
\item an integer $n_e\geq0$, representing $X_{n_e}$, on each edge;
\item a label $y_f\in\F$, representing $1$ or $Y$, on each triangle whose
edges all have label zero; the other triangles have their unique standard channel;
\item the unique basis index in each surviving tetrahedral line.
A unit basis is fixed for each such line in advance and its dual is used
for the opposite incidence orientation. Its phase is never summed over.
\end{itemize}
These data satisfy the following properties:
\begin{itemize}
\item on every triangle one edge label equals the sum of the other two;
\item on each nonconstant tetrahedron there are integers $h_i$ such that
$n_{ij}=|h_i-h_j|$; its space is one-dimensional;
\item on a constant tetrahedron, $\sum_{f\subset\tau}y_f=0$; its space is
one-dimensional if this holds, and zero otherwise.
\end{itemize}
Here \textbf{constant} means that all edge labels are zero. An inadmissible
local component has amplitude zero.
\end{defi}

Ordinary edge and face weights are
\begin{equation}\label{eq:weights}
 w_e=2^{n_e/2-1},\qquad
 w_f=\begin{cases}
 2^{1-\frac14\sum_{e\subset f}n_e},&f\text{ nonconstant},\\
 1,&f\text{ constant, with either label }1\text{ or }Y.
 \end{cases}
\end{equation}
By Theorem~\ref{thm:realization} these are the ordinary $\Tr/\mu$
coefficients. In particular, an ordinary edge labeled $X_0$ has weight $1/2$.
There is no separate tetrahedron weight: the unit basis and its dual implement
the inverse pairing.

Let
\begin{equation}\label{eq:G}
 G=\operatorname{Isom}(\Z)=\{x\mapsto\epsilon x+a:\epsilon=\pm1,\ a\in\Z\},
 \quad G_0=\operatorname{Stab}_G(0)\cong C_2,
 \quad\kappa(\epsilon,a)=\epsilon(-1)^a.
\end{equation}
The character $\kappa$ records the change of alternating layer colors.
These groups describe coordinate changes, rather than an asserted grading
of the surface category.

\begin{lem}[Height charts and the four-simplex tensor]\label{lem:tensor}
Suppose the five tetrahedra of $\sigma$ have nonzero supported spaces.
Then
there is a common integer height chart $h_\sigma$. A nonconstant chart is
unique up to $G$. Fix a chart $h_\tau$ on each nonconstant tetrahedron and
write $g_{\sigma\tau}h_\tau=h_\sigma|_\tau$.
Let $a_\sigma$ be $1$ or $0$ according as $\sigma$ is nonconstant or constant,
let $t_\sigma$ count its nonconstant tetrahedra, and let $u_\tau$ count the
$Y$ faces of $\tau$. Define
\begin{equation}\label{eq:W}
 W_\sigma=
 2^{\frac18\sum_{e\subset\sigma}n_e}\,
 2^{a_\sigma-t_\sigma/2}
 \prod_{\substack{\tau\subset\sigma\\\tau\text{ nonconstant}}}
 \kappa(g_{\sigma\tau})^{u_\tau}.
\end{equation}
For a constant admissible four-simplex this is $1$.
This tensor is the $S^3$ evaluation of the five tetrahedral unit states
of Theorem~\ref{thm:realization} in the indicated local charts.
\end{lem}
\begin{proof}
Choose a longest edge of length $D$ and place its endpoints at $0,D$.
The distances to these endpoints determine the height of every other vertex
in $[0,D]$. The tetrahedra containing the longest edge verify all remaining
pairwise distances. If $D=0$ all heights are equal. Two distinct heights
determine an isometry, which gives uniqueness in the nonconstant case.

We first compute the gluing of arbitrary compatible ball vectors
$x_\tau$ in $\partial\sigma$. If $q_f$ is the number of face arcs,
then in the color coordinates of Lemma~\ref{lem:colors},
\[
 Z\left(\mathop{\rm glue}_{\tau} x_\tau\right)=
 2^{(\sum_f q_f-\sum_e n_e)/4}
 \sum_{\text{compatible colors}}\prod_\tau \Phi_{x_\tau}.
\]
The sum is over actual signs agreeing on every shared arc and circle.
To see this, use multilinearity to take surface fillings $S_\tau$.
Their union $\Sigma$ has
\[
 \chi(\Sigma)=\sum_\tau\chi(S_\tau)-\sum_f q_f+\sum_e n_e .
\]
Indeed pairwise intersections are on faces, triple intersections
are on edges, and no surface meets a vertex. The product collars give
a surface around each edge point, where three sectors meet cyclically.
Closed components internal to a ball have already been counted in
$\Phi$. Every other component of $\Sigma$ has two compatible colors.
This proves the formula including the Euler factor. The quotient
property in Proposition~\ref{prop:sphere-descent} permits its use
on the projected vectors.

Work first in the common chart. Each intermediate half-integer level
cuts the convex four-simplex in a convex three-polytope. Its boundary
is a connected sphere, so agreement across the faces gives just one
color for the entire level. A longest edge sees all levels, leaving
two alternating assignments if $\sigma$ is nonconstant and a single
empty assignment otherwise. Each $Y$ circle contributes two equal
color factors and two factors $2^{-1/2}$, so its color sum gives one.
On the alternating locus $(-1)^{m_\tau}s_\tau$ is a common sign for
all nonconstant tetrahedra. Its total exponent is even, since every
$Y$ face has two incidences and constant tetrahedra have even
$u_\tau$. Thus we obtain $2^{a_\sigma-t_\sigma/2}$.

For a chart change $h\mapsto h+b$, the sign $(-1)^{m_\tau}s_\tau$
changes by $(-1)^b$. Write $m=\min h$, $M=\max h$ on a nonconstant
tetrahedron. For $h\mapsto-h+b$ the new minimum is $b-M$ and the new
lowest color is $(-1)^{M-m-1}$ times the old lowest color. The sign
therefore changes by $-(-1)^b$. This proves the character factor in
\eqref{eq:W} in either direction, since it is its own inverse.
Finally $q_f=\frac12\sum_{e\subset f}n_e$ and every edge lies in three
triangles, giving the exponent $\sum_e n_e/8$.
\end{proof}

Replacing the four-simplex chart by $g h_\sigma$ multiplies the character
product by
\[
 \kappa(g)^{\sum_{\tau\text{ nonconstant}}u_\tau}=1.
\]
Thus \eqref{eq:W} is independent of that chart. Local charts need not extend
to a single chart on the whole manifold, so their transition characters
must be retained. Changing a tetrahedral chart changes its unit vector by
the corresponding character. For an internal tetrahedron the two adjacent
tensor components acquire inverse phases, which cancel in the contraction.

\subsection{Bulk vectors and their state sum}
Fix $k>0$. We implement~\eqref{eq:k-rule} by setting $n_e=0$ on $T$ and using
\[
 w_e^{T,k}=\begin{cases}k,&e\subset T,\\2^{n_e/2-1},&e\not\subset T.\end{cases}
\]
Every interior vertex has coefficient $k^{-1}$. The parameter $k$ replaces
the zero-level normalization only. It does not change any ordinary edge or
face coefficient in~\eqref{eq:weights}.

\begin{defi}[Boundary coefficient space]\label{def:boundary-coefficients}
Fix a boundary presentation $\mathcal P_N=(K_N,T_N)$, including the local
unit-basis conventions in Definition~\ref{def:labels}.
Let $b=(n,y)$ be an admissible boundary state with $n|_{T_N}=0$.
The \textbf{boundary coefficient space} is the algebraic direct sum
$\K_N=\bigoplus_b\C\ind_{\{b\}}$. For each admissible marking $b$
let $\ind_{\{b\}}$ be its indicator function. Use the positive weight
\begin{equation}\label{eq:measure}
 m_{N,k}(b)=k^{-|K_N^0|}\prod_{e\subset N}w_e^{T_N,k}\prod_{f\subset N}w_f.
\end{equation}
The inner product is
$\langle u,v\rangle=\sum_{b\in\operatorname{supp}u}m_{N,k}(b)\overline{u(b)}v(b)$.
For the empty boundary, $\K_{\varnothing}=\C$ with measure one.
\end{defi}

\begin{defi}[Presented bulk vectors with inputs]\label{def:bulk}
Fix a boundary presentation $\mathcal P$ on an outgoing rooted manifold $N$.
A \textbf{presented bulk vector with input} consists of the following data:
\begin{itemize}
\item an incoming-admissible graph cobordism $(M,\Gamma):N_-\to N$;
\item a presentation $(K,T)$ of this graph cobordism, inducing $\mathcal P$
on $N$ and an arbitrary boundary presentation $\mathcal P_-$ on $N_-$;
\item a finite-support vector $u_-\in\K_{N_-}$ for that incoming presentation.
\end{itemize}
Let $\mathfrak B_{\mathcal P}(N)$ be the vector space of finite formal sums
of symbols $[M,\Gamma,K,T;u_-]$, with linearity in $u_-$ imposed.
The symbol is a \textbf{vacuum bulk vector} when $N_-=\varnothing$ and $u_-=1$.
No physical state space or cobordism map is used in this definition.
Relations between different presentations will be obtained from the
partition function, rather than imposed in advance.
\end{defi}

\begin{defi}[Partition function]\label{def:sum}
For a given incoming marking, list the full assignments by solving
the finitely many triangle systems of Theorem~\ref{thm:finite}, keeping
each admissible marking once. Retain those with the prescribed output.
The relative kernel is
\begin{equation}\label{eq:sum}
 A_{K,T,k}(b_+,b_-)=
 \sum_{\substack{\text{internal admissible labels}\\n|_T=0}}
 k^{-v_i}\prod_{e\not\subset\partial M}w_e^{T,k}
 \prod_{f\not\subset\partial M}w_f
 \prod_{\sigma\in K^4}W_\sigma.
\end{equation}
The associated operator is
\begin{equation}\label{eq:operator}
 (S_{K,T,k}u)(b_+)=\sum_{b_-\in\operatorname{supp}u}m_{N_-,k}(b_-)
 A_{K,T,k}(b_+,b_-)u(b_-).
\end{equation}
The tetrahedral basis contractions are included in the product of tensors.
For a finite output test vector $u_+\in\K_N$, define
\begin{equation}\label{eq:bulk-partition}
 \Phi_k([M,\Gamma,K,T;u_-];u_+)
 =\langle u_+,S_{K,T,k}u_-\rangle.
\end{equation}
Equivalently, bulk evaluation is the linear map
\[
 \operatorname{ev}_{\mathcal P}:
 \mathfrak B_{\mathcal P}(N)\longrightarrow\K_N,
 \qquad [M,\Gamma,K,T;u_-]\longmapsto S_{K,T,k}u_-.
\]
These expressions are finite by Theorem~\ref{thm:finite} below.
For a closed bulk the input and output are both the scalar $1$, so
$\Phi_k=A_{K,T,k}(\varnothing,\varnothing)$.
\end{defi}

We prove finiteness before using these expressions. Boundary weights are
required by gluing: a boundary vertex, edge, or face becomes an interior
simplex and must acquire precisely one complete weight. In the unit basis
$\ind_{\{b\}}/\sqrt{m_{N,k}(b)}$, the matrix entries are
\begin{equation}\label{eq:halfweights}
 \sqrt{m_{N_+,k}(b_+)m_{N_-,k}(b_-)}\,A_{K,T,k}(b_+,b_-).
\end{equation}

\section{An exact finiteness criterion}\label{sec:finite}
For graph observables in the Ponzano--Regge model, twisted cohomology
controls the existence of a regularized partition function as a
distribution~\cite[Section~4.4]{bng09}. Here we ask how many individual
markings can contribute for a fixed input, allowing the output to vary.
Lemma~\ref{lem:relative-admissibility} lets us express the relative
cohomology criterion as surjectivity on first homology over $\F$.

\begin{thm}[Finiteness before cancellation]\label{thm:finite}
Fix a presentation $(M,\Gamma,K,T)$. The following are equivalent:
\begin{enumerate}
\item for every fixed incoming edge labeling, the triangle equations and
$n|_T=0$ have finitely many nonnegative integral extensions to the other edges;
\item $H_1(N_-\cup\Gamma;\F)\to H_1(M;\F)$ is surjective.
\end{enumerate}
When these conditions hold, the number of edge labelings is at most
$3^{f_2(K)}$. For the full data of Definition~\ref{def:labels}, they are also
equivalent to finiteness of the nonzero individual summands for every fixed
incoming basis state. If all incoming edges are zero, all edges are zero.
\end{thm}
\begin{proof}
On each triangle choose which edge is the sum of the other two. There are
at most $3^{f_2(K)}$ choices, with possible overlap when a triangle has zero
edges. A choice gives an integral linear system.

Suppose two distinct solutions belong to the same system. Their difference
$v$ is an integral homogeneous solution vanishing on $N_-\cup T$.
Divide by the greatest common divisor of its nonzero entries. The resulting
solution $u$ has an odd entry, so $w=u\bmod2$ is a nonzero $1$-cochain.
Every triangle equation implies $\delta w=0$. Also $w|_{N_-\cup T}=0$.
By surjectivity, each mod-$2$ cycle in $M$ is homologous to a cycle in
$N_-\cup\Gamma$, so $w$ evaluates to zero on every cycle. For an edge $e$,
join its endpoints by a path in $T$. That path together with $e$ is a cycle,
and $w$ vanishes on the path. Hence $w_e=0$. This contradicts the odd entry.

The same conclusion holds for real solutions: a nonzero real kernel of
an integer matrix has a nonzero rational vector, which can be cleared of
denominators. Thus each choice has at most one real solution. The stated
bound follows. With zero incoming data, the systems are homogeneous and
already contain the zero solution, so it is the only solution.

Conversely, failure of surjectivity gives a nonzero class in $H^1(M;\F)$
whose restriction to $N_-\cup\Gamma$ vanishes. Since
$N_-\cup T$ retracts to $N_-\cup\Gamma$, choose a cocycle representative
$w$ vanishing on $N_-\cup T$. Indeed, the restriction of an absolute
representative there is a coboundary. Extend a primitive on its vertices
to a zero-cochain of $K$ and subtract its coboundary. For every integer $a\geq1$ set $n_e=aw_e$,
where $w_e$ is represented by $0$ or $1$. The triangle labels are either
$(0,0,0)$ or a permutation of $(a,a,0)$. These give infinitely many distinct
extensions of zero incoming data. On each simplex write
$w_{ij}=b_i+b_j$ over $\F$ and use heights $h_i=ab_i$.
Taking every constant face label to be $1$ gives admissible tetrahedra and
strictly positive tensors~\eqref{eq:W}. Thus the infinite family consists
of actual nonzero terms for one and the same trivial incoming basis state,
not terms killed by later local constraints. Failure of the condition
therefore disproves the universal assertion of finiteness for every input; it does not assert
divergence for every individual choice of incoming state.
Finally, with edge labels fixed, there are only finitely many binary face
labels and one unit basis vector in each nonzero tetrahedral space.
\end{proof}

\subsection{Finite support and the algebraic tensor product}
For a set $E$ write
\[
 C_c(E)=\bigoplus_{x\in E}\C\ind_{\{x\}},
 \qquad
 \operatorname{supp} f=\{x\in E:f(x)\ne 0\}.
\]
Here $\ind_{\{x\}}$ is an ordinary function on a discrete set. Every
element has finite support. We use the algebraic tensor product over
$\C$ and inner products conjugate-linear in the first entry. For any
positive weight $m$ on $E$, the inner product of $f,g$ is the sum of
$m(x)\overline{f(x)}g(x)$ over the finite intersection of their supports.

\begin{lem}[Finite columns]\label{lem:columns}
A matrix $L(y,x)$ defines a linear map $C_c(E)\to C_c(F)$ in the
indicator bases exactly when each column has finite support. Such
matrices compose by finite sums. There is a natural isomorphism
\[
 C_c(E)\otimes C_c(F)\ \xrightarrow{\;\sim\;}\ C_c(E\times F),
 \qquad f\otimes g\longmapsto ((x,y)\mapsto f(x)g(y)).
\]
For product weights this is an isometry.
\end{lem}
\begin{proof}
Each column is the image of a basis function. Conversely, if
$D_L(x)=\{y:L(y,x)\ne0\}$ is finite for every $x$, then
\[
 \operatorname{supp}(Lf)\subseteq
 \bigcup_{x\in\operatorname{supp}f}D_L(x).
\]
For a second such matrix $R$, the $(z,x)$ entry of $RL$ is
$\sum_{y\in D_L(x)}R(z,y)L(y,x)$. Its column is supported in the
finite union of $D_R(y)$ over $y\in D_L(x)$. For the tensor statement,
the elementary tensors of the two indicator bases map bijectively to
the indicator basis of the product. Their inner products agree.
\end{proof}

The algebraic dual of $C_c(E)$ consists of all coefficient families on
$E$. Pairing against another vector of $C_c(E)$ gives only the
finite-support part of this dual. In particular no identification
of a state space with its full algebraic dual will be used.

\begin{coro}[Uniform bound for one input]\label{cor:finite}
For an incoming-admissible presentation, the raw operator
$S_{K,T,k}:\K_{N_-}\to\K_{N_+}$ is column-finite. For each single
incoming marking the number of full admissible assignments, counting all
outputs together, is at most $3^{f_2(K)}2^{f_2(K)}$, where $f_2(K)$
counts all triangles. The bound is independent of the incoming lengths.
\end{coro}
\begin{proof}
Apply Theorem~\ref{thm:finite} first to the lengths, then allow at most
two choices per face. A tetrahedral basis is fixed in advance, so that
each surviving tetrahedron contributes a single basis index.
Restriction to the output cannot increase this count. For a vector
with $d$ nonzero coefficients, the union of the $d$ lists is finite
by Lemma~\ref{lem:columns}. Repeated solutions of different triangle
systems are counted only once in the state sum.
\end{proof}

\begin{rmk}
The choice of the sum edge must precede the difference argument. For example,
$(4,3,1)$ and $(2,3,1)$ are both admissible triangle labelings with different
sum edges. Their difference divided by its greatest common divisor is
$(1,0,0)$, which is not a mod-$2$ cocycle. The proof does not identify all
admissible labelings with one linear space.
\end{rmk}

\section{Finite Fourier transform and local systems}\label{sec:fourier}
The two channels on a constant triangle are the two characters of
$\mathbb Z_2$. Expanding in these characters turns the parity constraints
into matching conditions for local height charts. We show that the
resulting transition maps define a flat integer-line bundle.

For a groupoid $\mathcal X$ with finitely many isomorphism
classes and finite automorphism groups, use the finite weighted sum
\[
 \sum_{[\xi]\in\pi_0\mathcal X}\frac{f(\xi)}{|\Aut\xi|}
\]
for any function on its classes. On an action groupoid of a finite
group $A$ on a finite set $S$, orbit--stabilizer gives
$|A|^{-1}\sum_{s\in S}f(s)$, including for nonfree actions.
All Fourier calculations below are performed separately on finite
length blocks. A vector has only finitely many nonzero blocks. Here and below a
finite length block means the finite set of choices at one fixed
length assignment. No upper bound on the allowed lengths is imposed.

\subsection{Boundary coordinates}
Fix boundary edge labels $n$ and choose height charts on the tetrahedra.
Across a nonconstant triangle the matching is unique. Across a constant
triangle there are two matchings, with opposite $\kappa$ values. Divide
by the $C_2$ chart stabilizers at constant tetrahedra, obtaining a finite
groupoid $\mathcal C_N(n)$. Flatness around boundary edges is not yet imposed.
Let $f_0,t_0$ count the constant triangles and tetrahedra of $N$.

\begin{lem}[Boundary Fourier transform]\label{lem:fourier}
The admissible face labels index an orthonormal basis
\begin{equation}\label{eq:psi}
 \psi_y(g)=2^{(t_0-f_0)/2}
 \prod_{f\text{ constant}}\kappa(g_f)^{y_f}
\end{equation}
of $C(\pi_0\mathcal C_N(n))$ for the groupoid measure. Consequently
\begin{equation}\label{eq:U}
 (U_{N,k}u)(\xi)=\sqrt{m_{N,k}(n)}\sum_yu(n,y)\psi_y(\xi)
 \quad(\xi\in\mathcal C_N(n))
\end{equation}
is an isometry onto the finite-support functions on
$\coprod_{n|T_N=0}\pi_0\mathcal C_N(n)$.
\end{lem}
\begin{proof}
The configuration set is an affine copy of $\F^{f_0}$ and the gauge group
has order $2^{t_0}$. A character is invariant exactly when its face
incidence at every constant tetrahedron is even. These are precisely the
admissible $y$. Finite character orthogonality, multiplied by $2^{-t_0}$,
and the factor in~\eqref{eq:psi} give norm one. Invariant characters span
all invariant functions. Both constant face weights are one, so
$m_{N,k}$ depends only on $n$, and~\eqref{eq:U} performs the required
blockwise normalization.
\end{proof}

\subsection{Bulk reconstruction and the amplitude comparison}
A flat $G$-bundle means a locally constant bundle for the discrete group
$G$. Let $\D_M(n)$ be its groupoid with an integer point in the associated
fiber at every vertex, such that the transported distance on each edge
is $n_e$.

\begin{lem}[Chart reconstruction with boundary]\label{lem:charts}
The groupoid $\D_M(n)$ is equivalent to the finite groupoid of
four-simplex height charts matched across internal tetrahedra, subject
to flatness around internal triangles, modulo chart stabilizers.
Boundary restriction takes values in the flat subgroupoid
$\D_N(n)\subset\mathcal C_N(n)$, where flatness is imposed around every edge of $N$.
\end{lem}
\begin{proof}
Here is a combinatorial description of the dual complex used in the
calculation. In the barycentric subdivision take the full subcomplex
spanned by the barycentres of simplices not contained in the boundary.
It is a deformation retract of the interior. In each subdivided simplex,
delete the barycentric coordinates at boundary vertices of the
subdivision and renormalize the remaining coordinates to have sum
one. Their original sum is positive at every interior point.
The straight homotopy to this map agrees on common faces. The collar
also gives a homotopy equivalence between the interior and $M$.

In the dual cell decomposition of this subcomplex, the cell dual to
an interior simplex is the cone on its subdivided link and has
dimension equal to the codimension of the simplex. The link is a
sphere, so the dual cells are balls. Its two-skeleton consists of
vertices at four-simplex centres, edges across internal tetrahedra
and disks around internal triangles. Higher cells have dimension at
least three, so attaching them does not change the fundamental
groupoid on these vertices. Thus the transition products around the
internal triangles give precisely the relations for transport.

Within the star of a vertex, the incident top simplices are connected
by crossings of internal tetrahedra containing it. This follows by
taking the dual adjacency graph of its sphere or ball link. The
transitions identify the marked vertex value along every such crossing.
The star is contractible, so this gives one point in the fiber at that
vertex. Conversely a flat bundle with vertex points can be trivialized
on each closed simplex, and the lengths determine the chart up to $G$.
After fixing representatives, the remaining frame changes form $C_2$
on a constant four-simplex and are trivial on a nonconstant one.
They account for precisely the isomorphisms between these data.
If the lengths admit no local chart, both groupoids are empty.

At a boundary triangle the normal link is an interval. Transport
through its ordered incident four-simplices, with the frame changes at
both ends, gives the transition between the two boundary tetrahedra.
A small boundary loop around an edge contracts in its star, so the
induced boundary data satisfy flatness. The same dual construction
in the closed three-manifold identifies the flat boundary groupoid
with $\D_N(n)$. For fixed charts each transition has at most two
choices, and all stabilizers are finite.
\end{proof}

\begin{figure}[ht]
\centering
\includegraphics[width=.95\textwidth]{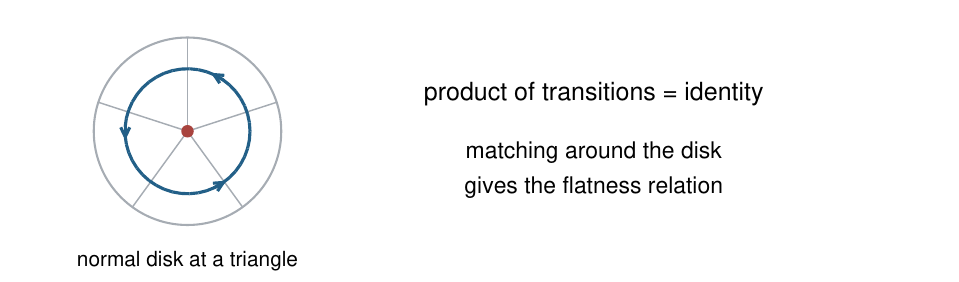}
\caption{Chart reconstruction in a two-dimensional normal section.
The red point meets a triangle; the blue loop crosses incident tetrahedra.}
\end{figure}

\begin{prop}[Fixed-length amplitude]\label{prop:descent}
Use ordinary weights on every edge and omit vertex weights temporarily.
Fix all edge labels $n$, and let $A_M(n;y_+,y_-)$ sum only internal face
labels. Here $r_\pm$ denote
the two boundary restrictions. Let $m_{\partial M}$ be the product
of ordinary boundary edge and face weights on both ends, omitting
all vertex factors. Then
\begin{equation}\label{eq:descent}
 \sqrt{m_{\partial M}}A_M(n;y_+,y_-)
 =2^{\chi(M)-v_i-v_b/2}
 \sum_{[\xi]\in\pi_0\D_M(n)}
 \frac{\overline{\psi_{y_+}(r_+\xi)}\psi_{y_-}(r_-\xi)}
 {|\Aut\xi|}.
\end{equation}
For empty boundary the two functions are $1$.
\end{prop}
\begin{proof}
The case with no local height charts has both sides zero. Otherwise
fix the charts on all four-simplices and on the boundary tetrahedra.
For each internal tetrahedron choose a reference matching between
its two charts. On a nonconstant tetrahedron this matching is forced.
On a constant one choose any of the two matchings. For each boundary
tetrahedron choose a matching to its incident four-simplex, using the
specified boundary chart, and keep it fixed.

For a constant internal triangle $f$ define $(-1)^{\lambda_f}$ to be
$\kappa$ of the reference product around its dual circle. For a constant
boundary triangle use the product along its dual interval with the
boundary frame changes at the two ends. Write $y_i,y_b$ and
$\lambda_i,\lambda_b$ for the lists on the internal and boundary
constant triangles. Let $D_i,D_b$ be the incidence matrices over $\F$
with rows indexed by constant internal tetrahedra and columns indexed
by the corresponding two lists of triangles. Admissibility on these
tetrahedra is exactly $D_i y_i+D_b y_b=0$. The boundary parity
conditions already hold for the given boundary labels.

We verify the phase before applying the finite Fourier identity.
For every $f$ with $y_f=1$, multiply the signs along the circle or
interval just described. Each nonconstant tetrahedral incidence
contributes its chart sign, since its transition is obtained through
the chosen tetrahedral chart and $\kappa(g^{-1})=\kappa(g)$.
A constant internal tetrahedron contributes its reference sign once
for each incident $Y$ face. These signs cancel by its even parity,
and the same holds at constant boundary tetrahedra for their chosen
end matchings. Hence on admissible labels the total sign of the
four-simplex product is
$(-1)^{\lambda_i\cdot y_i+\lambda_b\cdot y_b}$.
Writing the indicator of $z=0$ in $\F$ as
$\frac12\sum_{x=0,1}(-1)^{xz}$ and summing over internal face variables gives

\begin{align}\label{eq:FT}
 &\sum_{y_i}\ind_{D_i y_i+D_b y_b=0}
 (-1)^{\lambda_i\cdot y_i+\lambda_b\cdot y_b}\notag\\
 &\qquad=2^{f_{0,i}-t_{0,i}}
 \sum_{x:D_i^\top x=\lambda_i}
 (-1)^{(\lambda_b+D_b^\top x)\cdot y_b}.
\end{align}
Here $x_\tau$ switches the two transitions at a constant tetrahedron.
Specifically a switch reverses $\kappa$ once for each incident
triangle. The internal vector of signs changes by $D_i^\top x$ and
the boundary vector by $D_b^\top x$. The equation on the right sets
all internal holonomy signs to $1$.
On a nonconstant triangle, holonomy fixes two integers and is automatically
identity. On a constant triangle at height $c$, its possibilities are
identity and $x\mapsto2c-x$; the latter has $\kappa=-1$. Thus the sign
condition is full $G$ flatness. The remaining boundary phase is exactly
the boundary character in~\eqref{eq:psi}.

We check the scalar powers. For an internal edge, its triangulated
$S^2$ link has numbers of vertices and triangles satisfying $f=2v-4$.
Its length exponent is $n_e(1/2-v/4+f/8)=0$. A boundary edge has a disk
link. With $v'$ internal and $v''$ boundary vertices, it has
$2v'+v''-2$ triangles; its residual exponent is canceled by the boundary
half weights on the left of~\eqref{eq:descent}.

Let $f_{0,i},f_{0,b},t_{0,i},t_{0,b},q_0$ count constant internal and
boundary triangles, tetrahedra, and constant four-simplices. Adding the
remaining constant factors gives
\[
 \chi(M)-v_i-v_b/2-f_{0,i}-f_{0,b}/2+t_{0,i}+t_{0,b}/2-q_0.
\]
This is the Euler alternating sum with full internal and half boundary
incidences; $\chi(\partial M)=0$. The Fourier factor in~\eqref{eq:FT}
cancels $-f_{0,i}+t_{0,i}$. The boundary remainder is
$2^{(t_{0,b}-f_{0,b})/2}$, as in~\eqref{eq:psi}. Finally $2^{-q_0}$ divides
by the constant four-simplex stabilizers. Lemma~\ref{lem:charts} now
identifies this count with the displayed finite weighted sum.
\end{proof}

\section{Physical states and auxiliary-choice independence}\label{sec:physical}
The Fourier calculation lets us describe states without a triangulation.
The sum over isomorphism classes below is related to the linearization
of finite-type spans of groupoids~\cite[Proposition~8.2]{gckt}.
We prove finiteness over each input and track the normalization as the
auxiliary trees are removed.

\begin{defi}[Rooted and graph fields]\label{def:fields}
An object of $\B_N$ is a flat $G$-bundle on $N$ with an integer point at
each root in its associated fiber. Its morphisms preserve these points.
An object of $\B_{M,\Gamma}$ is a flat $G$-bundle on $M$ with a parallel
section of its integer bundle on $\Gamma$; its morphisms preserve the section.
Restriction gives
\[
 \B_{N_-}\xleftarrow{p}\B_{M,\Gamma}\xrightarrow{q}\B_{N_+}.
\]
\end{defi}

\begin{lem}\label{lem:rooted}
These groupoids are essentially countable with finite automorphism groups.
For connected rooted $N$,
\begin{equation}\label{eq:rooted}
 \B_N\simeq\Hom(\pi_1N,G)//G_0.
\end{equation}
A graph loop requires its holonomy to fix the section point; that holonomy
need not be identity.
\end{lem}
\begin{proof}
Choose a frame sending the root point to $0$. Remaining frame changes are
in $G_0$, giving~\eqref{eq:rooted}. The fundamental group is finitely generated
and $G$ is countable. An automorphism on a connected component is determined
at one point and belongs to its order-two stabilizer. The same statement
holds for graph fields since the graph is nonempty in every component.
Parallel transport around a graph loop must preserve its section value,
which gives the last assertion.
\end{proof}

\begin{lem}[Removing the auxiliary trees]\label{lem:pin}
There is an equivalence
$\coprod_{n|_T=0}\D_M(n)\simeq\B_{M,\Gamma}$.
After inserting the special weights, vertex weights, and boundary half
weights, the scalar in~\eqref{eq:descent} becomes
\begin{equation}\label{eq:c}
 c_k(M,\Gamma)=2^{\chi(M)}(2k)^{(p_-+p_+)/2-\chi(\Gamma)}.
\end{equation}
\end{lem}
\begin{proof}
Zero distance along $T$ says that the vertex points are parallel along it.
A section on $\Gamma$ extends uniquely along the added trees. Restriction
is inverse, including on morphisms. Write $e_i,e_b$ for the numbers of
internal and boundary special edges. Relative to ordinary weights the
correction factor is $(2k)^{e_i+e_b/2}k^{-v_i-v_b/2}$.
By~\eqref{eq:edgecounts},
\[
 e_i+e_b/2=v_i+v_b/2+(p_-+p_+)/2-\chi(\Gamma).
\]
Multiply by $2^{\chi(M)-v_i-v_b/2}$ to obtain~\eqref{eq:c}.
\end{proof}

\begin{prop}[Finite incoming fibers]\label{prop:fibers}
Every homotopy fiber of $p:\B_{M,\Gamma}\to\B_{N_-}$ is finite if and only
if $(M,\Gamma)$ is incoming-admissible.
\end{prop}
\begin{proof}
A boundary field determines all its vertex points by parallel transport
along the fixed boundary trees. Its lengths are therefore fixed.
On the bulk, the section determines the other vertex points by
Lemma~\ref{lem:pin}. For an admissible presentation there are at most
$3^{f_2(K)}$ length extensions by Theorem~\ref{thm:finite}. For each,
Lemma~\ref{lem:charts} leaves at most two choices of transition across
each of the $t_i$ internal tetrahedra, once the reference charts have
been chosen. Passing to isomorphism classes can only decrease this count.
In particular, for a fixed incoming class $x$ the set
\begin{equation}\label{eq:FibBound}
 L_M(x)=\{[\xi]\in\pi_0\B_{M,\Gamma}:[p\xi]=x\}
 \quad\text{satisfies}\quad
 |L_M(x)|\le 3^{f_2(K)}2^{t_i}.
\end{equation}
An object of the homotopy fiber also specifies an identification with
a representative of $x$. For any fixed bulk representative there are
at most $|\Aut x|$ such choices. All stabilizers are finite.

Conversely use a nonzero cocycle $w$ vanishing on $N_-\cup T$
as in Theorem~\ref{thm:finite}. For every positive integer $a$ put
$r_a(s)=-s+a$ and take edge transports $r_a^{w_e}$, with vertex
points $0$. The triangle products are identity because $w$ is a
cocycle and $r_a^2=1$. These fields restrict to the trivial incoming
field. They have distinct length data $aw_e$ recovered from the
graph section along $T$, and hence distinct bulk isomorphism classes.
Thus even the set of classes over this input is infinite.
\end{proof}

Write $\mathcal X_N=\pi_0\B_N$ and $a_x=|\Aut x|$ for a field class, including
a bulk class when the subscript is $\xi$. For any finite $D\subset \mathcal X_{N_-}$
define
\[
 L_M(D)=\bigcup_{x\in D}L_M(x),\qquad
 Q_M(D)=\{[q\xi]:[\xi]\in L_M(D)\}.
\]
Both sets are finite for every admissible $M$. The notation $L_M(x)$
means $L_M(\{x\})$ when $x$ is a single class.
On a boundary presentation $\mathcal P$ let $R_{\mathcal P}$ be the
map obtained by applying $U_{N,k}$ and restricting to flat classes,
identified with $\mathcal X_N$ by transport along the boundary trees.
Its right inverse $J_{\mathcal P}$ extends by zero on the nonflat
classes and applies $U_{N,k}^{-1}$. Both maps are defined on algebraic
direct sums. Indeed each basis class lies in one finite length block
and the two maps act on finitely many such blocks for a given input.

\begin{thm}[Intrinsic amplitude]\label{thm:intrinsic}
The physical boundary space and its positive inner product are
\begin{equation}\label{eq:V}
 V(N)=C_c(\mathcal X_N)=\bigoplus_{x\in \mathcal X_N}\C\ind_{\{x\}},\qquad
 \langle f,g\rangle=\sum_{x\in\operatorname{supp}f\cap\operatorname{supp}g}
 \frac{\overline{f(x)}g(x)}{a_x}.
\end{equation}
For an incoming-admissible graph cobordism and raw input and test
vectors $u_\pm$, set $f_\pm=R_{\mathcal P_\pm}u_\pm$. Then
\begin{equation}\label{eq:pair}
 \langle u_+,S_{K,T,k}u_-\rangle
 =c_k(M,\Gamma)\!
 \sum_{[\xi]\in L_M(\operatorname{supp}f_-)}
 \frac{\overline{f_+([q\xi])}f_-([p\xi])}{a_\xi}.
\end{equation}
The induced operator on $f\in V(N_-)$ is
\begin{equation}\label{eq:Z}
 (Z_k(M,\Gamma)f)(y)=c_k(M,\Gamma)
 \sum_{\substack{[\xi]\in L_M(\operatorname{supp}f)\\{}[q\xi]=y}}
 \frac{a_y}{a_\xi}\,f([p\xi]).
\end{equation}
Its support is contained in $Q_M(\operatorname{supp}f)$. More precisely,
\begin{equation}\label{eq:factorization}
 S_{K,T,k}=J_{\mathcal P_+}\, Z_k(M,\Gamma)\, R_{\mathcal P_-},
 \qquad R_{\mathcal P}J_{\mathcal P}=\id_{V(N)} .
\end{equation}
Thus the physical operator is independent of the triangulation,
boundary trees, auxiliary extension and internal unit bases.
\end{thm}
\begin{proof}
Corollary~\ref{cor:finite} first restricts all length assignments to a
finite list on the support of $u_-$. Apply Proposition~\ref{prop:descent}
to each block with the boundary half weights in~\eqref{eq:halfweights}.
After expanding the two boundary vectors by~\eqref{eq:U}, only their
flat coordinates enter. Lemma~\ref{lem:pin} identifies the fields and
the common scalar. Keeping just the classes with incoming value in
$\operatorname{supp}f_-$ gives~\eqref{eq:pair}. The restriction on
this sum is essential since the entire bulk groupoid can be infinite.

Test against $J_{\mathcal P_+}\ind_{\{y\}}$. Its physical pairing
divides by $a_y$, giving the factor $a_y$ in~\eqref{eq:Z}.
The support bound follows from~\eqref{eq:FibBound}. Restriction and
extension by zero are adjoint on finite-support vectors and the finite
Fourier maps are isometries on each block. Hence
$\langle u,J_{\mathcal P}f\rangle=\langle R_{\mathcal P}u,f\rangle$.
Equality against every raw test vector now proves~\eqref{eq:factorization}.
All data in~\eqref{eq:Z} are intrinsic. The trees merely enumerate the
classes that contribute.
\end{proof}

\begin{prop}[Cylinder projector]\label{prop:cylinder}
For $N\times I$ with vertical root intervals and equal presentations
$\mathcal P$ at both ends the raw operator is the orthogonal projector
$P_{N,k}=J_{\mathcal P}R_{\mathcal P}$. Its image is isometric to
$V(N)$ and the physical cylinder acts by the identity. With different
presentations the raw cylinder is $J_{\mathcal P'}R_{\mathcal P}$.
\end{prop}
\begin{proof}
Restriction to the incoming end of the cylinder is an equivalence of
field groupoids. Pullback gives its inverse, and transport along the
interval identifies the two boundary restrictions, including the root
points. The unique bulk class over $x$ has outgoing class $x$ and
automorphism order $a_x$. Also $\chi(N\times I)=0$ and
$\chi(\Gamma)=b_0(N)$, so $c_k=1$. Formula~\eqref{eq:Z} is the identity.
Apply~\eqref{eq:factorization}. On each Fourier block $J_{\mathcal P}
R_{\mathcal P}$ keeps flat coordinates and sets the others to zero.
This gives an explicit orthogonal splitting of the algebraic direct sum.
\end{proof}

\begin{coro}[Unit basis]\label{cor:ONB}
For $a_x=|\Aut x|$, the vectors $e_x=\sqrt{a_x}\,\ind_{\{x\}}$ are an orthonormal
basis of $V(N)$. Their representatives in the original coefficient space are
\[
 u_x(n,y)=\frac{\overline{\psi_y(x)}}{\sqrt{m_{N,k}(n)a_x}},
 \qquad u_x(n',y)=0\ (n'\ne n),
\]
where $n$ is the length block containing $x$.
\end{coro}
\begin{proof}
The squared norm of $\ind_{\{x\}}$ is $1/a_x$. Expand $e_x$ in the orthonormal
characters and invert~\eqref{eq:U}.
\end{proof}

\subsection{Reconstruction from bulk vectors}
Taking the image of the cylinder is familiar from Atiyah's discussion
of the gluing axiom~\cite[Section~2, p.~179]{atiyah}. In the universal
construction of Blanchet, Habegger, Masbaum, and Vogel, the pairing on
fillings determines the quotient~\cite[Section~1, p.~886]{bhmv}.
Here bulk vectors carry a finite input, and the evaluation map
determines the quotient.
\begin{coro}[Bulk evaluation quotient]\label{cor:bulk}
For every boundary presentation $\mathcal P$, the evaluation map of
Definition~\ref{def:sum} has image $\operatorname{im}P_{N,k}$. Consequently
\begin{equation}\label{eq:bulk-reconstruction}
 \mathfrak B_{\mathcal P}(N)/\ker\operatorname{ev}_{\mathcal P}
 \ \cong\ \operatorname{im}P_{N,k}
 \ \cong\ V(N).
\end{equation}
The last identification is given by the boundary Fourier transform and
is compatible with changing the boundary presentation. Vacuum bulk
vectors alone need not span this quotient.
\end{coro}
\begin{proof}
The intrinsic amplitude vanishes against every nonflat output coordinate.
Hence $P_{N,k}S_{K,T,k}=S_{K,T,k}$, so bulk evaluation takes values in
$\operatorname{im}P_{N,k}$. Conversely, for $v\in\operatorname{im}P_{N,k}$,
the cylinder with input $v\in\K_N$ evaluates to $v$. The first isomorphism
in~\eqref{eq:bulk-reconstruction} follows. Proposition~\ref{prop:cylinder}
gives the second. For two presentations $\mathcal P,\mathcal P'$, transport
through $V(N)$ gives the identification of their cylinder images. These
identifications compose because they all use the same intrinsic space.

A vacuum bulk has zero incoming lengths. Theorem~\ref{thm:finite} forces
all its edge lengths to vanish, so its output field has a global parallel
integer point. For $N=S^1\times S^2$, a field with nontrivial translation
holonomy has no such point. Its indicator is a vector in $V(N)$ outside
the span of vacuum bulk vectors.
\end{proof}

This is reconstruction from bulk vectors with arbitrary finite inputs.
The quotient is the evaluation kernel; it is not a claimed radical of a
vacuum gluing pairing. The incoming-admissible domain need not contain
every reflected gluing test. Also, the kernel of a cobordism is not in
general a finite-support vector on the union of its two boundaries: an
infinite-dimensional identity already has infinitely many diagonal
entries. The finite input in Definition~\ref{def:bulk} is what makes bulk
evaluation a vector. Gluing will now turn the reconstructed spaces into
a functor.

\section{Reconstruction of the graph cobordism functor}\label{sec:functor}
How does a cut along a three-manifold affect the sum? We first match
the simplex labels on the cut and then recover the same gluing law
by counting identifications of boundary fields. The direction of
the cobordism matters when the state spaces are infinite-dimensional.

\begin{defi}[Source category]\label{def:category}
The category $\cat$ has the following data:
\begin{itemize}
\item objects are rooted closed oriented PL three-manifolds;
\item morphisms are incoming-admissible graph cobordisms, modulo oriented
PL isomorphisms preserving graphs, boundary identifications, and collar
germs up to restriction and PL reparametrization;
\item composition is collar gluing, retaining all graph edges and cycles;
\item the identity is the cylinder with vertical root intervals; the
monoidal operation is disjoint union.
\end{itemize}
We verify the category axioms and prove the gluing formula on both the raw and the physical spaces.
\end{defi}

\subsection{Admissibility under composition}
\begin{prop}[Closure under gluing]\label{prop:category}
Let $(M_1,\Gamma_1):N_0\to N$ and $(M_2,\Gamma_2):N\to N_2$
be incoming-admissible. Write $P_N$ for the set of roots of $N$ and set
\[
 M=M_1\cup_N M_2,\qquad
 \Gamma=\Gamma_1\cup_{P_N}\Gamma_2.
\]
Then $H^1(M,N_0\cup\Gamma;\F)=0$. These operations define a symmetric
monoidal category, including when $N$ is empty or disconnected.
\end{prop}
\begin{proof}
Take the graph with one vertex for each component of the two bulks
and one edge for each component of $N$, joining its two incident bulk
components. Its connected components describe those of $M$. Since
each seam component also identifies a pair of roots, the very same
incidences connect the graph pieces. Hence each component of $M$
contains one nonempty connected part of $\Gamma$. The exterior collar
conditions persist. We retain every cycle created by the gluing.

For the cohomological assertion choose a common finite subdivision
making the pieces, boundary and graphs subcomplexes. Set
\[
 A=N_0\cup\Gamma,\qquad B=M_1\cup\Gamma_2 .
\]
A simplex outside $B$ lies in $M_2$ outside $N\cup\Gamma_2$.
A simplex of $B$ outside $A$ lies in $M_1$ outside $N_0\cup\Gamma_1$.
Indeed $M_1\cap\Gamma_2=P_N\subset\Gamma_1$. These descriptions
identify the relative cochain complexes by restriction, including
their coboundaries. The short exact sequence of relative cochains
\[
 0\longrightarrow C^*(M,B)\longrightarrow C^*(M,A)
 \longrightarrow C^*(B,A)\longrightarrow 0
\]
therefore gives the following exact segment over $\F$
\cite[Section 3.1, p.~200]{hatcher}.
\[
 H^1(M_2,N\cup\Gamma_2)\longrightarrow
 H^1(M,A)\longrightarrow H^1(M_1,N_0\cup\Gamma_1).
\]
Both outside groups vanish by incoming-admissibility~\eqref{eq:adm-intro}.
This proves the claim. In particular there is no assumption that the
seam is connected and no need to discard a seam cycle.

The incoming end of a cylinder carries its first homology, and the
condition is componentwise for disjoint unions. Gluing along the given
collars is independent of representatives. A monotone PL change of the
normal coordinate fixed at the inner edge of a smaller collar absorbs
an attached identity cylinder, preserving the root intervals. Iterated
gluings identify the same pieces along the same interfaces. Thus the
unit and associativity laws hold on isomorphism classes. Disjoint union
and the cylinders exchanging components supply the symmetric monoidal
structure.
\end{proof}

\begin{rmk}[Two seam components]\label{rmk:twoseams}
Take $N=S^3\sqcup\overline{S^3}$ with one root on each component.
Use $S^3\times I$ first as a cup and then as a cap, each with its root
interval. Both are admissible. The composite is $S^3\times S^1$ with
the root circle. That circle generates its first homology over $\F$.
Breaking the circle into an arc would destroy admissibility of this
closed composite.
\end{rmk}

\subsection{Gluing the state sums before reconstruction}
For a related treatment of gauge fixing and gluing in cellular
field theory with boundary, see \cite[Section~7]{cmr}. In the present
sum, each simplex on the cut accounts for a specific factor of the
boundary measure.
Use the same triangulation, roots, boundary trees and local chart
conventions on $N$, pairing each incident tetrahedral basis with its
dual. Write $b_0,b,b_2$ for the three boundary markings. Write $A_1,A_2$ for the
kernels~\eqref{eq:sum} and $S_1,S_2$ for the associated
operators~\eqref{eq:operator}.
For a fixed $b_0$ let $E_1(b_0)$ be the set of seam markings obtained
by restricting all full admissible assignments on the first piece.
This finite set is defined before any cancellation.

\begin{prop}[Sewing at a common presentation]\label{prop:rawsewing}
Presentations can be chosen with a common seam so that their union
is a presentation of $(M,\Gamma)$. For every such pair the union gives
\begin{equation}\label{eq:seam}
 A_{21}(b_2,b_0)=
 \sum_{b\in E_1(b_0)}
 A_2(b_2,b)\,m_{N,k}(b)\,A_1(b,b_0),
 \qquad S_{21}=S_2 S_1 .
\end{equation}
For each $b_0$ this is a finite calculation simultaneously for all $b_2$.
\end{prop}
\begin{proof}
First choose a common subdivision of the two boundary triangulations
and the specified roots. This can be extended on both sides as in
Lemma~\ref{lem:extension} before choosing auxiliary trees. We may
arrange that the seam is a full subcomplex on both sides, for example
by taking barycentric subdivisions together on the two sides. Indeed
a chain of faces whose vertices in the subdivision all belong to the
seam is a chain of seam faces. With disjoint off-seam vertices the
union is then a simplicial complex, and the product collars give the
manifold chart across the seam. Choose a single tree on each common
boundary component.

The union $T_1\cup T_2$ is an allowed extension. Begin with $\Gamma$
and the exterior boundary trees. Add each seam tree once, outward
from its root. Its other vertices are new because each seam component
meets $\Gamma$ only at its root. Then attach the remaining branches
from the two pieces in their original orders. They add only vertices
off the seam, so each is still a legal addition. In particular the
common special edges are exactly the seam tree edges.

A full marking of the union restricts to a pair of full markings
agreeing on $b$. Conversely such a pair glues uniquely. All simplex
conditions are local, the seam tetrahedra already satisfy them on
both sides, and the tetrahedral basis choices are dual. This is a
bijection of actual markings, including the binary face labels.
No choice of a longest edge in the proof of Theorem~\ref{thm:finite}
is part of a marking.

Every seam vertex, edge and triangle becomes internal and was omitted
from both interior products. Their missing factors multiply to
\[
 k^{-|K_N^0|}
 \prod_{e\subset N} w_e^{T_N,k}\prod_{f\subset N}w_f=m_{N,k}(b).
\]
In particular a special seam edge contributes $k$ once, whereas an
ordinary seam edge of length zero contributes $1/2$ once.
Each surviving seam tetrahedron contracts a unit basis vector against
its dual with value one. The four-simplex factors are precisely the
two original products. This proves the kernel identity term by term.

By Corollary~\ref{cor:finite} there are finitely many full assignments
on the first piece over $b_0$. Each gives only finitely many on the
second piece, even with its output left free. Hence the two-stage
list of pairs is finite. Multiplying the kernel identity by
$m_{N_0,k}(b_0)u(b_0)$ and adding over the finite support of $u$
gives $S_{21}u=S_2(S_1u)$. Equivalently, in~\eqref{eq:halfweights}
the two square roots of the seam weight give exactly $m_{N,k}(b)$.
\end{proof}

\begin{eg}[A check with all boundary weights]\label{eg:twocones}
Let $N=\partial\Delta^4$ and take two cones over $N$, one with
$N$ outgoing and one with $N$ incoming. Use as graph on each side
the radial edge to a common root and choose the same four-edge
boundary tree. The union is a triangulated $S^4$ with a graph that
is a path. All lengths vanish for the first cone, hence also for
the second cone in this gluing.

The ten seam faces carry bits satisfying the five tetrahedral
parities. Their incidence matrix is the vertex-edge incidence matrix
of the connected dual graph, of rank four over $\F$. There are
$2^6=64$ seam markings. For a fixed such marking $y$, write $z_{ij}$
for the label on the triangle joining the cone vertex to the edge
$ij$. The remaining equations are
$z_{ij}+z_{jk}+z_{ki}=y_{ijk}$. The four variables $z_{0i}$ at a
chosen seam vertex $0$ are free. Equations containing $0$ determine
the others, and the seam parities imply the remaining equations.
Thus there are $16$ extensions on each side.

The raw kernel of each cone on every seam marking is
$16\,k^{-1}k\,2^{-4}=1$. Here the four ordinary radial edges
have weight $1/2$ each. The seam has five vertices, four special
and six ordinary edges, so $m_{N,k}(b)=k^{-5}k^4 2^{-6}$.
Equation~\eqref{eq:seam} gives $64/(64k)=1/k$. Directly the union
has seven vertices, six special and fourteen ordinary edges. Its
$64\cdot16^2$ assignments contribute
$(64\cdot16^2)k^{-7}k^6 2^{-14}=1/k$ as well.
\end{eg}

\subsection{Descent of fields at the seam}

\begin{lem}[Field descent]\label{lem:glue}
There is a natural equivalence
\begin{equation}\label{eq:pullback}
 \B_{M,\Gamma}\simeq
 \B_{M_1,\Gamma_1}\times^h_{\B_N}\B_{M_2,\Gamma_2}.
\end{equation}
\end{lem}
\begin{proof}
The right side specifies two flat bundles and an isomorphism of their
restrictions preserving root points. Pull the comparison along collars
and glue the locally constant bundles. The sections agree at the glued
roots and give a parallel section on the entire graph. This includes
consistency around any newly formed cycle. Conversely, restriction gives
the two fields and their comparison. Compatible pairs of morphisms glue
uniquely, so this is an equivalence of groupoids.
\end{proof}

\begin{figure}[ht]
\centering
\includegraphics[width=.95\textwidth]{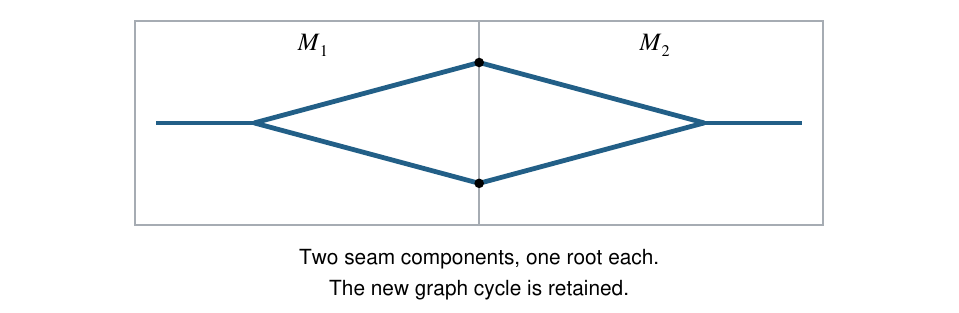}
\caption{Gluing can create graph cycles. The vertical line represents a
possibly disconnected seam. Removing the cycle would change the matching condition.}
\end{figure}

\subsection{Composition on physical states}
\begin{thm}[State-sum functor]\label{thm:functor}
For every $k>0$ the bulk quotients~\eqref{eq:bulk-reconstruction}
and gluing of graph cobordisms give a symmetric monoidal functor
\[
 Z_k:\cat\longrightarrow\mathrm{Vect}_{\C}
\]
with the algebraic tensor product. In the physical spaces~\eqref{eq:V}
its maps are~\eqref{eq:Z}. For each finite input only finitely many
intermediate classes occur in every composition. The local data come
from Theorem~\ref{thm:realization} and Lemma~\ref{lem:tensor} with
the modifications in \eqref{eq:k-rule}.
\end{thm}
\begin{proof}
Use the common seam of Proposition~\ref{prop:rawsewing}. Abbreviate
the restrictions and inclusions at the three boundaries by $R_i,J_i$
and the physical operators by $Z_1,Z_2,Z_{21}$. Then
\[
 \begin{aligned}
 Z_{21}
 &=R_2 S_{21}J_0=R_2 S_2 S_1J_0\\
 &=R_2 J_2 Z_2 R_1 J_1 Z_1 R_0 J_0=Z_2 Z_1.
 \end{aligned}
\]
All these maps preserve finite support. For differing seam
presentations $\mathcal P,\mathcal P'$, insert the cylinder
$J_{\mathcal P'}R_{\mathcal P}$. Its action on the physical space is
the identity by Proposition~\ref{prop:cylinder}. Thus the calculation
applies to arbitrary presentations. Gluing a further morphism to a
formal bulk vector of evaluation zero still gives evaluation zero.
This proves descent to the quotient and identifies its maps with
the intrinsic ones. The same argument at a fixed exterior presentation
uses a cylinder there if a subdivision changes that presentation.

Under disjoint union the field groupoids are products, the automorphism
orders and $c_k$ multiply, and $\mathcal X_{N\sqcup N'}=\mathcal X_N\times \mathcal X_{N'}$.
The isomorphism of Lemma~\ref{lem:columns} therefore intertwines the two
operators on each elementary basis tensor by~\eqref{eq:Z}. It is
associative and symmetric by its value on these tensors. The empty
object has a single field with trivial stabilizer, hence gives $\C$.
The permutation cylinders act by the corresponding permutations.
\end{proof}

\begin{prop}[Counting the identifications on the seam]\label{prop:groupsewing}
Let $B_M(y,x)$ denote the coefficient of $\ind_{\{y\}}$ in
$Z_k(M,\Gamma)\ind_{\{x\}}$. In these unnormalized bases
\begin{align}
 B_M(y,x)&=c_k(M,\Gamma)\,a_y
       \sum_{\substack{[\xi]\in L_M(x)\\{}[q\xi]=y}}\frac1{a_\xi},
       \label{eq:classmatrix}\\
 B_{21}(z,x)&=\sum_{y\in Q_{M_1}(\{x\})} B_2(z,y)B_1(y,x).
       \label{eq:fubini}
\end{align}
\end{prop}
\begin{proof}
The first formula is~\eqref{eq:Z}. We verify the second directly in
the field description to check the normalization. For fixed $x$,
there are finitely many first-piece classes $[\xi_1]$ by
\eqref{eq:FibBound}. Each has one outgoing class $y$, and there
are finitely many second-piece classes $[\xi_2]$ over that $y$.
Fix a pair with final class $z$. By Lemma~\ref{lem:glue} the gluing
data over this pair form the action groupoid of
$\Aut\xi_1\times\Aut\xi_2$ on
$\operatorname{Iso}(q_1\xi_1,p_2\xi_2)$. The action changes the
identification by pre- and postcomposition. This set is a torsor
for a group of order $a_y$. Each orbit contributes the reciprocal
of its stabilizer order, so the pair has total weight
\[
 \frac{a_y}{a_{\xi_1}a_{\xi_2}}.
\]
This holds even for a nonfree action. Put $r=b_0(N)$. Since a closed
oriented three-manifold has Euler characteristic zero,
\[
 \chi(M)=\chi(M_1)+\chi(M_2),\qquad
 \chi(\Gamma)=\chi(\Gamma_1)+\chi(\Gamma_2)-r .
\]
The two half-boundary exponents at $N$ in~\eqref{eq:c} add to $r$,
so $c_k(M,\Gamma)=c_k(M_2,\Gamma_2)c_k(M_1,\Gamma_1)$.
Multiplying the pair weight by $a_z$ and this scalar gives precisely
the product of its contributions in~\eqref{eq:classmatrix}. The sum
over the finite list of pairs proves~\eqref{eq:fubini}.
\end{proof}

The raw formula~\eqref{eq:seam} uses a boundary measure because $A$
is a kernel. Formula~\eqref{eq:fubini} uses ordinary matrix entries
that already incorporate the boundary normalization. In the unit bases
of Corollary~\ref{cor:ONB} these entries become
$\sqrt{a_x/a_y}\,B_M(y,x)$, and the intermediate square roots cancel.

\begin{eg}[A disconnected seam and nontrivial stabilizers]
Return to Remark~\ref{rmk:twoseams}. The two-component seam has just
one field class with automorphism group of order $2\cdot2=4$. Each
half has one class of order two and scalar $c_k=1$. The cup coefficient
in indicator coordinates is $4/2=2$ and the cap coefficient is $1/2$.
Their product is one. Directly, the glued root circle permits precisely
the two holonomies in $G_0$. Both have order two for their stabilizer,
so the total weight is $1/2+1/2=1$. The factor of four counting seam
identifications is essential.
\end{eg}

\subsection{Reversal, the inner product and duality}
\begin{thm}[When reversal acts on finite-support states]\label{thm:bounded}
Let $(M,\Gamma):N_-\to N_+$ be incoming-admissible with $k>0$.
The following conditions are equivalent.
\begin{enumerate}
\item The reverse cobordism is incoming-admissible, equivalently
$H^1(M,N_+\cup\Gamma;\F)=0$.
\item Each row of the physical matrix has finite support.
\item The physical operator has an adjoint taking finite-support
states to finite-support states for the inner products~\eqref{eq:V}.
\item The physical operator is bounded for these inner products.
\end{enumerate}
When they hold, the adjoint is $Z_k(\overline M,\Gamma)$. For every
admissible forward morphism the algebraic construction is already
defined, irrespective of these four conditions.
\end{thm}
\begin{proof}
In the orthonormal bases of Corollary~\ref{cor:ONB} the matrix is
\[
 D(y,x)=c_k(M,\Gamma)\sqrt{a_x a_y}
 \sum_{\substack{[\xi]\in L_M(x)\\{}[q\xi]=y}}a_\xi^{-1}.
\]
The entries are nonnegative. All $a_\xi$ are at most $2^{b_0(M)}$
because an automorphism on each component is determined at one
point of the graph and fixes the integer point there. The boundary
orders satisfy the analogous bounds. Thus every nonzero entry is at
least $c_k(M,\Gamma)2^{-b_0(M)}>0$, and~\eqref{eq:FibBound} gives
a uniform upper bound on the entries and on the number of nonzero
entries in each column.

Apply Proposition~\ref{prop:fibers} to the boundary restriction $q$.
If the reverse is admissible,~\eqref{eq:FibBound} also bounds the
number of entries in each row uniformly. If it fails, the converse
proof gives infinitely many distinct bulk classes over one $y$.
Each $x$ accounts for only finitely many of them by forward
admissibility. Positivity then forces infinitely many distinct
nonzero entries in this row. This proves the first equivalence.

In orthonormal bases an adjoint on finite-support states must have
the conjugate transpose matrix, by testing pairs of basis vectors.
Lemma~\ref{lem:columns} gives exactly the row condition. Under reversal
$p,q$ exchange roles, $c_k$ is unchanged, and the formula for $D$
gives this transpose.

If both directions are admissible, let $r,s$ bound the row and column
counts and let $C$ bound the entries. For a finite-support coefficient
vector $v$, Cauchy--Schwarz on each row gives
\[
 \|Dv\|^2\le r C^2\!
 \sum_{x\in\operatorname{supp}v}
 \#\{y:D(y,x)\ne0\}\,|v_x|^2
 \le rs C^2\|v\|^2.
\]
Conversely choose $l$ different nonzero entries in an infinite row
and put $1/\sqrt l$ in those input positions, zero elsewhere.
This unit vector has output norm at least
$c_k(M,\Gamma)2^{-b_0(M)}\sqrt l$. Thus such an operator is unbounded.
Both arguments use only finite vectors.
\end{proof}

The same boundedness criterion holds for the raw operators with
the inner products of Definition~\ref{def:boundary-coefficients}.
Indeed $J_{\mathcal P}$ is an isometry and $R_{\mathcal P}$ is a
contraction. Apply~\eqref{eq:factorization} in both directions,
using $Z_k=R_{\mathcal P_+}S_{K,T,k}J_{\mathcal P_-}$.
This concerns the size of a map in the specified norms.
Every individual evaluation and composition above remains finite.
In particular the criterion for a bounded operator is a separate
question from the criterion for a morphism of $\cat$.

\begin{prop}[Dimension and the cylinder as a cup or a cap]\label{prop:duality}
For a connected rooted closed $N$,
\[
 \dim_{\C} V(N)=
 \begin{cases}
 1,& H^1(N;\F)=0,\\
 \aleph_0,& H^1(N;\F)\ne0.
 \end{cases}
\]
With its vertical root interval the cylinder always defines an identity
and an evaluation cobordism. Its coevaluation is admissible exactly
in the first case.
\end{prop}
\begin{proof}
By~\eqref{eq:rooted}, normalize the chosen integer at the root to
zero. For nonzero $w:\pi_1N\to\F$, the representations
$\gamma\mapsto r_a^{w(\gamma)}$, $r_a(t)=-t+a$, $a=1,2,\ldots$,
are pairwise inequivalent under $G_0$, since conjugation can only
change the sign of $a$. This gives countably many classes and
Lemma~\ref{lem:rooted} gives the upper bound. If $H^1(N;\F)=0$,
the orientation character of every representation to $G$ is trivial.
Its image lies in the translation subgroup $\Z$. A nonzero image
$d\Z$ would give a nonzero map to $\F$ by dividing by $d$ and reducing
modulo two. Thus only the trivial representation remains.

For the identity and the cap, one incoming end already carries all
first homology. For the cup there is no incoming end and the graph
is contractible, so admissibility is precisely $H^1(N;\F)=0$.
With the same field indices on the oppositely oriented copy, the cap
takes $e_x\otimes e_y$ to $\ind_{\{x=y\}}$. Indeed the interval
identifies the two classes and their automorphism groups, the bulk
order is $a_x$ for matching ends, and $c_k=1$. Thus the cap evaluates
any finite tensor. If the space is infinite-dimensional, its values
on the unit vectors
\[
 l^{-1/2}\sum_{i=1}^{l} e_{x_i}\otimes e_{x_i}
\]
for distinct $x_i$ are $\sqrt l$. In particular the cap is an
explicit unbounded morphism in the allowed direction.
\end{proof}

\begin{rmk}[Scope of the functor]\label{rmk:scope}
An algebraic coevaluation has value $\sum_{i=1}^l v_i\otimes w_i$
on $1$ for a finite $l$. The snake identity would then put every
vector in the span of the $v_i$. Thus no duality data can have that
property on an infinite-dimensional state space in this target.
The adjective graph-relative refers to the restricted source in
Definition~\ref{def:category}. The functor uses no completion, and
the sewing theorem does not require arbitrary self-gluings or traces.
\end{rmk}

\section{Surgery normalization and the parameter k}\label{sec:moves}
We compare the five surgery relations with the prescription of
\cite[Definitions~6.7 and~6.15]{liu}. Write $R_j$ for the
$S^{j-1}$-relation of handle index $j$. The same parameter $k$ occurs
at a vertex and on a special edge. We determine its contribution
to the amplitude and verify the cancellation for a new leaf.
\begin{center}\small
\begin{tabular}{p{.12\textwidth}p{.78\textwidth}}
\toprule
Layer&Rule\\\midrule
$R_0$&Prescribe $\mu(\alpha_0)=k$, giving the vertex coefficient $k^{-1}$.\\
$R_1$&Use $kX_0$ on $T$. Off $T$, allow all $X_j$ with weight
$2^{j/2-1}$. Enumerate full extensions by Theorem~\ref{thm:finite}.\\
$R_2$&Use the standard triangular channels and~\eqref{eq:weights}, including
both $1,Y$ on each constant face.\\
$R_3$&Contract a complete unit basis and its dual in each tetrahedral sphere space.\\
$R_4$&Use the original sphere tensor~\eqref{eq:W}, with $\zeta=1$.\\
\bottomrule
\end{tabular}
\end{center}

\begin{prop}[Parameter dependence]\label{prop:k}
In the common physical space,
\begin{equation}\label{eq:kdepend}
 Z_k(M,\Gamma)=k^{(p_-+p_+)/2-\chi(\Gamma)}Z_1(M,\Gamma).
\end{equation}
At the raw level,
\[
 A_{K,T,k}=k^{p_-+p_+-\chi(\Gamma)}A_{K,T,1},\qquad
 m_{N,k}=k^{-b_0(N)}m_{N,1}.
\]
\end{prop}
\begin{proof}
The kernel changes by $k^{e_i-v_i}$ and the boundary measure by
$k^{|T_N^1|-|K_N^0|}$. Apply~\eqref{eq:edgecounts} and include the two
square roots in~\eqref{eq:halfweights}.
\end{proof}

For comparison, the original recursive object dimension restricted
to $X_0,\ldots,X_L$ would be $\frac12+L$, unbounded as $L$ grows.
Our prescription $\mu(\alpha_0)=k$ replaces that recursion. An
ordinary edge labelled zero still has coefficient $1/2$. Only
membership in $T$ makes an edge special. The finite enumeration
in Theorem~\ref{thm:finite} uses no cutoff $L$ and no limiting
normalization.

\begin{prop}[Special cancellation and the $1$--$5$ identity]\label{prop:15}
A standard empty leaf pair, a new vertex with its special edge, has
coefficient $k^{-1}k=1$. Subdivide a four-simplex by a new interior
vertex $0$, choose an old vertex $r$, and make only $0r$ special among
the new edges. The subdivided tensor equals the original tensor for
every fixed boundary state.
\end{prop}
\begin{proof}
The first assertion is the normalization on the empty collar.
For the second, the special edge forces $h_0=h_r$. Let $s$ be the number
of old vertices at this height, $1\leq s\leq5$. The $s-1$ new labels
$y_{0ri}$ may be chosen freely, for old vertices $i\ne r$ at that height.
For distinct old vertices $i,j\ne r$ at that same height, the remaining
constant face labels satisfy $y_{0ij}=y_{rij}+y_{0ri}+y_{0rj}$.
The old tetrahedral parity equations
give compatibility. There are $2^{s-1}$ extensions.
New-edge length exponents are $1/2-4/4+4/8=0$ and the changes on old
edges are $-1/4+(3-1)/8=0$. Constant new triangles, tetrahedra, and
four-simplices number $\binom s2,\binom s3,\binom s4$.
If $a$ is the old nonconstant indicator, the remaining exponent per
extension is
\[
 1-5+10-\binom s2-10+\binom s3+5-\binom s4-a=1-s.
\]
The first $1$ is the factor $2$ replacing the ordinary zero-edge weight
after the cancellation $k^{-1}k$. Summing the $2^{s-1}$ extensions gives
ratio one. Internal chart phases cancel in a common chart and boundary
phases agree. The height and parity conditions also show that a zero
boundary component has no nonzero extension.
\end{proof}

\begin{figure}[ht]
\centering
\includegraphics[width=.95\textwidth]{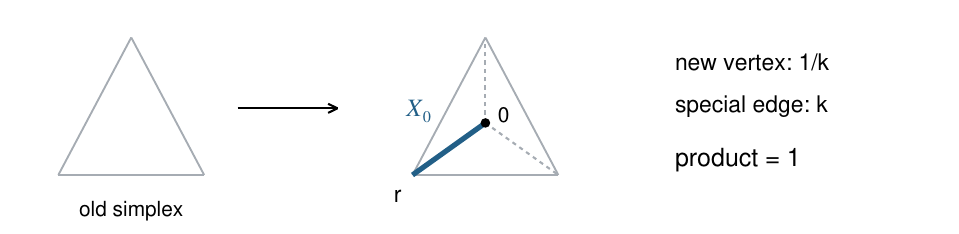}
\caption{Special leaf in an interior subdivision. This is a schematic
section, not the full four-dimensional $1$--$5$ triangulation.}
\end{figure}

\begin{rmk}[Scope of adjacent identities]\label{rmk:adjacent}
If two triangle lengths are fixed, the third has at most two possibilities,
their sum and absolute difference. This does not alone prove global
finiteness. Likewise, the special leaf cancellation does not prove that
all presentations are connected by those special adjacent moves.
Our general independence proof is the finite Fourier comparison.
We do not claim every original $R_2$ expansion in arbitrary external
spacetime contexts. A relative adjacent-move proof, including controlled
relocation of special edges while retaining $\Gamma$, remains separate.
\end{rmk}

\section{Closed values and the graph constraint}\label{sec:examples}
For a closed manifold the graph enters the formula through an Euler
characteristic. On a cylinder a graph cycle can also restrict holonomy.
The two calculations below show why a scalar adjustment alone cannot
remove the graph from the functor.

\begin{prop}[Closed formula]\label{prop:closed}
For a connected closed incoming-admissible graph four-manifold,
\begin{equation}\label{eq:closed}
 Z_k(M,\Gamma)=2^{\chi(M)+b_1(M;\F)-1}(2k)^{-\chi(\Gamma)}.
\end{equation}
For a nonempty tree in $S^4$, this value is $1/k$.
\end{prop}
\begin{proof}
Empty input forces zero edge lengths, so the graph section extends to a
global parallel integer point. Place it at $0$. The fields form
$\Hom(\pi_1M,G_0)//G_0$, with $2^{b_1(M;\F)}$ classes each having
automorphism group of order two. Multiply its cardinality by~\eqref{eq:c}.
\end{proof}

\begin{prop}[The graph cannot be removed by scalars]\label{prop:essential}
For $N=S^1\times S^2$, $V(N)$ is infinite dimensional. A cylinder with
a vertical root interval acts by identity. Attaching a graph loop
representing the generator of $\pi_1N$ gives $2kP_{G_0}$, where $P_{G_0}$ is the
rank-two projection to holonomies in $G_0$. No nonzero scalar rescaling
identifies these operators on the whole state space.
\end{prop}
\begin{proof}
Integer translations give infinitely many $G_0$-conjugacy classes of
homomorphisms $\Z\to G$. The cylinder assertion is
Proposition~\ref{prop:cylinder}. The added graph loop requires its
holonomy to fix $0$, hence to lie in $G_0$, which has two such classes.
It also lowers $\chi(\Gamma)$ by one, multiplying $c_k$ by $2k$.
The two operators have different ranks.
\end{proof}
At $k=1/2$, $c_{1/2}(M,\Gamma)=2^{\chi(M)}$, but the field constraint
still depends on the graph. An auxiliary tree transports a point without
new equations; graph cycles can impose genuine consistency equations.

\section{Diagrammatic interpretation and further directions}\label{sec:outlook}
The local pictures and the Fourier description organize two complementary
parts of the construction. The sphere pairing supplies positive finite
linear algebra on every fixed carrier. The graph condition controls how
these local spaces can be assembled while retaining the countably many
sheet labels. On each fixed length block, the face labels $1,Y$ are
characters of binary chart matchings. Tetrahedral parity gives gauge
invariance, and summing internal characters imposes flatness.
The cylinder is the projection onto the resulting constrained subspace.

The reference-circle decomposition $W=\sqrt2I-B$ is diagrammatically
analogous to the cup--cap and wire decomposition in Quon language
\cite[p.~7, Eq.~(5)]{qcs}. In this article it is a linear combination
inside a fixed-carrier surface algebra. The graph $\Gamma$, the surface
tubes, and this wire notation have distinct roles.
Any comparison with a quantum-circuit model would additionally require
specified operations and a complexity analysis; the finiteness bound
$3^{f_2(K)}$ supplies a terminating enumeration, with no polynomial bound.

Theorem~\ref{thm:realization} and Lemma~\ref{lem:tensor} identify
the specific local inputs used here. One further question is to prove
auxiliary-choice independence by a purely relative sequence of adjacent
moves, allowing controlled relocation of special edges while keeping
$\Gamma$ fixed. Another is to incorporate space boundaries and corners.

Theorem~\ref{thm:bounded} describes the role of the direction of a
cobordism. A finite column controls propagation of each input. A
finite row controls propagation in the reverse direction. The cap
of Proposition~\ref{prop:duality} illustrates the difference. Any
extension that includes the corresponding cup must address duality
in the target category.

\appendix
\section{Normalization conventions}\label{app:scope}
The following table collects the conventions used in the local diagrams
and in the state sum.
\par\smallskip
\begingroup
\centering
\small
\begin{tabular}{p{.36\textwidth}p{.53\textwidth}}
\toprule
Datum & Convention\\\midrule
Raw surface tube and membrane & $H$ and $R=\sqrt2D-H$.\\
Normalized connector labels & $0=H/\sqrt2$, $1=R/\sqrt2$.\\
Standard sheet labels & $X_0$ is empty; $X_j=v_{1\cdots1}$ has $j$ disks.\\
Reference-circle channels & $B$ and $W=\sqrt2I-B$; their normalized projections are
$B/\sqrt2$ and $W/\sqrt2$.\\
Lowest normalization & $\mu(\alpha_0)=k$, with interior vertex weight $k^{-1}$.\\
Special edge & Only $X_0$ is allowed, with coefficient $k$.\\
Ordinary edge & $X_j$ has coefficient $2^{j/2-1}$, including $1/2$ at $j=0$.\\
Boundary normalization & Full measure \eqref{eq:measure}; half weights in
the unit-basis kernel \eqref{eq:halfweights}.\\
Intrinsic scalar & $c_k(M,\Gamma)=2^{\chi(M)}
(2k)^{(p_-+p_+)/2-\chi(\Gamma)}$.\\
\bottomrule
\end{tabular}
\par\endgroup
\smallskip
\noindent The numerical construction starts with Definition~\ref{def:labels} and the
weights \eqref{eq:weights}--\eqref{eq:W}. Its finiteness precedes the Fourier
comparison. Gluing is proved directly in~\eqref{eq:seam}, transported to
physical states by~\eqref{eq:factorization}, and checked independently
by~\eqref{eq:fubini}. Theorem~\ref{thm:realization} computes the
supported spaces and Lemma~\ref{lem:tensor} evaluates their gluing.

\enlargethispage{\baselineskip}
\vspace{-0.45\baselineskip}
\section*{Acknowledgements}
\addcontentsline{toc}{section}{Acknowledgements}
\begingroup\small
The human authors alone conceived the framework and main ideas of this work.
We developed the proofs jointly with an AI system through iterative dialogue.
We also used AI to assist with manuscript editing.
We thank Xuzhihan Ding for helpful discussions.
Both authors acknowledge support from the Beijing Natural Science
Foundation Key Program (Grant~Z220002) and the Beijing Natural Science
Foundation (Grant~Z221100002722017).
\par\endgroup

\clearpage
\phantomsection
\addcontentsline{toc}{section}{References}
\small
\bibliographystyle{alpha}
\bibliography{ref}
\end{document}